\documentclass[a4paper,11pt,bibliography=totoc]{scrartcl}

\usepackage[utf8]{inputenc}

\usepackage{longtable}

\usepackage{array}

\usepackage{makecell} %
\usepackage{multirow}

\usepackage{tikz}
\usetikzlibrary{positioning,calc,3d,arrows.meta}

\usepackage{tikz-cd}
\usepackage{wrapfig}
\usepackage{subcaption}

\usepackage{xcolor}
\newcommand{\red}{\color{red}}
\newcommand{\blue}{\color{blue}}

\usepackage{amsmath,amssymb}

\usepackage{amsthm}

\usepackage{dsfont}

\usepackage{mathtools}

\usepackage[scr=boondox]{mathalpha}

\usepackage[new]{old-arrows}

 \usepackage{comment}

\usepackage[
backend=biber,
style=alphabetic,  %
sorting=nyt,
giveninits=true,   %
doi=false,
isbn=false,
url=false,
backref=true       %
]{biblatex}

\DefineBibliographyStrings{english}{%
  backrefpage = {p.},%
  backrefpages = {pp.},%
}

\DeclareSourcemap{
  \maps[datatype=bibtex]{
    \map[overwrite]{\step[fieldsource=journal,
      match=\regexp{arXiv\s+preprint\s+arXiv:\s*}, replace={arXiv:}]}
    \map[overwrite]{\step[fieldsource=journal,
      match=\regexp{arXiv\s+preprint:\s*}, replace={arXiv:}]}
    \map[overwrite]{\step[fieldsource=journal,
      match=\regexp{Electronic\s+Research\s+Announcements\s+of\s+the\s+American\s+Mathematical\s+Society}, replace={Electron. Res. Announc. Amer. Math. Soc.}]}
    \map[overwrite]{\step[fieldsource=journal,
      match=\regexp{Transactions\s+of\s+the\s+American\s+Mathematical\s+Society}, replace={Trans. Amer. Math. Soc.}]}
    \map[overwrite]{\step[fieldsource=journal,
      match=\regexp{Proceedings\s+of\s+the\s+American\s+Mathematical\s+Society}, replace={Proc. Amer. Math. Soc.}]}
    \map[overwrite]{\step[fieldsource=journal,
      match=\regexp{Journal\s+of\s+the\s+American\s+Mathematical\s+Society}, replace={J. Amer. Math. Soc.}]}
    \map[overwrite]{\step[fieldsource=journal,
      match=\regexp{Journal\s+of\s+Combinatorial\s+Theory,\s+Series[~\s]A}, replace={J. Combin. Theory Ser. A}]}
    \map[overwrite]{\step[fieldsource=journal,
      match=\regexp{Journal\s+of\s+Combinatorial\s+Theory}, replace={J. Combin. Theory}]}
    \map[overwrite]{\step[fieldsource=journal,
      match=\regexp{Journal\s+of\s+the\s+London\s+Mathematical\s+Society}, replace={J. London Math. Soc.}]}
    \map[overwrite]{\step[fieldsource=journal,
      match=\regexp{Bulletin\s+of\s+the\s+London\s+Mathematical\s+Society}, replace={Bull. London Math. Soc.}]}
    \map[overwrite]{\step[fieldsource=journal,
      match=\regexp{International\s+Journal\s+of\s+Algebra\s+and\s+Computation}, replace={Internat. J. Algebra Comput.}]}
    \map[overwrite]{\step[fieldsource=journal,
      match=\regexp{International\s+Mathematics\s+Research\s+Notices}, replace={Int. Math. Res. Not. IMRN}]}
    \map[overwrite]{\step[fieldsource=journal,
      match=\regexp{IEEE\s+Transactions\s+on\s+Information\s+Theory}, replace={IEEE Trans. Inform. Theory}]}
    \map[overwrite]{\step[fieldsource=journal,
      match=\regexp{Rendiconti\s+del\s+Seminario\s+Matematico\s+della\s+Universit.*\s+di\s+Padova}, replace={Rend. Sem. Mat. Univ. Padova}]}
    \map[overwrite]{\step[fieldsource=journal,
      match=\regexp{Journal\s+f.*r\s+die\s+reine\s+und\s+angewandte\s+Mathematik}, replace={J. Reine Angew. Math.}]}
    \map[overwrite]{\step[fieldsource=journal,
      match=\regexp{Advances\s+in\s+Applied\s+Mathematics}, replace={Adv. in Appl. Math.}]}
    \map[overwrite]{\step[fieldsource=journal,
      match=\regexp{Advances\s+in\s+Mathematics}, replace={Adv. Math.}]}
    \map[overwrite]{\step[fieldsource=journal,
      match=\regexp{Inventiones\s+mathematicae}, replace={Invent. Math.}]}
    \map[overwrite]{\step[fieldsource=journal,
      match=\regexp{Mathematische\s+Zeitschrift}, replace={Math. Z.}]}
    \map[overwrite]{\step[fieldsource=journal,
      match=\regexp{Mathematische\s+Annalen}, replace={Math. Ann.}]}
    \map[overwrite]{\step[fieldsource=journal,
      match=\regexp{Journal\s+of\s+Algebra}, replace={J. Algebra}]}
    \map[overwrite]{\step[fieldsource=journal,
      match=\regexp{Journal\s+of\s+Mathematical\s+Cryptology}, replace={J. Math. Cryptol.}]}
    \map[overwrite]{\step[fieldsource=journal,
      match=\regexp{Canadian\s+Mathematical\s+Bulletin}, replace={Canad. Math. Bull.}]}
    \map[overwrite]{\step[fieldsource=journal,
      match=\regexp{Canadian\s+Journal\s+of\s+Mathematics}, replace={Canad. J. Math.}]}
    \map[overwrite]{\step[fieldsource=journal,
      match=\regexp{Israel\s+Journal\s+of\s+Mathematics}, replace={Israel J. Math.}]}
    \map[overwrite]{\step[fieldsource=journal,
      match=\regexp{Forum\s+of\s+Mathematics,\s+Sigma}, replace={Forum Math. Sigma}]}
    \map[overwrite]{\step[fieldsource=journal,
      match=\regexp{Illinois\s+Journal\s+of\s+Mathematics}, replace={Illinois J. Math.}]}
    \map[overwrite]{\step[fieldsource=journal,
      match=\regexp{Pacific\s+Journal\s+of\s+Mathematics}, replace={Pacific J. Math.}]}
    \map[overwrite]{\step[fieldsource=journal,
      match=\regexp{Duke\s+Mathematical\s+Journal}, replace={Duke Math. J.}]}
    \map[overwrite]{\step[fieldsource=journal,
      match=\regexp{Annals\s+of\s+Mathematics}, replace={Ann. of Math.}]}
    \map[overwrite]{\step[fieldsource=journal,
      match=\regexp{Applied\s+Categorical\s+Structures}, replace={Appl. Categ. Structures}]}
    \map[overwrite]{\step[fieldsource=journal,
      match=\regexp{Algebra\s+.*\s+Number\s+Theory}, replace={Algebra Number Theory}]}
    \map[overwrite]{\step[fieldsource=journal,
      match=\regexp{Geometry\s+.*\s+Topology}, replace={Geom. Topol.}]}
    \map[overwrite]{\step[fieldsource=journal,
      match=\regexp{Mathematical\s+Programming}, replace={Math. Program.}]}
    \map[overwrite]{\step[fieldsource=journal,
      match=\regexp{Mathematica\s+Scandinavica}, replace={Math. Scand.}]}
    \map[overwrite]{\step[fieldsource=journal,
      match=\regexp{Geometriae\s+Dedicata}, replace={Geom. Dedicata}]}
    \map[overwrite]{\step[fieldsource=journal,
      match=\regexp{Discrete\s+mathematics}, replace={Discrete Math.}]}
    \map[overwrite]{\step[fieldsource=journal,
      match=\regexp{the\s+electronic\s+journal\s+of\s+combinatorics}, replace={Electron. J. Combin.}]}
    \map[overwrite]{\step[fieldsource=journal,
      match=\regexp{Enseign\.\s+Math\.\(2\)}, replace={Enseign. Math.}]}
    \map[overwrite]{\step[fieldsource=journal,
      match=\regexp{L.Enseignement\s+Math.*}, replace={Enseign. Math.}]}
    \map[overwrite]{\step[fieldsource=journal,
      match=\regexp{Ergodic\s+Theory\s+and\s+Dynamical\s+Systems}, replace={Ergodic Theory Dynam. Systems}]}
    \map[overwrite]{\step[fieldsource=journal,
      match=\regexp{Groups,\s+Geometry,\s+and\s+Dynamics}, replace={Groups Geom. Dyn.}]}
    \map[overwrite]{\step[fieldsource=journal,
      match=\regexp{Journal\s+d.Analyse\s+Math.*}, replace={J. Anal. Math.}]}
  }
}

\usepackage{todonotes}
\usepackage[inline]{enumitem}

 \usepackage {hyperref}
 \hypersetup{
    colorlinks=true,
    linkcolor=blue,
    filecolor=magenta,      
    urlcolor=cyan,
    citecolor=magenta,
    linktoc=all,%
    pdftitle={Polymatroids on Free Groups},
    pdfauthor={Yotam Shomroni},
    }

\usepackage{placeins} %

\usepackage{etoolbox} %

\usepackage{xspace} %

\usepackage[legalpaper, a4paper,
margin=1in]{geometry}

\usepackage{graphicx} %
\graphicspath{{figures/}}
\usepackage{quiver}

\usepackage{booktabs}
\usepackage{tabularx}

\DeclareMathAlphabet{\myscr}{U}{BOONDOX-calo}{m}{n}
\SetMathAlphabet{\myscr}{bold}{U}{BOONDOX-calo}{b}{n}

\theoremstyle{plain}
\newtheorem{theorem}{Theorem}[section]
\newtheorem*{theorem*}{Theorem}
\newtheorem{corollary}[theorem]{Corollary}
\newtheorem{lemma}[theorem]{Lemma}
\newtheorem{proposition}[theorem]{Proposition}

\theoremstyle{definition}
\newtheorem{definition}[theorem]{Definition}
\newtheorem{example}[theorem]{Example}
\newtheorem{question}[theorem]{Question}

\theoremstyle{remark}
\newtheorem{remark}[theorem]{Remark}

\newtheorem{observation}[theorem]{Observation}

\numberwithin{equation}{section}

\DeclareMathOperator{\B}{\mathbb{B}}

\DeclareMathOperator{\E}{\mathbb{E}}
\DeclareMathOperator{\EX}{\mathbb{E}} %
\DeclareMathOperator{\F}{\mathbb{F}}

\DeclareMathOperator{\N}{\mathbb{N}}
\DeclareMathOperator{\PR}{\mathbb{P}} %

\DeclareMathOperator{\R}{\mathbb{R}}

\DeclareMathOperator{\T}{\mathbb{T}}

\newcommand{\Z}{\mathbb{Z}} %

\DeclarePairedDelimiter{\ceil}{\lceil}{\rceil}

\DeclarePairedDelimiterX{\inner}[1]{\langle}{\rangle}{#1}
\DeclarePairedDelimiterX{\brackets}[1]{[}{]}{#1}
\DeclarePairedDelimiterX{\braces}[1]{\{}{\}}{#1}
\DeclarePairedDelimiterX{\prn}[1]{(}{)}{#1}
\DeclarePairedDelimiterX{\abs}[1]{|}{|}{#1}

\let\origbigvee\bigvee
\renewcommand{\bigvee}{\origbigvee\nolimits}

\newcommand{\enquote}[1]{``{#1}"} %

\newcommand{\defeq}{\overset{\mathrm{def}}{=\joinrel=}}
\newcommand{\one}{ \mathds{1} }
\robustify{\underset}

\def\multiset#1#2{\ensuremath{\left(\kern-.3em\left(\genfrac{}{}{0pt}{}{#1}{#2}\right)\kern-.3em\right)}}

\newcommand{\pibar}{\overline{\pi}}

\newcommand{\Crit}{\textup{Crit}}

\newcommand{\scl}{\textup{scl}}

\newcommand{\spn}{\textup{span}}

\newcommand{\GLnFq}{\textup{GL}_n(\F_q)}
\newcommand{\GL}{\textup{GL}}
\newcommand{\SL}{\textup{SL}}
\newcommand{\Grasm}{\textup{\textbf{Gr}}}

\newcommand{\rk}{\textup{rk}}

\newcommand{\Hmod}{\ensuremath{(H\le\FF)}\textup{-module}}
\newcommand{\Hom}{\textup{Hom}}

\newcommand{\stab}{\textup{stab}}

\newcommand{\acts}{\curvearrowright} %

\newcommand{\alphaSimUHomFSn}{\alpha\sim \textup{Unif}(\Hom(\FF, S_n))}
\newcommand{\alphaSimUHomFVar}[1]{\alpha\sim \textup{Unif}(\Hom(\FF, {#1}))}
\newcommand{\EHtoFVarActsVar}[2]{\EX_{H\to \FF}\brackets*{{#1}\acts {#2}}}
\newcommand{\EHtoFSnActsND}{\EHtoFVarActsVar{S_n}{\binom{[n]}{d}}}

\newcommand{\sgn}{\textup{sgn}}

\def\supp{\textup{supp}}
\newcommand{\Img}{\textup{Im}}
\newcommand{\src}{\mathfrak{s}}
\newcommand{\tar}{\mathfrak{t}}
\newcommand{\hp}{\myscr{h}}

\newcommand{\noncyc}{non-cyclic\xspace}
\newcommand{\dHam}{d_{\mathrm{Ham}}}
\newcommand{\del}{\mathrm{del}}

\makeatletter
\newcommand{\wrapinproof}{\let\par\@@par}
\patchcmd{\WF@putfigmaybe}{\global\WF@floatfalse \pagebreak}
  {\ifWF@float\else\global\WF@floatfalse\pagebreak\fi}{}
  {\PackageWarningNoLine{preamble}{The wrapfig patch failed}}
\makeatother
 
\newcommand{\FF}{\textbf{\textup{F}}}

\newcommand{\two}{{\color{red}2}\xspace}

\newcommand{\email}[1]{\href{mailto:#1}{\texttt{#1}}}

\title{Polymatroids on Free Groups}

\author{%
  Yotam Shomroni\thanks{%
    Weizmann Institute of Science, Rehovot, Israel. \email{yotam.shomroni@weizmann.ac.il}
  }%
  \\[0.4em]
  with an appendix joint with Noam Ta Shma\thanks{%
    Tel Aviv University, Israel. \email{noam.tashma@gmail.com}
  }%
}

\date{December 31, 2026}
\begin{document}
\raggedbottom

\maketitle

\begin{abstract}
    We initiate the study of polymatroids on Stallings core graphs, and prove two theorems about
    them. Then we demonstrate five applications:
    (1) prove a conjecture of Alekseev, Schneider and Thom on the asymptotic equidistribution of
    multiple word values in $S_n$;
    (2) prove the gap conjecture of Ernst-West, Puder, Seidel and the author on
    the stable $K$-primitivity rank (using a forthcoming result of Ernst-West and Puder);
    (3) prove a strong form of Reiter's conjecture on word-random subgroups of finite groups;
    (4) improve Bowen's bound on the $f$-invariant for p.m.p.\ actions of free
    groups in which a generating partition has a \noncyc stabilizer,
    deducing coalescence;
    and (5) extend the proof of Wise's $w$-cycle conjecture by Louder and Wilton
    to not-necessarily-cyclic subgroups, which gives a new proof of this
    special case of the Friedman--Mineyev theorem
    (i.e.\ the Hanna Neumann conjecture).
    In an appendix joint with Noam Ta Shma, we prove an analog of the
    \enquote{dependence theorem} by Louder and Wilton, thus further strengthening (5) for \noncyc subgroups.
    We also compute the exact decay rate of the expected number of fixed points of
    word-random subgroups, for $S_n$ and $\GLnFq$ acting transitively on sets of size
    $n^{O(1)}$ and $q^{O(n)}$, respectively.
\end{abstract}

\setcounter{tocdepth}{2} %
\tableofcontents 

\section{Introduction}
\label{section_intro}

Throughout the paper, $\FF$ denotes a fixed free group of finite rank, with
a fixed basis $B=\{x,y,\ldots\}$.
In this paper we initiate the study of
polymatroids (a concept generalizing
both matroids and joint entropy)
which are defined on
Stallings core graphs.
We prove two theorems about $\Gamma$-polymatroids, then demonstrate five applications.
Our definition of a $\Gamma$-polymatroid
(Definition~\ref{def_Gamma_polymatroid}) is, arguably, the main
contribution of this paper.
Our first theorem relates polymatroids on the core graph of a subgroup $H\le\FF$ to the following
invariant:
In \cite[Corollary~1.5]{jaikin2024free}, Jaikin-Zapirain defined, for a finitely generated
subgroup $H\le\FF$,
\begin{equation}
    \label{eq_compressed_rank}
    \pibar(H)\defeq\min\braces*{\rk(J)\,\middle|\,H\le J\le\FF},
\end{equation}
which we call the \textbf{compressed rank} of $H$.
Following Dicks and Ventura \cite{dicks1996group}, the subgroup $H$ is \textbf{compressed} if
$\rk(H)=\pibar(H)$.\footnote{For example, $\pibar(H)=\rk(H)$ whenever $\rk(H)\le2$.}
Our second theorem concerns a single word.
Then, as applications, we derive the following
results, for a finitely generated subgroup $1\ne H\le\FF$.
\begin{itemize}
\item In Section~\ref{subsec_HNC}, we extend the proof of Wise's $w$-cycle conjecture
\cite{wise2003nonpositive} by Louder and Wilton \cite{louder2014stacking} from cyclic subgroups to
all finitely generated subgroups of $\FF$ (Theorem~\ref{thm_spi_gap_unified}). For \noncyc $H$,
this gives a new proof of the bound $s\pi(H)\ge1$ on the stable primitivity rank $s\pi$
(Definition~\ref{def_stable_primitivity_rank}), a special case of the Friedman--Mineyev theorem
\cite{friedman2015sheaves,mineyev2012submultiplicativity} (the Hanna Neumann conjecture).
Jaikin-Zapirain proved the stronger bound $s\pi(H)\ge\pibar(H)-1$ in an appendix to a previous
version of this paper \cite[Theorem~C.4]{shomroniPHNC}, and we reprove it.

In Appendix~\ref{appendix_ta_shma}, joint with Noam Ta Shma, we prove an analog of the
\enquote{dependence theorem} by Louder and Wilton \cite{louder2022negative}, thus further
strengthening the bound $s\pi(H)\ge\pibar(H)-1$ for \noncyc $H$, just as the dependence theorem
strengthens Wise's conjecture.
\item In Section~\ref{subsec_spiK}, for a field $K$, we prove an analog of \eqref{eq_compressed_rank}
for modules over $K[\FF]$ (Theorem~\ref{thm_stable_K_compressed_rank}). In
Theorem~\ref{thm_spiK_gap}, as in \cite[Theorem~2.21]{shomroniPHNC}, we prove the gap conjecture of
Ernst-West, Puder, Seidel and the author on the stable $K$-primitivity rank
\cite[Appendix]{puder2023stable}, using Theorem~\ref{thm_no_lonely_edges}, a result on non-power
words from
a forthcoming paper of Ernst-West and Puder \cite{ernstwestPuderCoresInPrep}.
\item In Section~\ref{subsec_Reiter}, we prove a strong form of Reiter's conjecture \cite{reiter19}
on word-random subgroups of finite groups (Theorem~\ref{thm_reiter_conjecture}), and compute the
exact decay rate of the expected number of fixed points of word-random subgroups for transitive
actions of $S_n$ and of $\GLnFq$ on sets of size polynomial and exponential in $n$, respectively
(Theorems~\ref{thm_Sn_spibard} and~\ref{thm_spibarqd}).
\item In Section~\ref{section_f_invariant}, we improve a bound by Bowen \cite{Bowen2010FactorBound} on
the $f$-invariant of a factor of a measure preserving action of $\FF$ whenever some generating
partition of finite Shannon entropy has a \noncyc stabilizer (Theorem~\ref{thm_entropic_stabilizer_gap} and
Corollary~\ref{thm_f_factor_monotonicity}), deducing that such actions with a finite $f$-invariant
are coalescent (that is, every endomorphism of the system is an isomorphism).
\item In Section~\ref{section_entropy_Sn}, we show in Theorem~\ref{thm_entropy_restriction} that the
entropy of the restriction to $H$ of a uniformly random homomorphism $\FF\to S_n$ is
$\pibar(H)\log(n!)-O\prn[\big]{\sqrt{n}\,(\log n)^2}$ as $n\to\infty$, and deduce from it a
conjecture of Alekseev, Schneider and Thom \cite{AlekseevSchneiderThom2025} on the asymptotic
equidistribution of multiple word values in $S_n$ (Theorem~\ref{thm_AST}).
\end{itemize}

The $\Gamma$-polymatroids are not an abstraction aimed at generalizing
the applications above: they are the simplest solution we could find to Reiter's
conjecture, which requires treating the intricate dependencies that arise when
a random action of $\FF$ is restricted to a subgroup $H\le \FF$.
The other applications were discovered only afterwards.

Ideas close to polymatroids on Stallings core graphs, which inspired the
current work, appear in Reiter's thesis \cite[Chapter 3]{reiter19} and in
\cite{louder2022negative}.
Let us now describe our results in slightly more detail.
\subsubsection*{The Hanna Neumann conjecture and Wise's conjecture}
This paper intertwines several stories, the most famous of which
is about the Hanna Neumann conjecture \cite{neumann1956intersection}
from 1956,
which was strengthened by Walter Neumann in \cite{neumann2006intersections}
(and in its \underline{s}trengthened form, denoted \underline{S}HNC)
and was finally proved by Friedman
\cite{friedman2015sheaves} and Mineyev
\cite{mineyev2012submultiplicativity} independently in 2011.
Another, closely related story is about Wise's $w$-cycle conjecture \cite[Conjecture 3.3]{wise2003nonpositive}
(see also \cite{wise2005coherence}), called also the
\enquote{rank-1 Hanna Neumann conjecture},
that was proved
by
Helfer and Wise \cite{helfer2016counting}
and
by Louder and Wilton \cite{louder2014stacking}
independently.

This conjecture can be rephrased as a gap problem
regarding a function $s\pi\colon\FF\to\R_{\ge 0}\cup\{\infty\}$, where
$s\pi$ is the \textbf{stable primitivity rank}
that was defined by
Wilton in
\cite[Definition 10.6]{wilton2022rational}
(see also \cite{puder2023stable}).
We give the definition of $s\pi$ in Definition~\ref{def_stable_primitivity_rank}, but
for now, we just mention that $s\pi(w)=0$ whenever $w=u^k$ is a proper power
in $\FF$ (i.e.\ $u\in\FF$ and $k\ge 2$), and otherwise $s\pi(w)\ge 1$;
this inequality is essentially
Wise's conjecture.
Puder and the author generalized $s\pi$ to be defined on
finitely generated subgroups $H$
of $\FF$, where $s\pi(\inner{w})=s\pi(w)$ for a word $w\in\FF$.
When $\rk(H)>1$, the gap $s\pi(H)\ge 1$ is an important special case of the
Hanna Neumann conjecture, but in fact, in this special case a much better bound is available:
$s\pi(H)\ge\pibar(H)-1$, first proved by Jaikin-Zapirain in \cite[Theorem~C.4]{shomroniPHNC}.
In Theorem~\ref{thm_spi_gap_unified} we give a new proof as a special case of our main theorems
(Theorems~\ref{thm_Gamma_polymatroid_theorem}
and~\ref{thm_tight_words}).
We use the same construction of a $\Gamma$-polymatroid for both the new proof of Wise's conjecture
and the new proof of the strengthened special case of the SHNC, thus giving a somewhat unified
proof.
Denote by $\pi(H)$ the primitivity rank of $H$, defined by Puder \cite{Puder_2014} as the least rank
of a subgroup $J\le\FF$ such that $H\le J$ and $H$ is not a free factor of $J$ (see
\eqref{eq_primitivity_rank}); thus $\pi(H)\ge\pibar(H)$. The stable primitivity rank $s\pi(H)$ is
the infimum over $d\in\N$ of numbers $s\pi_d(H)\in\R_{\ge0}\cup\{\infty\}$ defined in
Definition~\ref{def_stable_primitivity_rank}. Revising \cite[Appendix~B]{shomroniPHNC}, we prove in
Theorem~\ref{thm_gen_dependence_theorem} that
$s\pi_d(H)\ge\pibar(H)-1+\prn[\big]{\pi(H)-\pibar(H)}/d$ for every $d\in\N$.
Theorem~\ref{thm_gen_dependence_theorem} is an analog of \cite[Theorem~1.16]{louder2022negative}.

Denote $[g,h]\defeq ghg^{-1}h^{-1}$.
As another motivation, the
well-known
\textbf{stable commutator length} ($\scl$)
\cite{bavard1991longueur} of a word,
\[\scl(w)\defeq \lim_{n\to\infty}\frac{1}{n}\cdot \min\braces*{g\,\middle|\, \exists u_1,v_1,\ldots, u_g,v_g\in \FF:\,\, \prod_{i=1}^g [u_i, v_i]=w^n}\in\R_{\ge 0}\cup\{\infty\}\]
satisfies $s\pi(w)\le 2\cdot \scl(w)$ for every $w\in\FF$ \cite[Corollary 4.10]{puder2023stable},
so if $w$ is not a proper power then $\scl(w)\ge 1/2$,
recovering the gap theorem from \cite[Corollary 5.2]{duncan1991genus}.

\subsubsection*{The stable $K$-primitivity rank}
Let $K$ be a field.
The \textbf{stable} $K$\textbf{-primitivity rank}
$s\pi_K$ was defined in
\cite[Definition A.2]{puder2023stable} for words, where it was also
conjectured to admit a gap $s\pi_K(w)\ge 1$ for non-power words $w$,
as opposed to proper power words $w$ for which $s\pi_K(w)=0$.
We prove this conjecture. Furthermore,
we generalize $s\pi_K$ to subgroups (see Definition~\ref{def_stable_K_primitivity_rank})
and show in Theorem~\ref{thm_spiK_gap} that
$s\pi_K(H)\ge\pibar(H)-1$.
The bound $s\pi_K(H)\ge 1$ whenever $\rk(H)>1$ is a weak $K$-analog of
the Hanna Neumann conjecture.
Let $d\in\N$. By a theorem of Cohn \cite{cohn1964free} and Lewin \cite{lewin1969free}
(Theorem~\ref{thm_cohn_lewin}), every submodule of $K[\FF]^d$ is free, of a well-defined rank. In
Theorem~\ref{thm_stable_K_compressed_rank}, an analog of \eqref{eq_compressed_rank} for
modules, we show that if $N\le K[\FF]^d$ is a finitely generated submodule and $N\cap K[H]^d$ has
codimension $d$ over $K$ in $K[H]^d$, then $\rk(N)\ge d\cdot\pibar(H)$, with equality for some such
$N$.

\subsubsection*{Reiter's conjecture}
The original motivation for this paper is Reiter's conjecture, about the
probability that a random homomorphism
$\alphaSimUHomFVar{G}$ from a free group to a finite group
maps a specific subgroup $H\le \FF$ to a specific subgroup of $G$.
It is fruitful to think of the subgroup of $G$ as the stabilizer of a point
with respect to a transitive action $G\acts X$, and then the bound conjectured by Reiter is
\begin{equation}
    \label{eq_intro_reiter}
    \E_{\alpha}\brackets*{\abs*{X^{\alpha(H)}}}
    \;\le\;\frac{\abs*{X^{t}/G}}{\abs*{X}}
    \qquad\textup{whenever }1<\rk(H)<\infty,
\end{equation}
where $X^{\alpha(H)}\subseteq X$ is the set of
$\alpha(H)$-fixed points, $t\defeq\abs*{V(\Gamma_B(H))}$ is the number of vertices of the
Stallings core graph of $H$ (Definition~\ref{def_stallings_core_graph}), and
$X^t/G$ is the set of orbits of the diagonal action of $G$ on $X^t$.
Reiter \cite[Corollary~5.6]{reiter19} proved \eqref{eq_intro_reiter} with $\abs*{X}^{1/\two}$ in
place of $\abs*{X}$, and conjectured that the \two is redundant. The author proved this conjecture in
a previous version of this paper \cite[Theorem~2.29]{shomroniPHNC}. In this version, we prove the
stronger bound
\[
    \E_{\alpha}\brackets*{\abs*{X^{\alpha(H)}}}\le\abs*{X^{t}/G}\cdot\abs*{X}^{1-\pibar(H)}
\]
(see Theorem~\ref{thm_reiter_conjecture}), another special case of
Theorem~\ref{thm_Gamma_polymatroid_theorem}. This bound is tight: by Theorem~\ref{thm_Sn_spibard}
and its proof (as in \cite[Theorem~2.28]{shomroniPHNC}), for every sequence of transitive actions of
$S_n$ on sets $X_n$ with $\abs{X_n}=n^{O(1)}$, we have $\abs{X_n^t/S_n}=O(1)$, and the expectation in
\eqref{eq_intro_reiter} is $\Theta\prn[\big]{\abs{X_n}^{1-\pibar(H)}}$, as $n\to\infty$; by
Theorem~\ref{thm_spibarqd} and its proof, for every prime power $q$, the same holds for every sequence
of transitive actions of $\GLnFq$ on sets $X_n$ with $\abs{X_n}=q^{O(n)}$.

\subsubsection*{Bowen's $f$-invariant}
It is somewhat surprising that
Theorem~\ref{thm_Gamma_polymatroid_theorem}
is relevant also for measurable dynamics.
Let $\FF$ act on a probability space $(X,\mathcal{X},\mu)$ by measure
preserving transformations.
A partition $\alpha$ of $X$ into countably many measurable pieces is
\textbf{generating} if the pieces of $\alpha$ and of its translates $g\alpha$
(for $g\in \FF$)\footnote{
    Here $g\alpha\defeq\braces*{g.C: C\in \alpha}$, so $g\alpha=\alpha$ means
    that $g$ permutes the pieces of $\alpha$.
} separate almost all points, and its \textbf{Shannon entropy} is
$\mathcal{H}_\mu(\alpha)\defeq-\sum_{C\in \alpha}\mu(C)\log\mu(C)$.
The \textbf{join} $\alpha\vee\beta$ of two partitions is the partition into
the sets $C\cap C'$ with $C\in \alpha$ and $C'\in \beta$, and
$\bigvee_{i=1}^k\alpha_i$ is defined inductively.
For such a partition $\alpha$ with $\mathcal{H}_\mu(\alpha)<\infty$, Bowen
\cite{Bowen2010Invariant} defined the $f$\textbf{-invariant}
\[ f_{\FF}(X,\mu)\defeq\inf_{n\ge 0}
\Phi_B\prn[\big]{\bigvee_{g\in \B_n}g\alpha},
\qquad
\Phi_B(\beta)\defeq (1-2|B|)\mathcal{H}_\mu(\beta)
+\sum_{b\in B}\mathcal{H}_\mu(\beta\vee b^{-1}\beta), \]
where $\B_n\subseteq \FF$ is the ball
$\braces*{b_1\cdots b_n\mid b_i\in B\cup B^{-1}\cup\{1\}}$;
$f_{\FF}(X,\mu)$ does not depend on the choice of $\alpha$
\cite[Theorem 5.3]{Bowen2009AbramovRohlin}, and with it Bowen distinguished
Bernoulli shifts over $\FF$ \cite{Bowen2010Invariant}, answering
a question of Ornstein and Weiss.

For a \textbf{factor} $\pi\colon (X,\mathcal{X},\mu)\to (Y,\mathcal{Y},\nu)$, that is, a
quotient by an $\FF$-invariant $\sigma$-algebra, Bowen
\cite[Theorem 1.7]{Bowen2010FactorBound} proved that
$f_{\FF}(Y,\nu)\ge f_{\FF}(X,\mu)-\mathcal{H}_\mu(\alpha)$ when $\alpha$ is finite
and $Y$ has a finite generating partition.

Denote $\stab_{\FF}(\alpha)\defeq\braces*{g\in \FF: g\alpha=\alpha}$, and extend the compressed rank
$\pibar$, defined in \eqref{eq_compressed_rank}, to every subgroup of $\FF$: the least rank of a subgroup of $\FF$
containing it.
We show (Theorem~\ref{thm_entropic_stabilizer_gap}
and Corollary~\ref{thm_f_factor_monotonicity}) that if $f_{\FF}(X,\mu)$ and $f_{\FF}(Y,\nu)$ are
finite real numbers, then
\[ f_{\FF}(Y,\nu)\ge f_{\FF}(X,\mu)
+\prn[\big]{\pibar(\stab_{\FF}(\alpha))-1}\cdot\mathcal{H}_\mu\prn*{\alpha\mid \pi^{-1}(\mathcal{Y})}, \]
where $\mathcal{H}_\mu(\cdot\mid\cdot)$ is the conditional Shannon entropy
\eqref{eq_conditional_entropy}, which is strictly positive unless $\pi$ is an
isomorphism modulo null sets.
In particular, as in \cite[Corollary~2.34]{shomroniPHNC}, if $f_{\FF}(X,\mu)$ is finite and
$\stab_{\FF}(\alpha)$ is \noncyc, so that $\pibar(\stab_{\FF}(\alpha))\ge2$, then the action
$\FF\acts(X,\mathcal{X},\mu)$ is \textbf{coalescent}:
every measure preserving $\FF$-equivariant endomorphism of it is invertible
modulo null sets.
The stabilizer hypothesis holds, for instance, for every stationary process on
$A^{H\backslash \FF}$ with $H\le \FF$ \noncyc and with finite entropy at each coordinate.

There is an exact earlier result for finite-to-one factors: if $X$ is ergodic and
$X\to Y$ is almost everywhere $n$-to-one, then
$f_{\FF}(Y,\nu)=f_{\FF}(X,\mu)+(\rk(\FF)-1)\log n$ whenever both sides are
defined \cite[Corollary 1.4]{Bowen2009AbramovRohlin}. Hence, if $\rk(\FF)>1$, every
almost everywhere $n$-to-one endomorphism of an ergodic action with finite
$f$-invariant satisfies $n=1$.
In contrast, Austin, Glasner, Thouvenot and Weiss proved in
\cite[Theorem 1.4]{AustinGlasnerThouvenotWeiss2023} that an ergodic $\Z$-system of finite positive
entropy is never coalescent.

\subsubsection*{Asymptotic equidistribution of word values in symmetric groups}
In \cite[Conjecture~3]{AlekseevSchneiderThom2025}, Alekseev, Schneider and Thom conjectured that
if $w_1,\ldots,w_d\in\FF$ generate a compressed subgroup $H$ of rank $d$, then, for
$\alphaSimUHomFSn$, the distribution of $(\alpha(w_1),\ldots,\alpha(w_d))$ tends to the uniform
distribution on $S_n^d$ as $n\to\infty$, in the Kantorovich--Rubinstein distance for the normalized
Hamming distance on $S_n^d$. The normalized Hamming distance between two tuples
$\vec\sigma=(\sigma_j)_{j\in[d]}$ and $\vec\tau=(\tau_j)_{j\in[d]}$ in $S_n^d$ is
$\dHam(\vec\sigma,\vec\tau)\defeq{\sum_{j=1}^d\abs{\{i\in[n]:i.\sigma_j\ne i.\tau_j\}}/n}$, and the
Kantorovich--Rubinstein distance between two distributions on $S_n^d$ is the minimum of
$\E[\dHam(\vec\sigma,\vec\tau)]$ over the random tuples $\vec\sigma$ and $\vec\tau$ in $S_n^d$ defined
on one probability space with these two distributions.

Equivalently, the conjecture states that there are probability spaces, one for every $n\in\N$, on
which the tuple $(\alpha(w_1),\ldots,\alpha(w_d))$ and a uniformly random tuple
$(\sigma_1,\ldots,\sigma_d)\in S_n^d$ are defined, such that the expected size of the set
$\{i\in[n]:i.\alpha(w_j)\ne i.\sigma_j\text{ for some }j\in[d]\}$ is $o(n)$ as $n\to\infty$. In
\cite[Corollary~1.3 and Proposition~4.6]{AlekseevSchneiderThom2025}, they proved it for $d=1$, for
the pairs $(x,y^k)$ with $0\ne k\in\Z$, and for $(x,yxy^{-1})$.

We prove this conjecture in
Theorem~\ref{thm_AST}, as a consequence of Theorem~\ref{thm_entropy_restriction}: for every $n\ge2$
and $\alphaSimUHomFSn$, the entropy $\mathcal{H}(\alpha{\restriction}_H)$ of the restriction of
$\alpha$ to $H$ satisfies
$0\le\pibar(H)\log(n!)-\mathcal{H}(\alpha{\restriction}_H)\le C_H\sqrt{n}\,(\log(n+\nobreak1))^2$ for
some $C_H\in\R$ that depends only on $H$ (Theorem~\ref{thm_entropy_restriction} holds for every
finitely generated subgroup of $\FF$). In Corollary~\ref{cor_AST_effective}, we bound the
Kantorovich--Rubinstein distance in the conjecture by $\sqrt{2d\,C_H}\,n^{-1/4}\log(n+1)$.
The case of a single word is much simpler, as it suffices to bound the probability that
$\alpha(w_1)$ has many small cycles
\cite[Proposition~2.3 and the proof of Theorem~1.2]{AlekseevSchneiderThom2025}; the $d\ge2$ case is
much harder. For example, in \cite[Remark~4.7]{AlekseevSchneiderThom2025}, they mentioned the pair
$(x,y^2xy^{-1})$ as an unsolved example.

\subsection*{The \texorpdfstring{$\Gamma$}{Γ}-polymatroid theorem}
\label{subsec_Gamma_poly_thm}

We now state our main definition (Definition~\ref{def_Gamma_polymatroid}) and two main theorems,
Theorems~\ref{thm_Gamma_polymatroid_theorem}
and~\ref{thm_tight_words}.
Denote by $\chi(\Gamma)\defeq\abs{V(\Gamma)}-\abs{E(\Gamma)}$ the \textbf{Euler
characteristic} of a finite graph $\Gamma$.
Given a finite connected graph $\Gamma$
with a distinguished vertex $v_0$,
the fundamental group $\pi_1(\Gamma, v_0)$
is free of rank $1-\chi(\Gamma)$.
In order to study subgroups of $\FF$,
Stallings \cite[5.4 and 7.2]{Stallings1983TopologyOF} introduced
a family of
graphs with $B$-labeled edges, called \enquote{Stallings core graphs}.
In \cite[\nopp 5.4]{Stallings1983TopologyOF}, a subgroup was represented by a graph with a base
vertex; the \enquote{core-graphs} defined in \cite[\nopp 7.2]{Stallings1983TopologyOF}, like the Stallings
core graphs in Definition~\ref{def_stallings_core_graph}, have no base vertex.

\begin{definition}
    \label{def_stallings_core_graph}
    A $B$\textbf{-graph} is a directed graph $\Gamma$ with $B$-labels
    (letters) on the edges,
    such that
    no two incident edges
    have the same label and direction;
    loops and multiple edges with the same endpoints are allowed.
    The \textbf{degree} of a vertex is the number of edge-ends at it.
    A finite $B$-graph is a \textbf{core graph} if every vertex has degree at
    least $2$, and a \textbf{Stallings core graph} if, moreover, it is non-empty
    and connected.
    The \textbf{core} of a $B$-graph is the union of all its non-trivial cyclically
    non-backtracking closed walks; for a finite $B$-graph, it is the largest subgraph that is a
    core graph.
\end{definition}

We denote by $\Omega_B$ the
Stallings core graph
with one vertex
$v_B$ and a $b$-labeled
(directed) loop for every $b\in B$
(a \enquote{bouquet}).
A \textbf{morphism} of $B$-graphs is a map of directed graphs that preserves the labels.
Every $B$-graph $\Gamma$ admits a unique
morphism $\eta\colon\Gamma\to\Omega_B$.
Given a vertex $v_0\in V(\Gamma)$,
the induced map on fundamental groups
$\eta_*\colon\pi_1(\Gamma,v_0)
\to \pi_1(\Omega_B,v_B)=\FF$
is injective, as every word in $\FF$ can be read
from $v_0$ along at most one path, so we
identify $\pi_1(\Gamma,v_0)$ with a subgroup of $\FF$.
For example, in
Example~\ref{example_counting_graph_morphisms}
there are 2 Stallings core graphs
with labels
$B=\{{\red x},{\blue y}\}$;
the graph $\Gamma$
has $\pi_1(\Gamma,v_0)
=\inner{{\red x}{\blue y}{\red x},
{\blue y}{\red x^2}}\le\FF$.
There is a bijective correspondence
$\Gamma\leftrightarrow \eta_*\pi_1(\Gamma)^{\FF}$
between
Stallings core graphs, up to isomorphism,
and conjugacy classes of non-trivial finitely generated subgroups of $\FF$.

For a finitely generated subgroup $H\le\FF$, the \textbf{Schreier graph}
$H\backslash\textup{Cay}(\FF,B)$ is the graph with vertices $\braces*{Hg: g\in \FF}$ and a
$b$-labeled edge $Hg\to Hgb$ for every $b\in B$ and every coset $Hg$; we denote its core by
$\Gamma_B(H)$. If $H\ne1$, then $\Gamma_B(H)$ is the Stallings core graph that
corresponds to the conjugacy class of $H$, and $\Gamma_B(1)$ is empty.
For every vertex $v$ of $\Gamma_B(H)$, the subgroup $\pi_1(\Gamma_B(H),v)$ is conjugate to $H$. As the
quantities in this paper that depend on a subgroup of $\FF$ do not change under conjugation, we often
replace $H$ by $\pi_1(\Gamma_B(H),v)$ without mention.
For $1\ne w\in\FF$, the graph $\Gamma_B(\inner{w})$ is a \textbf{cycle}: it is topologically a
circle.

Given a
$B$-graph $\Gamma$,
let us denote by $\src,\tar\colon E(\Gamma)\to V(\Gamma)$
the \textbf{s}ource and \textbf{t}arget maps,
that map an edge to its endpoints.
For every $b\in B$, denote by $E_b(\Gamma)$
the set of $b$-labeled edges;
by definition, the restrictions
of $\src,\tar$ to $E_b(\Gamma)$
are injective.
The maps $\src$ and $\tar$ of every directed graph are defined in the same way. A map
$\eta\colon\Gamma\to\Delta$ of directed graphs is an \textbf{immersion} if $\src$ and $\tar$ are
injective on $\eta^{-1}(e)$ for every edge $e$ of $\Delta$; every morphism of $B$-graphs is an
immersion, as it preserves the labels.

Polymatroids were defined in \cite{edmonds1970submodular};
see also \cite{schrijver2003combinatorial}
for a comprehensive reference.

\begin{definition}
    \label{def_polymatroid}
    A \textbf{polymatroid}
    on a set $V$ is a function
    $\hp\colon 2^{V}\to \R$ satisfying
    $\hp(\emptyset)=0$, which is increasing
    (if $A\subseteq A'$ then $\hp(A)\le \hp(A')$)
    and submodular:
    $\hp(A)
    +\hp(A')
    \ge \hp(A\cup A')
    +\hp(A\cap A')$.
\end{definition}

For a polymatroid $\hp\colon 2^{V}\to \R$ and $V'\subseteq V$,
we denote by $\hp\restriction_{V'}$ the restriction of $\hp$ to $V'$.

\begin{example}
    \label{example_polymatroids_as_unions}
    If $\{S_i\}_{i\in V}$
    is a family of
    subsets of a finite set, and
    $\hp(A) = |\bigcup_{i\in A} S_i|$ for every $A\subseteq V$,
    or $\{S_i\}_{i\in V}$ is
    a family of subspaces of a finite dimensional vector space,
    and $\hp(A) = \dim(\sum_{i\in A} S_i)$,
    then $\hp$ is a polymatroid on $V$.
\end{example}

The following definition is fundamental in this work.

\begin{definition}
    \label{def_Gamma_polymatroid}
    Let $\Gamma$ be a finite $B$-graph.
    A \textbf{$\Gamma$-polymatroid}
    is a polymatroid $\hp$ on $V(\Gamma)$, such that
    for every
    $b\in B$ and every subset
    $E'\subseteq E_b(\Gamma)$ of edges,
    $\hp(\src(E'))=\hp(\tar(E'))$; we call this value $\hp(E')$.
    The \textbf{Euler characteristic}\footnote{
        Not to be confused with the characteristic polynomial of a
        polymatroid, which is often similarly denoted, but does not appear in this paper.
    } of $\hp$ is
        \[\chi(\hp)\defeq \hp(V(\Gamma))-\sum_{b\in B} \hp(E_b(\Gamma)).\]
\end{definition}

In a previous version of this paper \cite[Definition~1.6]{shomroniPHNC}, these polymatroids were
defined for Stallings core graphs
$\Gamma$ and called $B$-invariant $\Gamma$-polymatroids, as the name $\Gamma$-polymatroid was used
there for a more general notion, which we do not use.
Observe that if $\Gamma$ is connected, then $\hp(\{v\})=\hp(\{u\})$ for every $u,v\in V(\Gamma)$.

\begin{theorem}[The $\Gamma$-polymatroid theorem]
    \label{thm_Gamma_polymatroid_theorem}
    Let $\Gamma$ be a finite connected $B$-graph, let $v_0\in V(\Gamma)$, denote
    $H\defeq\pi_1(\Gamma,v_0)\le\FF$, and let $\hp$ be a $\Gamma$-polymatroid with $\hp(\{v\})=1$ for
    every $v\in V(\Gamma)$. Then $\chi(\hp)\le1-\pibar(H)$.
\end{theorem}

By scaling, for $\Gamma$ and $H$ as in Theorem~\ref{thm_Gamma_polymatroid_theorem}, we have
$\chi(\hp)\le(1-\pibar(H))\cdot\hp(\{v\})$ for every $\Gamma$-polymatroid $\hp$ and every
$v\in V(\Gamma)$.\footnote{If $\hp(\{v\})=0$, then $\hp=0$ by submodularity.}

For every Stallings core graph $\Gamma$, the bound of Theorem~\ref{thm_Gamma_polymatroid_theorem} is
attained. Indeed, let $J\le\FF$ be a subgroup with
$H\le J$ and $\rk(J)=\pibar(H)$, and let $\Delta\defeq\Gamma_B(J)$. For $u\in V(\Gamma)$, let
$g_u\in\FF$ be an element read along a path from $v_0$ to $u$. As $H\le J$, the coset $Jg_u$ does not
depend on the path, and $u\mapsto Jg_u$ is a morphism $\eta$ from $\Gamma$ to the Schreier graph of
$J$; as $\Gamma$ is a core graph, $\eta(\Gamma)\subseteq\Delta$.
By Example~\ref{example_polymatroids_as_unions}, $\hp'(U)\defeq\abs{\eta(U)}$, for $U\subseteq V(\Gamma)$,
is a polymatroid; it is a $\Gamma$-polymatroid with $\hp'(\{v\})=1$ for every $v\in V(\Gamma)$, and
with $\hp'(E')=\abs{\eta(E')}$ for every $b\in B$ and every $E'\subseteq E_b(\Gamma)$, as $\src$ and
$\tar$ are injective on $E_b(\Delta)$. Hence
$\chi(\hp')=\chi(\eta(\Gamma))\ge\chi(\Delta)=1-\pibar(H)$, as $\eta(\Gamma)$ is a connected subgraph
of the Stallings core graph $\Delta$, and, by Theorem~\ref{thm_Gamma_polymatroid_theorem}, equality
holds.

The following definition appears in the literature
under the terms
\enquote{tight} \cite[Section 3]{matuvs2016entropy},
\enquote{compact} {\cite[Lemma 3.3]{jowett2016connectivity}}
and \enquote{coloopless} (in the context of matroids).

\begin{definition}
    \label{def_tight_polymatroid}
    A polymatroid $\hp$ on $V$ is called
    \textbf{tight}
    if
    $\hp(V\setminus \{v\})
    =\hp(V)$
    for every $v\in V$. %
\end{definition}

\begin{example}
    \label{example_tight_polymatroids}
If $\{S_i\}_{i\in V}$
is a family of
subsets of a finite set, then
$\hp(A) = |\bigcup_{i\in A} S_i|$
is tight if and only if every $S_i$ is contained in $\bigcup_{j\ne i} S_j$,
or equivalently,
every element of the union $\bigcup_{i\in V} S_i$
belongs to at least two of the subsets $S_i$.

As another example, if $\{S_i\}_{i\in V}$
is a family of vectors in a vector space, then
$\hp(A) = \dim\spn\{S_i\}_{i\in A}$
is tight if and only if
every vector is dependent on the others.
More generally, if $\{S_i\}_{i\in V}$
is a family of subspaces of a finite dimensional vector space,
then $\hp(A) = \dim(\sum_{i\in A} S_i)$
is tight if and only if every subspace is contained in the sum of the others.
\end{example}

\begin{theorem}[{\cite[Theorem~1.7]{shomroniPHNC}}]
    \label{thm_tight_words}
    Let $1\ne w\in\FF$ be a non-power, let $\Gamma\defeq\Gamma_B(\inner{w})$, and let $\hp$ be a
    tight $\Gamma$-polymatroid with $\hp(\{v\})=1$ for every $v\in V(\Gamma)$. Then
    $\chi(\hp)\le-1$.
\end{theorem}

\subsection*{Overview of the paper}
\label{subsec_overview}

In Section~\ref{section_proof_of_Gamma_poly_thm} we prove
Theorems~\ref{thm_Gamma_polymatroid_theorem} and~\ref{thm_tight_words}; the rest of the paper
uses only their statements, not their proofs.
In Section~\ref{section_Gamma_poly_Thm_and_Apps} we derive from them the five applications, one per
subsection. In the following graph, an arrow from one part of the paper to another means that the
second depends on the first.
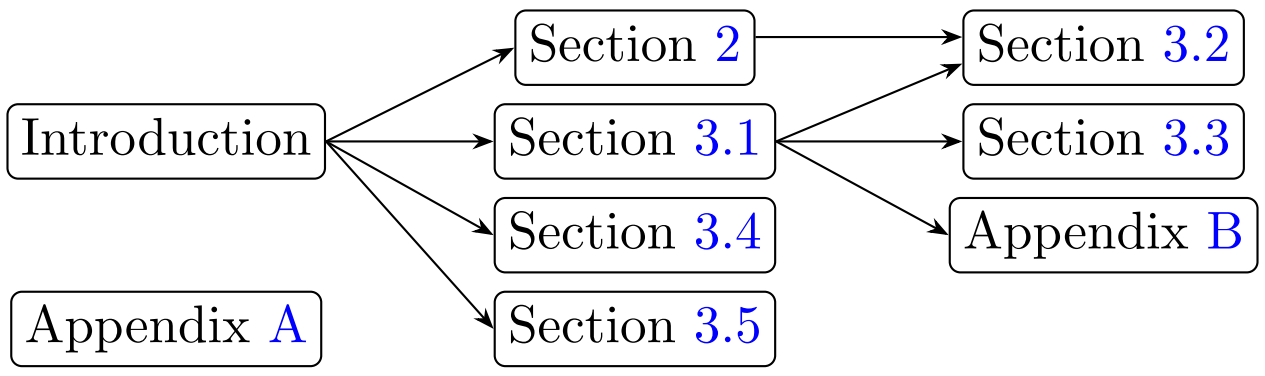
\begin{center}
\begin{tikzpicture}[x=3.1cm,y=0.62cm,
    part/.style={draw,rounded corners=2pt,font=\small,inner sep=2.5pt,text height=7pt,
        text depth=2pt},
    dep/.style={-{Stealth[length=4pt]}}]
    \node[part] (I)   at (0,0.5)  {Introduction};
    \node[part] (AA)  at (0,-1.5) {Appendix~\ref{appendix_random_words_gen_A_n}};
    \node[part] (S2)  at (1,1.5)  {Section~\ref{section_proof_of_Gamma_poly_thm}};
    \node[part] (S31) at (1,0.5)  {Section~\ref{subsec_HNC}};
    \node[part] (S34) at (1,-0.5) {Section~\ref{section_f_invariant}};
    \node[part] (S35) at (1,-1.5) {Section~\ref{section_entropy_Sn}};
    \node[part] (S32) at (2,1.5)  {Section~\ref{subsec_spiK}};
    \node[part] (S33) at (2,0.5)  {Section~\ref{subsec_Reiter}};
    \node[part] (AB)  at (2,-0.5) {Appendix~\ref{appendix_ta_shma}};
    \draw[dep] (I.east) -- (S2.west);
    \draw[dep] (I.east) -- (S31.west);
    \draw[dep] (I.east) -- (S34.west);
    \draw[dep] (I.east) -- (S35.west);
    \draw[dep] ([yshift=2pt]S2.east) -- ([yshift=2pt]S32.west);
    \draw[dep] (S31.east) -- ([yshift=-3pt]S32.west);
    \draw[dep] (S31) -- (S33);
    \draw[dep] (S31.east) -- (AB.west);
\end{tikzpicture}
\end{center}
In Section~\ref{subsec_HNC}, we define pullbacks and recall the stable primitivity rank;
Section~\ref{subsec_spiK} also uses two properties of $\Gamma$-polymatroids from
Section~\ref{section_proof_of_Gamma_poly_thm}.
Appendix~\ref{appendix_random_words_gen_A_n}
records a yet-unpublished observation by Doron Puder, confirming a conjecture of Alex Lubotzky
about generation of alternating groups by non-commuting words; we thank Doron Puder for kindly
allowing us to include it here.

The paper ends with a
\hyperref[appendix_polymatroid_table]{table} of the $\Gamma$-polymatroids constructed in this paper
and a \hyperref[appendix_glossary]{glossary} of notation.

\subsection*{Acknowledgements}
I wish to thank Doron Puder, Alex Lubotzky, Danielle Ernst-West, and Matan Seidel for helpful
conversations. Special thanks go to Noam Ta Shma for his tremendous help; to Doron Puder for
Appendix~\ref{appendix_random_words_gen_A_n}; to Andrei Jaikin-Zapirain for his proof in
\cite[Appendix~C]{shomroniPHNC}; to Avichai Marmor for many hours of joint work in
2023 on Reiter's conjecture for $S_n$; and to Asael Reiter for his truly enthralling thesis.
This paper was supported by the European Research Council (ERC) under the European Union's
Horizon~2020 research and innovation programme (grant agreement No.~882751).

\paragraph{AI Disclosure.} Most of the ideas in the paper are the author's own.
As opposed to the previous version \cite{shomroniPHNC}, in which no idea depended on AI tools, the
main theorem in this paper (although conjectured by the author, who proved it in many special cases
(in particular for $\pibar(H)=2$), tried to prove it in general for months,
and wrote research proposals about it) was eventually proved by OpenAI's ChatGPT~6.
We give this proof on
pages~\pageref{section_proof_of_Gamma_poly_thm}--\pageref{end_of_proof_Gamma_poly_thm}.
Moreover, ChatGPT~5 found the relation to Bowen's $f$-invariant, and ChatGPT~6 non-trivially
corrected the author's proof idea for the asymptotical equidistribution conjecture
(Theorem~\ref{thm_AST}), and proved Observation~\ref{lemma_pibar_fg_subgroups}.
The author also used Claude Opus~5 to edit, review, find references, and fill in some technical
details. The author takes full responsibility for the entire content of this paper.

\section[Proofs of the main theorems (\getrefnumber{thm_Gamma_polymatroid_theorem} and
\getrefnumber{thm_tight_words})]{Proofs of the main theorems (\ref{thm_Gamma_polymatroid_theorem}
and~\ref{thm_tight_words})}
\label{section_proof_of_Gamma_poly_thm}

\subsection*{Partitions of a polymatroid}

In the proof of Theorem~\ref{thm_Gamma_polymatroid_theorem}, the blocks of the partitions of
Definition~\ref{def_optimal} below are the vertices and the edges of graphs that the $B$-graph
$\Gamma$ maps onto. In
\cite[Chapter~12]{narayanan1997submodular}, Narayanan studied these partitions; their use for
Theorem~\ref{thm_Gamma_polymatroid_theorem} is new.

\begin{definition}[{cf.\ \cite[Definition~12.3.1]{narayanan1997submodular}}]
    \label{def_optimal}
    Let $\hp$ be a polymatroid on a finite set $V$, let $\lambda\in\R$, and let $U\subseteq V$. A
    partition $\mathcal{P}$ of $U$ is \textbf{$\lambda$-optimal} (for $\hp$) if it minimizes
    $\sum_{C\in\mathcal{P}}\prn{\hp(C)-\lambda}$ over all partitions of $U$. Denote by
    $n_\lambda(\hp)$ the largest number of blocks of a $\lambda$-optimal partition of $V$.
\end{definition}

In \cite[Definition~12.3.1]{narayanan1997submodular}, the set of the partitions of $V$ that are
$\lambda$-optimal for some $\lambda\in\R$ was called \enquote{the principal lattice of partitions of
$\hp$}. It will play an important role in our proof.

\begin{lemma}[{cf.\ \cite[before Theorem~13.8.1]{narayanan1997submodular}}]
    \label{lem_refine}
    Let $\hp$ be a polymatroid on a finite set $V$, let $\lambda\in\R$, and let
    $U\subseteq U'\subseteq V$. Let $\mathcal{Q}$ be a $\lambda$-optimal partition of $U$ with
    $n_\lambda(\hp\restriction_U)$ blocks, and let $\mathcal{P}$ be a $\lambda$-optimal partition of
    $U'$. Then every block of $\mathcal{Q}$ is contained in a block of $\mathcal{P}$.
\end{lemma}

Narayanan stated Lemma~\ref{lem_refine} for two partitions that both have the largest number of
blocks, as a consequence of \cite[Theorem~12.2.3]{narayanan1997submodular}, which states that, for
every $\lambda$-optimal partition $\mathcal{Q}$ of $U$, there is a $\lambda$-optimal partition
$\mathcal{P}$ of $U'$ such that every block of $\mathcal{Q}$ is contained in a block of
$\mathcal{P}$. Our proof combines the proof of \cite[Theorem~12.2.3]{narayanan1997submodular}
with \cite[Lemma~12.2.1]{narayanan1997submodular}, which implies the inequality \eqref{eq_merge}
(see below), and with the argument of \cite[Lemma~12.2.2(ii)]{narayanan1997submodular}, which proves
the inequality \eqref{eq_split} (see below).

\begin{figure}[ht]
\centering
\begin{minipage}[c]{0.4\textwidth}
\centering
\begin{tikzpicture}[scale=0.62, every node/.style={font=\small}]
    \fill[blue,opacity=0.2] (0,0.7) rectangle (6,3.4);
    \fill[yellow,opacity=0.55,rounded corners=3pt] (0.3,1.0) rectangle (1.9,3.1);
    \draw[rounded corners=3pt] (0.3,1.0) rectangle (1.9,3.1);
    \foreach \y in {0.7,1.6,2.5,3.4} \draw[gray] (0,\y) -- (6,\y);
    \draw[dashed] (2.2,0) -- (2.2,4.2);
    \draw[thick] (6,0) -- (6,4.2);
    \draw[thick] (0,0) rectangle (7.6,4.2);
    \node at (4.1,2.95) {$B_1$};
    \node at (4.1,2.05) {$B_2$};
    \node at (4.1,1.15) {$B_3$};
    \node at (1.1,2.8) {$C_1$};
    \node at (1.1,2.05) {$C_2$};
    \node at (1.1,1.3) {$C_3$};
    \draw[|-|] (-0.3,1.0) -- node[left] {$C$} (-0.3,3.1);
    \draw[|-|] (6.3,0.7) -- node[right] {$B$} (6.3,3.4);
    \draw[|-|] (0,4.5) -- node[above] {$U$} (2.2,4.5);
    \draw[|-|] (0,-0.3) -- node[below] {$U'$} (6,-0.3);
    \node[anchor=north east] at (7.6,-0.05) {$V$};
\end{tikzpicture}
\end{minipage}\hfill
\begin{minipage}[c]{0.56\textwidth}
\caption{The sets in the proof of Lemma~\ref{lem_refine}, for ${k=3}$: the block $C\subseteq U$
of $\mathcal{Q}$ intersects the blocks $B_1$, $B_2$ and $B_3$ of $\mathcal{P}$ (blue) in the sets
$C_1$, $C_2$ and $C_3$ (yellow).}
\label{fig_refine}
\end{minipage}
\end{figure}
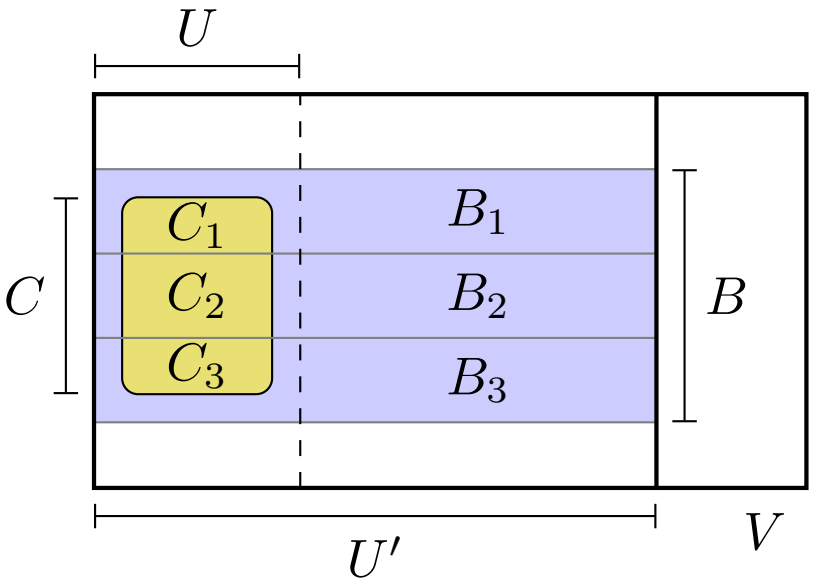

\begin{proof}
    Assume, towards a contradiction, that a block $C$ of $\mathcal{Q}$ is not contained in any
    block of $\mathcal{P}$, let $B_1,\ldots,B_k$ be the blocks of $\mathcal{P}$ that intersect $C$,
    and denote $B\defeq B_1\cup\cdots\cup B_k$ (Figure~\ref{fig_refine}). As $\emptyset\ne
    C\subseteq U'$, we have $k\ge2$ and $C\subseteq B$, and the sets $C_i\defeq C\cap B_i$, for
    $1\le i\le k$, form a partition of $C$. Let $\mathcal{Q}'$ be the partition of $U$ obtained from
    $\mathcal{Q}$ by replacing the block $C$ by $C_1,\ldots,C_k$. As $\mathcal{Q}'$ has more blocks
    than $\mathcal{Q}$, it is not $\lambda$-optimal; as $\mathcal{Q}$ is $\lambda$-optimal and differs
    from $\mathcal{Q}'$ only in the blocks $C$ and $C_1,\ldots,C_k$,
    \begin{equation}
        \label{eq_split}
        \hp(C)-\lambda<\sum_{i=1}^k\prn{\hp(C_i)-\lambda}.
    \end{equation}
    As the sets $B_1,\ldots,B_k$ are pairwise disjoint and intersect $C$, by
    \cite[Lemma~12.2.1]{narayanan1997submodular}, we have
    $\sum_{i=1}^k\hp(B_i)+\hp(C)\ge\sum_{i=1}^k\hp(C_i)+\hp(B\cup C)$. As $C\subseteq B$, this is
    the inequality\footnote{
        Indeed, for $0\le i\le k$, denote $X_i\defeq B_1\cup\cdots\cup B_i\cup C$, so that $X_0=C$
        and $X_k=B$. For $1\le i\le k$, by submodularity for $B_i$ and $X_{i-1}$, whose union is
        $X_i$ and whose intersection is $C_i$ (as $B_i$ is disjoint from $B_1\cup\cdots\cup
        B_{i-1}$), we have $\hp(X_i)-\hp(X_{i-1})\le\hp(B_i)-\hp(C_i)$. The sum of these $k$
        inequalities is $\hp(B)-\hp(C)\le\sum_{i=1}^k\prn{\hp(B_i)-\hp(C_i)}$, which is
        \eqref{eq_merge}.
    }
    \begin{equation}
        \label{eq_merge}
        \sum_{i=1}^k\hp(C_i)-\hp(C)\le\sum_{i=1}^k\hp(B_i)-\hp(B).
    \end{equation}
    Merging the blocks $B_1,\ldots,B_k$ of $\mathcal{P}$ into one block changes
    $\sum_{C'\in\mathcal{P}}\prn{\hp(C')-\lambda}$ by
    \[
        \hp(B)-\sum_{i=1}^k\hp(B_i)+(k-1)\lambda
        \overset{\eqref{eq_merge}}{\le}
        \hp(C)-\sum_{i=1}^k\hp(C_i)+(k-1)\lambda
        \overset{\eqref{eq_split}}{<}0.
    \]
    Hence $\mathcal{P}$ is not $\lambda$-optimal, a contradiction.
\end{proof}

\begin{lemma}
    \label{lem_integral}
    Let $\hp$ be a polymatroid on a finite set $V$, and let $c\in\R_{\ge0}$ with $\hp(\{v\})=c$ for
    every $v\in V$. Then $\hp(V)=\int_0^c n_\lambda(\hp)\,d\lambda$.
\end{lemma}

\begin{proof}
    For a partition $\mathcal{P}$ of $V$, denote by $\kappa_{\mathcal{P}}\colon\R\to\R$ the
    function $\lambda\mapsto\sum_{C\in\mathcal{P}}\hp(C)-\lambda\abs{\mathcal{P}}$,
    and for $\lambda\in\R$, denote by $\kappa(\lambda)$ the minimum of $\kappa_{\mathcal{P}}(\lambda)$
    over the partitions $\mathcal{P}$ of $V$, so that $\mathcal{P}$ is $\lambda$-optimal if and only
    if $\kappa_{\mathcal{P}}(\lambda)=\kappa(\lambda)$ (Figure~\ref{fig_integral} shows an example).
    First, $\kappa(0)=\hp(V)$ and $\kappa(c)=0$. Indeed, by submodularity and as $\hp(\emptyset)=0$,
    every partition $\mathcal{P}$ of $V$ satisfies $\kappa_{\mathcal{P}}(0)\ge\hp(V)$, with equality
    for the partition with one block. As $\hp$ is increasing, $\hp(C)\ge c$ for every non-empty
    $C\subseteq V$, so $\kappa_{\mathcal{P}}(c)\ge0$ for every partition $\mathcal{P}$ of $V$, with
    equality for the partition of $V$ into singletons.

    Second, $\kappa$ is the minimum of the finitely many functions $\kappa_{\mathcal{P}}$, so it is
    continuous. Two of these functions with different slopes agree at exactly one number; let
    $\lambda\in\R$ be different from all these finitely many numbers. The functions
    $\kappa_{\mathcal{P}}$ for the $\lambda$-optimal partitions $\mathcal{P}$ of $V$ all equal
    $\kappa(\lambda)$ at $\lambda$, so these partitions have the same number of blocks,
    $n_\lambda(\hp)$, and define the same function $\kappa_{\mathcal{P}}$. For every other partition
    $\mathcal{Q}$ of $V$, we have $\kappa_{\mathcal{Q}}(\lambda)>\kappa(\lambda)$, and hence, by
    continuity, $\kappa_{\mathcal{Q}}$ is larger than this common function near $\lambda$. Hence
    $\kappa$ is affine near every such $\lambda$, with slope $-n_\lambda(\hp)$, and as $\kappa$ is
    continuous,
    \[
        \hp(V)=\kappa(0)-\kappa(c)=\int_0^cn_\lambda(\hp)\,d\lambda.
        \qedhere
    \]
\end{proof}

\subsection*{Proof of Theorem~\ref{thm_Gamma_polymatroid_theorem}}

\begin{proof}
    We show that $\chi(\hp)$ is an integral over $\lambda\in[0,1]$ of the Euler characteristics of
    graphs that $\Gamma$ maps onto, and bound each of them by $1-\pibar(H)$. For $b\in B$, denote by
    $\hp^b$ the function $E'\mapsto\hp(E')$ on the subsets of $E_b(\Gamma)$
    (Definition~\ref{def_Gamma_polymatroid}); it is a polymatroid on $E_b(\Gamma)$, as $\src$ is
    injective on $E_b(\Gamma)$. As $\hp^b(\{e\})=\hp(\{\src(e)\})=1$ for every $b\in B$ and every
    $e\in E_b(\Gamma)$, by the definition of $\chi(\hp)$ and by Lemma~\ref{lem_integral} for $\hp$ and
    for every $\hp^b$,
    \[
        \chi(\hp)=\hp(V(\Gamma))-\sum_{b\in B}\hp^b(E_b(\Gamma))
        =\int_0^1\prn[\Big]{n_\lambda(\hp)-\sum_{b\in B}n_\lambda(\hp^b)}\,d\lambda,
    \]
    and it suffices to prove that, for every $\lambda\in[0,1]$,
    \begin{equation}
        \label{eq_pointwise}
        n_\lambda(\hp)-\sum_{b\in B}n_\lambda(\hp^b)\le1-\pibar(H).
    \end{equation}

    Fix $\lambda\in[0,1]$. Let $\mathcal{P}$ be a $\lambda$-optimal partition of $V(\Gamma)$ for
    $\hp$ with $n_\lambda(\hp)$ blocks, and for every $b\in B$, let $\mathcal{P}_b$ be a
    $\lambda$-optimal partition of $E_b(\Gamma)$ for $\hp^b$ with $n_\lambda(\hp^b)$ blocks.

    We claim that, for every $b\in B$ and every $C\in\mathcal{P}_b$, each of $\src(C)$ and $\tar(C)$
    is contained in a block of $\mathcal{P}$. As $\src$ is injective on $E_b(\Gamma)$ and
    $\hp^b(C')=\hp(\src(C'))$ for every $C'\subseteq E_b(\Gamma)$, the map
    $\mathcal{Q}\mapsto\{\src(C'):C'\in\mathcal{Q}\}$ is a bijection from the $\lambda$-optimal
    partitions of $E_b(\Gamma)$ for $\hp^b$ onto the $\lambda$-optimal partitions of
    $\src(E_b(\Gamma))$ for $\hp$, and it preserves the number of blocks. Hence
    $\{\src(C'):C'\in\mathcal{P}_b\}$ is a $\lambda$-optimal partition of $\src(E_b(\Gamma))$ for
    $\hp$ with $n_\lambda(\hp\restriction_{\src(E_b(\Gamma))})$ blocks, and by Lemma~\ref{lem_refine}
    for $U=\src(E_b(\Gamma))$ and $U'=V(\Gamma)$, the block $\src(C)$ is contained in a block of
    $\mathcal{P}$. By the same argument, with $\tar$ in place of $\src$, the set $\tar(C)$ is
    contained in a block of $\mathcal{P}$.

\begin{figure}[t]
\centering
\begin{minipage}[c]{0.26\textwidth}
\centering
\begin{tikzpicture}[>=stealth, v/.style={circle,fill,inner sep=1.4pt},
    every node/.style={font=\small}]
    \node[v,label=below:{$u$}] (u) at (0,0) {};
    \node[v,label=below:{$v$}] (v) at (1.5,0) {};
    \draw[->,blue] (u) to[bend left=30] node[above] {$y$} (v);
    \draw[->,blue] (v) to[bend left=30] node[below] {$y$} (u);
    \draw[->,red] (u) .. controls +(155:1) and +(205:1) .. node[left] {$x$} (u);
    \draw[->,red] (v) .. controls +(25:1) and +(-25:1) .. node[right] {$x$} (v);
    \node at (0.75,-1.05) {$\Gamma$};
\end{tikzpicture}
\end{minipage}%
\begin{minipage}[c]{0.5\textwidth}
\centering
\begin{tikzpicture}[x=4cm,y=1.1cm, every node/.style={font=\small}]
    \draw[->] (0,0) -- (1.1,0) node[right] {$\lambda$};
    \draw[->] (0,0) -- (0,2.2) node[right] {$\kappa$};
    \draw[dashed] (0,2) -- (0.5,1);
    \draw[dashed] (0.5,1) -- (1,0.5);
    \draw[very thick] (0,1.5) -- node[sloped,below] {slope $-1$} (0.5,1)
        -- node[sloped,below,pos=0.3] {slope $-2$} (1,0);
    \foreach \x/\l in {0/0,0.5/\frac12,1/1} \draw (\x,0.06) -- (\x,-0.06) node[below] {$\l$};
    \foreach \y/\l in {1.5/\frac32,2/2} \draw (0.02,\y) -- (-0.02,\y) node[left] {$\l$};
\end{tikzpicture}
\end{minipage}%
\begin{minipage}[c]{0.2\textwidth}
\centering
\begin{tikzpicture}[>=stealth, v/.style={circle,fill,inner sep=1.4pt},
    every node/.style={font=\small}]
    \node[v] (z) at (0,0) {};
    \draw[->,red] (z) .. controls +(155:1) and +(205:1) .. node[left] {$x$} (z);
    \draw[->,blue] (z) .. controls +(25:1) and +(-25:1) .. node[right] {$y$} (z);
    \node at (0,-1.05) {$\Delta$};
\end{tikzpicture}
\end{minipage}
\caption{Lemma~\ref{lem_integral} and the proof of Theorem~\ref{thm_Gamma_polymatroid_theorem} for
the $B$-graph $\Gamma$ on the left and the $\Gamma$-polymatroid $\hp$ given by
$\hp(U)=\prn{\abs{U}+1}/2$ for $\emptyset\ne U\subseteq V(\Gamma)$. Middle: the minimum $\kappa$
(solid) of the functions $\kappa_{\mathcal{P}}$ (dashed where they exceed $\kappa$) for the two
partitions $\mathcal{P}$ of $V(\Gamma)$; its slope is $-n_\lambda(\hp)$, and
$\hp(V(\Gamma))=\frac32=\int_0^1n_\lambda(\hp)\,d\lambda$. Right: the graph $\Delta$ for
$\lambda<\frac12$, as $\hp^b(E')=\prn{\abs{E'}+1}/2$ for $b\in\{x,y\}$ and
$\emptyset\ne E'\subseteq E_b(\Gamma)$; for $\lambda>\frac12$, it is isomorphic to $\Gamma$. Hence
$\chi(\hp)=\frac12\cdot(-1)+\frac12\cdot(-2)=-\frac32$, while $1-\pibar(\pi_1(\Gamma,u))=-1$, as
$\pi_1(\Gamma,u)$ is a \noncyc subgroup of $\inner{x,y}$.}
\label{fig_integral}
\end{figure}
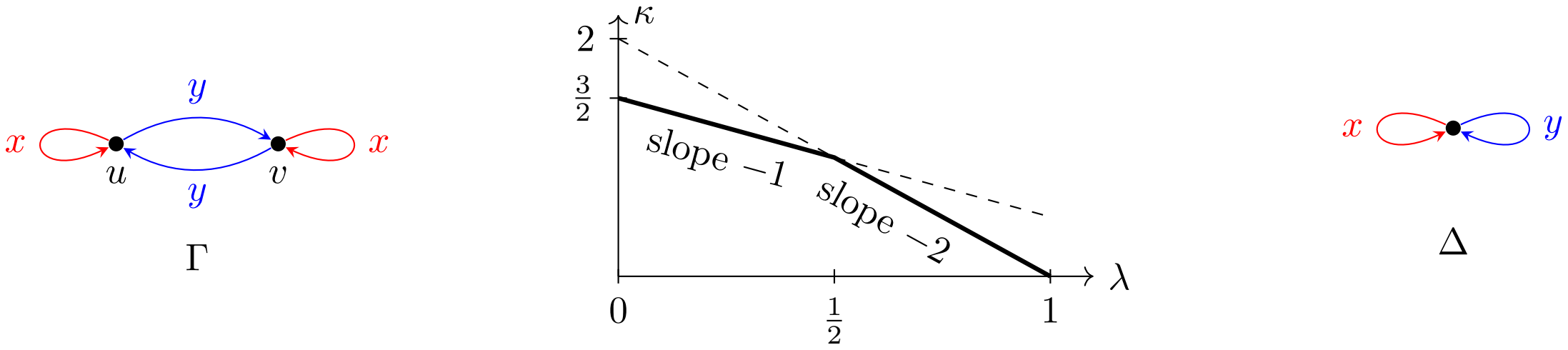

    Let $\Delta$ be the directed graph with vertex set $\mathcal{P}$ and, for every $b\in B$, with
    $b$-labeled edge set $\mathcal{P}_b$, where the edge $C\in\mathcal{P}_b$ goes from the block of
    $\mathcal{P}$ that contains $\src(C)$ to the block of $\mathcal{P}$ that contains $\tar(C)$
    (Figure~\ref{fig_integral} shows an example); the graph $\Delta$ need not be a $B$-graph. Let
    $\varphi\colon\Gamma\to\Delta$ map every vertex of $\Gamma$ to its block in $\mathcal{P}$ and, for
    every $b\in B$, every $e\in E_b(\Gamma)$ to its block in $\mathcal{P}_b$. Then $\varphi$ is a map
    of directed graphs that preserves the labels: if $e\in C\in\mathcal{P}_b$, then
    $\src(e)\in\src(C)$ and $\tar(e)\in\tar(C)$, so $\varphi(\src(e))$ and $\varphi(\tar(e))$ are the
    source and the target of the edge $\varphi(e)=C$ of $\Delta$. As $\varphi$ is surjective and
    $\Gamma$ is connected, $\Delta$ is connected, and by the choice of $\mathcal{P}$ and of every
    $\mathcal{P}_b$,
    \begin{equation}
        \label{eq_chi_Delta}
        \chi(\Delta)=\abs{\mathcal{P}}-\sum_{b\in B}\abs{\mathcal{P}_b}
        =n_\lambda(\hp)-\sum_{b\in B}n_\lambda(\hp^b).
    \end{equation}

    Let $\eta\colon\Gamma\to\Omega_B$ be the unique morphism, and let $\mu\colon\Delta\to\Omega_B$
    be the unique map of directed graphs that preserves the labels. As $\varphi$ preserves the
    labels, $\eta=\mu\circ\varphi$, so $\eta_*=\mu_*\circ\varphi_*$, and the image $H$ of
    $\eta_*\colon\pi_1(\Gamma,v_0)\to\FF$ is contained in $J\defeq\mu_*(\pi_1(\Delta,\varphi(v_0)))$.
    As $\Delta$ is connected, $\pi_1(\Delta,\varphi(v_0))$ is a free group of rank $1-\chi(\Delta)$,
    so $\rk(J)\le1-\chi(\Delta)$. By the definition \eqref{eq_compressed_rank} of $\pibar$, we have
    $\pibar(H)\le\rk(J)\le1-\chi(\Delta)$, which, by the equality \eqref{eq_chi_Delta}, is the
    inequality \eqref{eq_pointwise}.\label{end_of_proof_Gamma_poly_thm}
\end{proof}

\subsection*{Proof of Theorem~\ref{thm_tight_words}}

In \cite[Definition~2.1]{louder2014stacking}, Louder and Wilton viewed graphs as topological spaces,
and defined a stacking of a map $\eta\colon\Gamma\to\Omega$ from a disjoint union $\Gamma$
of cycles to a finite graph $\Omega$ as an embedding $\hat\eta\colon\Gamma\hookrightarrow\Omega\times\R$
such that the diagram
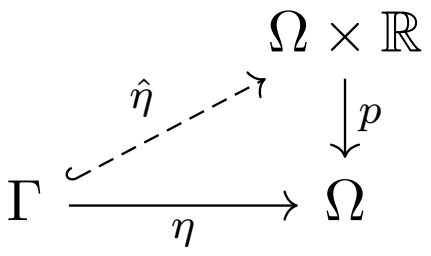
\[
    \begin{tikzcd}[column sep=3em, row sep=1.4em]
        & \Omega\times\R \arrow[d, "p"] \\
        \Gamma \arrow[ru, hook, dashed, "\hat\eta"] \arrow[r, "\eta"'] & \Omega
    \end{tikzcd}
\]
commutes, where $p$ is the projection. In \cite[Corollary~3.24]{shomroniPHNC}, a generalization of
Theorem~\ref{thm_tight_words}, the computation of Euler characteristics of graphs by stackings in
\cite[Section~2]{louder2014stacking} was adapted to polymatroids. We specialize the proof of
\cite[Corollary~3.24]{shomroniPHNC} to $\Gamma$-polymatroids: we show that $\chi(\hp)$ is a sum of
differences of values of $\hp$ along total orders on $V(\Gamma)$ and on every $E_b(\Gamma)$, and
bound this sum when $\src$ and $\tar$ are increasing for these orders. We use the following
combinatorial version of stackings.

\begin{definition}[{cf.\ \cite[Definition~3.17]{shomroniPHNC}}]
    \label{def_stacking}
    Let $\Gamma$ be a finite $B$-graph. A \textbf{stacking} of $\Gamma$ is a family of total orders
    on $V(\Gamma)$ and on $E_b(\Gamma)$ for every $b\in B$, all denoted by $\prec$, such that the
    injections $\src,\tar\colon E_b(\Gamma)\to V(\Gamma)$ are increasing for every $b\in B$.
\end{definition}

By \cite[the paragraph after Definition~3.17]{shomroniPHNC}, a finite $B$-graph $\Gamma$ has a
stacking if and only if the morphism $\Gamma\to\Omega_B$ has a stacking in the sense of Louder and
Wilton (defined in \cite[Definition~3.15]{shomroniPHNC} also when $\Gamma$ is not a disjoint union
of cycles). By \cite[Theorem~3.43 and Proposition~3.39]{shomroniPHNC}, for every \noncyc
subgroup $H\le\FF$ and every $m\in\N$, there is a subgroup $L\le H$ of rank $m$ such that $\Gamma_B(L)$
has a stacking; this was a key lemma in the previous version of this paper, and we do not need it in this
version.

For a finite $B$-graph $\Gamma$ with a stacking $\prec$ and a $\Gamma$-polymatroid $\hp$, denote, for
$v\in V(\Gamma)$, and for $b\in B$ and $e\in E_b(\Gamma)$,
\begin{align*}
    \partial\hp(v)&\defeq\hp(\{u\in V(\Gamma):u\preceq v\})-\hp(\{u\in V(\Gamma):u\prec v\}),\\
    \partial\hp(e)&\defeq\hp(\{e'\in E_b(\Gamma):e'\preceq e\})-\hp(\{e'\in E_b(\Gamma):e'\prec e\}).
\end{align*}

\begin{proposition}[{cf.\ \cite[Proposition~3.6]{shomroniPHNC}}]
    \label{prop_increments}
    Let $\Gamma$ be a finite $B$-graph with a stacking $\prec$, and let $\hp$ be a
    $\Gamma$-polymatroid. Then $\partial\hp(\src(e))\le\partial\hp(e)$ and
    $\partial\hp(\tar(e))\le\partial\hp(e)$ for every $b\in B$ and every $e\in E_b(\Gamma)$.
\end{proposition}

\begin{proof}
    Let $b\in B$ and $e\in E_b(\Gamma)$. We prove the first inequality; the proof of the second is
    symmetric.
    Denote $X\defeq\{u\in V(\Gamma):u\prec\src(e)\}$. As $\src$ is increasing on $E_b(\Gamma)$, we
    have $\src(\{e'\in E_b(\Gamma):e'\prec e\})\subseteq X$. Hence, by submodularity for $X$
    and for $\src(\{e':e'\preceq e\})$, whose union is $X\cup\{\src(e)\}$ and whose intersection is
    $\src(\{e':e'\prec e\})$,
    \[
        \partial\hp(\src(e))=\hp(X\cup\{\src(e)\})-\hp(X)
        \le\hp(\src(\{e':e'\preceq e\}))-\hp(\src(\{e':e'\prec e\}))
        =\partial\hp(e).
        \qedhere
    \]
\end{proof}

\begin{lemma}[{cf.\ \cite[Lemma~3.22]{shomroniPHNC}}]
    \label{lemma_forest_bound}
    Let $\Gamma$ be a finite connected $B$-graph with a stacking $\prec$, let $\hp$ be a
    $\Gamma$-polymatroid, let $T$ be a spanning tree of $\Gamma$, and let $v_1\in V(\Gamma)$. Then
    \[
        \chi(\hp)\le\partial\hp(v_1)-\sum_{e\in E(\Gamma)\setminus E(T)}\partial\hp(e).
    \]
\end{lemma}

\begin{proof}
    Denote by $\beta\colon E(T)\to V(\Gamma)\setminus\{v_1\}$ the map that sends every edge of $T$ to
    its endpoint farther from $v_1$ in $T$; it is a bijection, and, for every $e\in E(T)$, we have
    $\beta(e)\in\{\src(e),\tar(e)\}$, so, by Proposition~\ref{prop_increments},
    $\partial\hp(\beta(e))\le\partial\hp(e)$. As $\sum_{v\in V(\Gamma)}\partial\hp(v)=\hp(V(\Gamma))$ and
    $\sum_{e\in E_b(\Gamma)}\partial\hp(e)=\hp(E_b(\Gamma))$ for every $b\in B$, by the definition of
    $\chi(\hp)$ (Definition~\ref{def_Gamma_polymatroid}),
    \begin{align*}
        \chi(\hp)&=\sum_{v\in V(\Gamma)}\partial\hp(v)-\sum_{e\in E(\Gamma)}\partial\hp(e)\\
        &=\partial\hp(v_1)+\sum_{e\in E(T)}\prn[\big]{\partial\hp(\beta(e))-\partial\hp(e)}
        -\sum_{e\in E(\Gamma)\setminus E(T)}\partial\hp(e)\\
        &\le\partial\hp(v_1)-\sum_{e\in E(\Gamma)\setminus E(T)}\partial\hp(e).
        \qedhere
    \end{align*}
\end{proof}

\begin{proof}[Proof of Theorem~\ref{thm_tight_words}]
    By \cite[Lemma~3.4]{louder2014stacking}, as $w$ is a non-power, the morphism $\Gamma\to\Omega_B$
    has a stacking in the sense of Louder and Wilton, so, by the paragraph after
    Definition~\ref{def_stacking}, the cycle $\Gamma$ has a stacking $\prec$.
    Let $b_0\in B$ with $E_{b_0}(\Gamma)\ne\emptyset$, and let $e_0$ be the smallest edge in
    $E_{b_0}(\Gamma)$, so that $\partial\hp(e_0)=\hp(\{e_0\})=1$; let $v_1$ be the largest vertex of
    $\Gamma$, so that $\partial\hp(v_1)=\hp(V(\Gamma))-\hp(V(\Gamma)\setminus\{v_1\})=0$, as $\hp$ is
    tight. As $\Gamma$ is a cycle, removing $e_0$ from $\Gamma$ leaves a spanning tree $T$ of
    $\Gamma$, with $E(\Gamma)\setminus E(T)=\{e_0\}$. By Lemma~\ref{lemma_forest_bound} for $T$ and
    $v_1$, we have $\chi(\hp)\le\partial\hp(v_1)-\partial\hp(e_0)=-1$.
\end{proof}

\subsection*{Properties of \texorpdfstring{$\Gamma$}{Γ}-polymatroids}

In Section~\ref{subsec_spiK}, we use the following two properties; we include their short proofs.

\begin{observation}[{\cite[Observation~3.21]{shomroniPHNC}}]
    \label{obs_tight_on_edges}
    Let $\Gamma$ be a Stallings core graph, and let $\hp$ be a $\Gamma$-polymatroid such that the
    restriction
    $\hp\restriction_{\src(E_b(\Gamma))}$ is tight for every $b\in B$. Then $\hp$ is tight.
\end{observation}

\begin{proof}
    Let $v\in V(\Gamma)$. As $v$ has degree at least $2$, there are $b\in B$ and $e\in E_b(\Gamma)$
    with $v=\src(e)$ or $v=\tar(e)$. As $\src$ and $\tar$ are injective on $E_b(\Gamma)$ and
    $\hp(\tar(E'))=\hp(\src(E'))$ for every $E'\subseteq E_b(\Gamma)$, the restriction
    $\hp\restriction_{\tar(E_b(\Gamma))}$ is tight too. Assume that $v=\src(e)$ (the case
    $v=\tar(e)$ is symmetric), and denote $U\defeq\src(E_b(\Gamma))$. By submodularity for $U$ and
    $V(\Gamma)\setminus\{v\}$, and as
    $\hp\restriction_U$ is tight,
    \[ \hp(V(\Gamma))-\hp(V(\Gamma)\setminus\{v\})\le\hp(U)-\hp(U\setminus\{v\})=0, \]
    so $\hp(V(\Gamma)\setminus\{v\})=\hp(V(\Gamma))$, as $\hp$ is increasing.
\end{proof}

\begin{lemma}[{cf.\ \cite[Lemma~3.29]{shomroniPHNC}}]
    \label{lemma_leaf_removal}
    Let $\Gamma'$ be a finite connected $B$-graph whose core $\Gamma$ is non-empty, and let $\hp$ be a
    $\Gamma'$-polymatroid. Then the restriction $\hp\restriction_{\Gamma}$ of $\hp$ to $V(\Gamma)$
    is a $\Gamma$-polymatroid, and $\chi(\hp\restriction_{\Gamma})\ge\chi(\hp)$.
\end{lemma}

\begin{proof}
    By Definition~\ref{def_Gamma_polymatroid}, for every subgraph $\Delta$ of $\Gamma'$, the
    restriction $\hp\restriction_{\Delta}$ of $\hp$ to $V(\Delta)$ is a $\Delta$-polymatroid.
    If $\Gamma'\ne\Gamma$, then $\Gamma'$ is not a core graph; as it is connected and
    $\Gamma\ne\emptyset$, it has a vertex $u$ of degree $1$. Let $b\in B$ and $e\in E_b(\Gamma')$ be
    such that $e$ is the edge at $u$, and let $\Gamma''$ be the graph obtained from $\Gamma'$ by
    removing $u$ and $e$; the graph $\Gamma''$ is connected, and its core is $\Gamma$.
    By induction on $\abs{V(\Gamma')}$, it suffices to show that
    $\chi(\hp\restriction_{\Gamma''})\ge\chi(\hp)$. Assume that $u=\src(e)$ (the case $u=\tar(e)$ is
    symmetric), and denote $U\defeq\src(E_b(\Gamma'))$. Then $\src(E_b(\Gamma''))=U\setminus\{u\}$,
    and by the definition of $\chi$ and by submodularity for $U$ and $V(\Gamma')\setminus\{u\}$,
    \[
        \chi(\hp\restriction_{\Gamma''})-\chi(\hp)
        =\hp(U)-\hp(U\setminus\{u\})-\prn[\big]{\hp(V(\Gamma'))-\hp(V(\Gamma')\setminus\{u\})}\ge0.
        \qedhere
    \]
\end{proof}

Polymatroids on Stallings core graphs behave well, and form a nice category: by
\cite[Proposition~3.27 and Remark~3.19]{shomroniPHNC}, for every morphism $\eta\colon\Gamma\to\Delta$ of
Stallings core graphs and every $\Delta$-polymatroid $\hp$, the function
$\hp\circ\eta\colon U\mapsto\hp(\eta(U))$, for $U\subseteq V(\Gamma)$, is a $\Gamma$-polymatroid, and
$\chi(\hp\circ\eta)\ge\chi(\hp)$. We do not need this fact in this version.

\section{Applications of the \texorpdfstring{$\Gamma$}{Γ}-Polymatroid Theorem}
\label{section_Gamma_poly_Thm_and_Apps}

Each of the subsections below derives one application of
Theorem~\ref{thm_Gamma_polymatroid_theorem} (and, for words, of Theorem~\ref{thm_tight_words}), by
producing a
different $\Gamma$-polymatroid, in different contexts: graphs, modules
over a free group algebra, finite groups, and entropy.
In Sections~\ref{subsec_HNC} to~\ref{section_f_invariant}, we revise
\cite[Sections~2.1 to~2.4]{shomroniPHNC}.

\subsection{The Hanna Neumann conjecture and Wise's conjecture}
\label{subsec_HNC}

Let $H, J \le \FF$ be non-trivial finitely generated subgroups.
By the Nielsen--Schreier theorem, $H$, $J$ and $H\cap J$ are also free.
Howson \cite{howson1954intersection} proved that the
intersection $H\cap J$ is also finitely generated,
and that $\rk(H\cap J)$ is bounded by a function of $\rk(H)$ and $\rk(J)$.
Neumann
\cites[p.~186]{neumann1956intersection}[p.~128]{neumann1957intersection}
improved the bound into
\begin{equation}
    \label{eq_HannaNeumannThm}
    \rk(H\cap J) - 1 \le \two (\rk(H)-1)(\rk(J)-1),
\end{equation}
and conjectured \cite[p.~186]{neumann1956intersection} that in fact, the \two is redundant:
\begin{equation}
    \label{eq:HNC}
    \rk(H\cap J) - 1 \le (\rk(H)-1)(\rk(J)-1).
\end{equation}
This conjecture \eqref{eq:HNC} has become known as the
\textbf{Hanna Neumann conjecture} (HNC).
The conjectured bound is attained:

\begin{example}
    If $H_n\defeq \ker(\inner{x,y}\to \Z/n)$ where
    $x, y\mapsto 1$, then $\rk(H_n) = n + 1$
    (for example, $H_2 = \inner{x^2,xy,y^2}$), and
    if $\textup{gcd}(m,n)=1$ then $H_n\cap H_m = H_{nm}$.
\end{example}

The HNC has a long history of partial results, including work by Burns,
Walter Neumann, Tardos, Dicks, Arzhantseva, Dicks--Formanek,
Khan, Meakin--Weil, Ivanov, Wise, and Dicks--Ivanov; see
\cite[Section 1]{mineyev2012submultiplicativity} and \cite[Section 2.2]{friedman2015sheaves} for
references.
After 55 years, the HNC was finally proved in 2011,
independently by Friedman \cite[Theorem 2.1]{friedman2015sheaves} and
Mineyev \cite[Theorem 25]{mineyev2012submultiplicativity},
whose two proofs were made public within the same week \cite[p.~12]{dicks2012joel}.
In fact, they proved the SHNC, which Walter Neumann posed as
\cite[Question 2.2]{neumann2006intersections}.
Both proofs are highly non-trivial:
Friedman used sheaves on graphs (in a 100-page paper),
and Mineyev used Hilbert modules.
Both proofs were simplified by Dicks (see e.g.\ \cite[Theorem~3.4]{dicks2012joel}).

The strengthened conjecture is best stated using core graphs
(Definition~\ref{def_stallings_core_graph}), which need not be connected.
Note that for every subgraph $\Delta'$ of a core graph $\Delta$,
\begin{equation}
    \label{eq_chi_subgraph}
    \chi(\Delta')\ge\chi(\Delta).
\end{equation}
In particular, every core graph has non-positive Euler
characteristic.
Before stating the SHNC, we give it another motivation:
counting $B$-graph \textbf{morphisms}, which are graph morphisms that
preserve edge labels and directions, or equivalently,
commute with the immersions to $\Omega_B$.

\begin{question}
    \label{question_simplest_d_morphisms}
    Let $d\in \N$ and $\Gamma$ be a connected
    core graph.
    Suppose we want another core graph
    $\Delta$ with $d$
    different
    morphisms
    $\Gamma \to \Delta$.
    How complicated,
    in the sense of Euler characteristic $\chi=|V|-|E|$,
    does $\Delta$ have to be?
\end{question}

    \begin{example}
    \label{example_counting_graph_morphisms}
    In the diagram below,
    the graph $\Gamma$ has 2
    morphisms
    to the graph $\Delta$, sending $v_0\in V(\Gamma)$
    to either $u_1$ or $u_2$, and $\chi(\Delta)=-2$.
    No simpler core graph has 2
    morphisms from $\Gamma$.
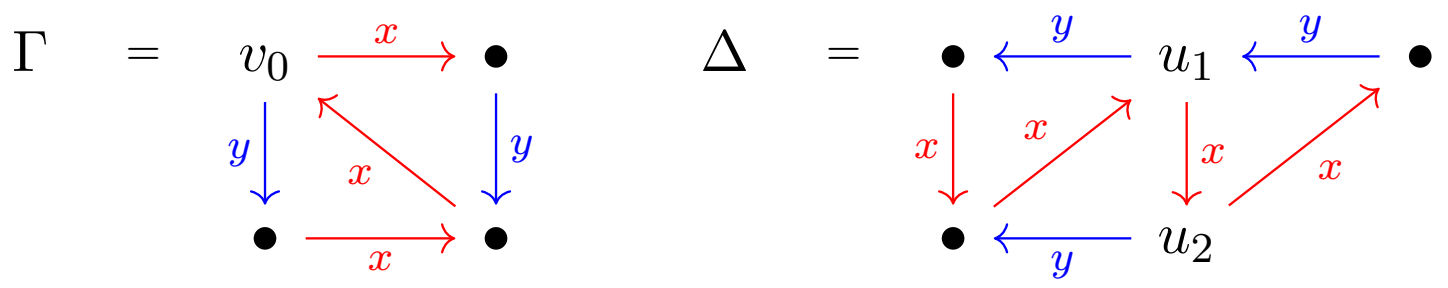
\[\begin{tikzcd}[ampersand replacement=\&]
	\Gamma \& {v_0} \& \bullet \& \Delta \& \bullet \& {u_1} \& \bullet \\
	\& \bullet \& \bullet \&\& \bullet \& {u_2}
	\arrow["{=}"{description}, draw=none, from=1-1, to=1-2]
	\arrow[red, "x", from=1-2, to=1-3]
	\arrow[blue, "y"', from=1-2, to=2-2]
	\arrow[blue, "y", from=1-3, to=2-3]
	\arrow[red, "x"', from=2-2, to=2-3]
	\arrow[red, "x", from=2-3, to=1-2]
	\arrow["{=}"{description}, draw=none, from=1-4, to=1-5]
	\arrow[red, "x"', from=1-5, to=2-5]
	\arrow[blue, "y"', from=1-6, to=1-5]
	\arrow[red, "x", from=1-6, to=2-6]
	\arrow[blue, "y"', from=1-7, to=1-6]
	\arrow[red, "x", from=2-5, to=1-6]
	\arrow[red, "x"', from=2-6, to=1-7]
	\arrow[blue, "y", from=2-6, to=2-5]
\end{tikzcd}\]
\end{example}

Question~\ref{question_simplest_d_morphisms}
can be rephrased using the following definition
of pullback.

\begin{definition}[{\cite[Section 4.1]{HP22}}]
\label{def_pullback}
Given two $B$-graphs $\Gamma$ and $\Delta$,
their fiber product over $\Omega_B$ has
vertices $V(\Gamma)\times V(\Delta)$
and $b$-labeled edges $E_b(\Gamma)\times E_b(\Delta)$ for every $b\in B$, where the edge $(e,f)$
goes from
$(\src(e),\src(f))$ to $(\tar(e),\tar(f))$;
it is a $B$-graph, which may have leaves.
The \textbf{pullback} $\Gamma\times_{\Omega_B}\Delta$
of $\Gamma$ and $\Delta$
is defined as the core of their fiber product.\footnote{
    It is possible that the pullback is the empty $B$-graph,
    with no vertices.
}
\end{definition}
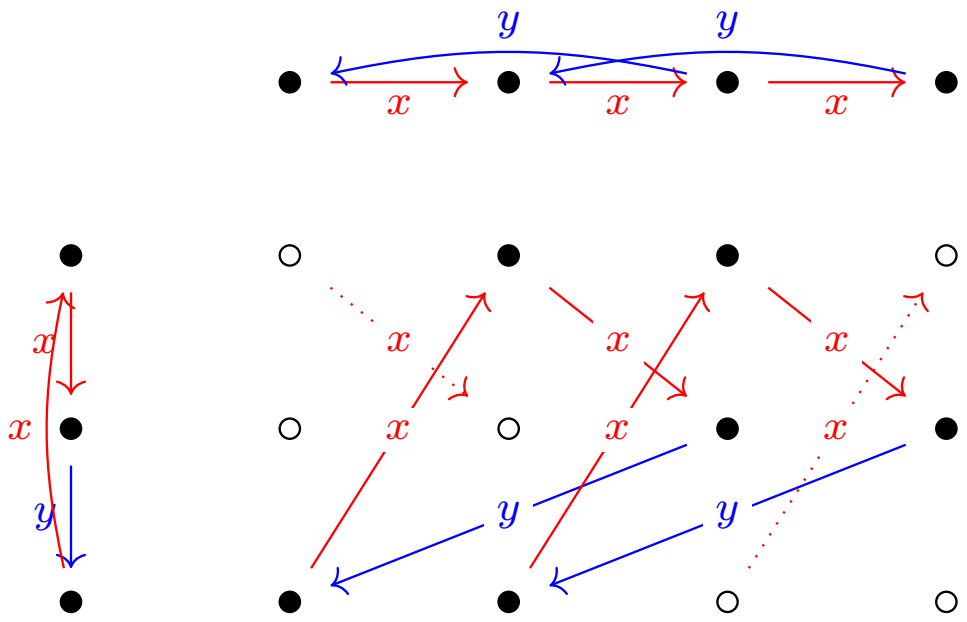
\begin{wrapfigure}{r}{0.42\textwidth}
\centering
\captionsetup{format=plain,justification=raggedright,singlelinecheck=false}
\vspace{-0.7\baselineskip}
\begin{tikzcd}[ampersand replacement=\&]
	\& \bullet \& \bullet \& \bullet \& \bullet \\
	\bullet \& \circ \& \bullet \& \bullet \& \circ \\
	\bullet \& \circ \& \circ \& \bullet \& \bullet \\
	\bullet \& \bullet \& \bullet \& \circ \& \circ
	\arrow["{\color{red}x}"{swap},  red, from=1-2, to=1-3]
	\arrow["{\color{red}x}"{swap},  red, from=1-3, to=1-4]
	\arrow["{\color{blue}y}"',      blue, bend right=12, from=1-4, to=1-2]
	\arrow["{\color{red}x}"{swap},  red, from=1-4, to=1-5]
	\arrow["{\color{blue}y}"',      blue, bend right=12, from=1-5, to=1-3]
	\arrow["{\color{red}x}"',       red, from=2-1, to=3-1]
	\arrow["{\color{red}x}"{description}, red, dotted,   from=2-2, to=3-3]
	\arrow["{\color{red}x}"{description}, red,           from=2-3, to=3-4]
	\arrow["{\color{red}x}"{description}, red,           from=2-4, to=3-5]
	\arrow["{\color{blue}y}"',      blue, from=3-1, to=4-1]
	\arrow["{\color{blue}y}"{description}, blue, from=3-4, to=4-2]
	\arrow["{\color{blue}y}"{description}, blue, from=3-5, to=4-3]
	\arrow["{\color{red}x}",        red, bend left=12, from=4-1, to=2-1]
	\arrow["{\color{red}x}"{description}, red, from=4-2, to=2-3]
	\arrow["{\color{red}x}"{description}, red, from=4-3, to=2-4]
	\arrow["{\color{red}x}"{description}, red, dotted,   from=4-4, to=2-5]
\end{tikzcd}
\caption{Pullback of $B$-graphs. Removed tree components are denoted by
white vertices and dotted edges.}
\label{fig_pullback_of_labeled_graphs}
\end{wrapfigure}
See Figure~\ref{fig_pullback_of_labeled_graphs} for an example of
a pullback.
Let $\Gamma$ and $\Delta$ be $B$-graphs, and let $u_0\in V(\Gamma)$ and $v_0\in V(\Delta)$. Closed
paths at $(u_0,v_0)$ in the fiber product of $\Gamma$ and $\Delta$
correspond to pairs of closed paths in $\Gamma$ and $\Delta$
\enquote{reading the same word}, so the fundamental group of the fiber product at $(u_0,v_0)$ is
\begin{equation}
    \label{eq_pi1_fiber_product}
    \pi_1(\Gamma, u_0) \cap \pi_1(\Delta, v_0).
\end{equation}

Given two core graphs $\Gamma$ and $\Delta$,
the number of morphisms
$\Gamma \to \Delta$ is equal to the number of sections of
$\Gamma$ in $\Gamma\times_{\Omega_B}\Delta$,
that is, right inverses
$\Gamma\to \Gamma\times_{\Omega_B}\Delta$
of the projection
$\Gamma\times_{\Omega_B}\Delta \to \Gamma$.
Indeed, any section $\Gamma\to \Gamma\times_{\Omega_B} \Delta$
can be composed with the projection
$\Gamma\times_{\Omega_B}\Delta \to \Delta$.
Conversely, given a morphism $\phi\colon \Gamma \to \Delta$,
the map $u\mapsto (u, \phi(u))$ is a section of $\Gamma$
in $\Gamma\times_{\Omega_B}\Delta$.
We are now ready to state the SHNC in terms of core graphs.
    \begin{theorem}[{Friedman--Mineyev; see \cite[Theorem~2.1]{friedman2015sheaves} and
        \cite[Theorem~25]{mineyev2012submultiplicativity}}]
        \label{thm_friedman_mineyev}
        For any two core graphs
        $\Gamma$ and $\Delta$,
      \[
          -\chi(\Gamma\times_{\Omega_B}\Delta) \;\le\; \chi(\Gamma)\cdot\chi(\Delta).
      \]
    \end{theorem}

To relate the SHNC to the
counting problem of graph morphisms,
let $\Gamma$ be a connected core graph, let $\Delta$ be a core graph, and let $d\in\N$.
Note that there are $d$ different graph morphisms
$\Gamma\to \Delta$ if and only if
$\Gamma\times_{\Omega_B} \Delta$
contains $d$ sections of $\Gamma$. These sections are disjoint, as a morphism from a connected
graph is determined by the image of one vertex. In this case, by \eqref{eq_chi_subgraph} for the
union of these sections, whose Euler characteristic is $d\cdot\chi(\Gamma)$, and by
Theorem~\ref{thm_friedman_mineyev},
\[ -\chi(\Gamma)\cdot d
\le -\chi(\Gamma\times_{\Omega_B} \Delta)
\le \chi(\Gamma)\cdot \chi(\Delta).\]
If $\chi(\Gamma)\neq 0$, we get
$d\le -\chi(\Delta)$: the graph $\Delta$
cannot be too simple.
This phenomenon is slightly more general:\footnote{
    For example, in Figure~\ref{fig_Sn_pairs}, there is no
    morphism $\Gamma\to\Delta$, but the morphism
    $\tilde{\Gamma}\to\Delta$ from a $2$-covering of $\Gamma$
    can be seen as \enquote{two morphisms
    $\Gamma\rightrightarrows\Delta$ that are glued together}.
}
A \textbf{$d$-covering} of $\Gamma$ in
$\Gamma\times_{\Omega_B}\Delta$ is a subgraph $P$ of $\Gamma\times_{\Omega_B}\Delta$ such that the
projection $p_\Gamma\colon P\to\Gamma$ is a covering map of degree $d$,
and by a \textbf{trivial} $d$-covering of $\Gamma$ we mean
    $d$ disjoint copies of $\Gamma$.
As explained above, by the SHNC, if $\Gamma\times_{\Omega_B}\Delta$ contains a $d$-covering of
$\Gamma$ and $\chi(\Gamma)\ne0$, then $d\le-\chi(\Delta)$. This bound is attained for subgroups of
$\inner{x,y}$, but not in general.
Let $H\defeq\pi_1(\Gamma,v)$ for some vertex $v$ of $\Gamma$. In
\cite[Conjecture~6.1]{shomroniProbabilisticHNC}, the author conjectured that, for every $d\in\N$,
$\chi(\Delta)\le\prn[\big]{1-\pibar(H)}\cdot d$ whenever $\Gamma\times_{\Omega_B}\Delta$ contains a
$d$-covering of $\Gamma$. This bound is attained: for $H\le J\le\FF$ with $\rk(J)=\pibar(H)$, the
disjoint union $\Delta$ of $d$ copies of $\Gamma_B(J)$ has $\chi(\Delta)=\prn[\big]{1-\pibar(H)}\cdot d$,
and there are $d$ different morphisms $\Gamma\to\Delta$: the morphism $\Gamma\to\Gamma_B(J)$
defined after Theorem~\ref{thm_Gamma_polymatroid_theorem}, composed with the inclusion of each of
the $d$ copies.
Jaikin-Zapirain proved this conjecture in \cite[Theorem~C.4]{shomroniPHNC}, using universal
division rings and $L^2$-independence \cite[Theorem~3.12 and Corollary~3.13]{jaikin2024free}; we
omit his proof.
At the end of this subsection, we show how this conjecture, which is part of
Theorem~\ref{thm_stable_compressed_rank} below, follows from
Theorem~\ref{thm_Gamma_polymatroid_theorem} immediately.

Keeping in mind the notation $H=\pi_1(\Gamma)$,
Ivanov \cite[Theorem 1.1(b)]{ivanov2018intersection} showed that, for \noncyc $H$, the
closely related invariant
\begin{equation}
    \label{eq_Ivanov_stable_compressed_rank}
    s\pibar_{\textup{SHNC}}(H)
    \defeq \inf\braces*{ \frac{\chi(\Gamma)\cdot \chi(\Delta)}
    {-\chi(\Gamma\times_{\Omega_B}\Delta)} \middle|
    \Delta \textup{ is a core graph with }\chi(\Gamma\times_{\Omega_B}\Delta)<0}
\end{equation}
is rational,
by showing that the infimum is attained as a minimum.\footnote{
The ratios in \eqref{eq_Ivanov_stable_compressed_rank} also appear in Dicks's simplification of
Friedman's proof of the SHNC: by \cite[Lemma~3.3 and the sentence before it]{dicks2012joel}, the
ratio for a connected
$\Delta$ does not change when $H$ is replaced by a subgroup of finite index.
}
Observe that for every
$H\le \FF$
with $1<\rk(H)<\infty$,
\begin{equation}
    \label{eq_spibar_upper_bound}
    1\le s\pibar_{\textup{SHNC}}(H)
\le \overline{\pi}(H) - 1,
\end{equation}
where the first inequality follows from the SHNC (Theorem~\ref{thm_friedman_mineyev}) and the
second follows by taking $\Delta\defeq\Gamma_B(J)$ in \eqref{eq_Ivanov_stable_compressed_rank} for a
subgroup $J\le\FF$ with $H\le J$ and $\rk(J)=\pibar(H)$. Indeed,
$\Gamma\times_{\Omega_B}\Gamma_B(J)$ contains a copy of $\Gamma$.
Jaikin-Zapirain \cite[Corollary 3.13]{jaikin2024free} showed that $H$ is compressed if and only if
it is strongly inert in the sense of Ivanov \cite[Section 1]{ivanov2018intersection}, that is,
$-\chi(\Gamma\times_{\Omega_B}\Delta)\le-\chi(\Delta)$ for every core graph $\Delta$. Hence, if $H$
is compressed, then $s\pibar_{\textup{SHNC}}(H)\ge-\chi(\Gamma)=\rk(H)-1$, and the second
inequality in \eqref{eq_spibar_upper_bound} is an equality.
For many (necessarily non-compressed) subgroups
$H\le \FF$, the inequality
$s\pibar_{\textup{SHNC}}(H)
\le \overline{\pi}(H) - 1$
is strict; see \cite[Example~C.7]{shomroniPHNC}.

\begin{remark}
    \label{remark_connected_attaining}
    One can ask for a connected $\Delta$ in
    Question~\ref{question_simplest_d_morphisms}.
    For example, let $H\defeq\inner{xyx,yx^2}$; then $\pibar(H)=2$, and $\Gamma_B(H)$ is the graph
    $\Gamma$ of Example~\ref{example_counting_graph_morphisms} (on the left below). For every odd
    $d\in\N$, the bound $\chi(\Delta)\le\prn[\big]{1-\pibar(H)}\cdot d$ of
    Theorem~\ref{thm_stable_compressed_rank} is attained for the following connected graph of Euler
    characteristic $-d$, with $(d+3)/2$ columns and $d$ morphisms from $\Gamma$.
\end{remark}
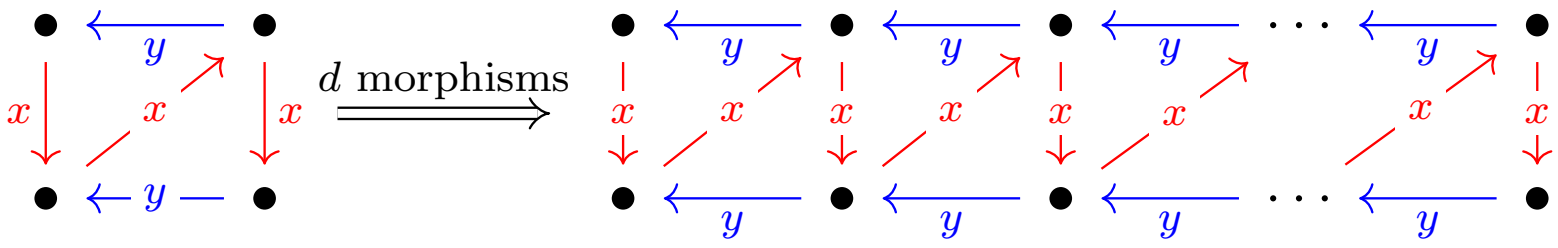
\begin{center}
\begin{tikzcd}[ampersand replacement=\&]
  \bullet \& \bullet \&\& \bullet \& \bullet \& \bullet \& \cdots \& \bullet \\
  \bullet \& \bullet \&\& \bullet \& \bullet \& \bullet \& \cdots \& \bullet 
  \arrow["y",                                   blue, from=1-2, to=1-1]
  \arrow["x"',                                  red,  from=1-1, to=2-1]
  \arrow[""{name=0, anchor=center, inner sep=0}, "x", red,  from=1-2, to=2-2]
  \arrow["y",                                   blue, from=1-5, to=1-4]
  \arrow[""{name=1, anchor=center, inner sep=0}, "x"{description}, red, from=1-4, to=2-4]
  \arrow["y",                                   blue, from=1-6, to=1-5]
  \arrow["x"{description},                      red,  from=1-5, to=2-5]
  \arrow["y",                                   blue, from=1-7, to=1-6]
  \arrow["x"{description},                      red,  from=1-6, to=2-6]
  \arrow["y",                                   blue, from=1-8, to=1-7]
  \arrow["x"{description},                      red,  from=1-8, to=2-8]
  \arrow["x"{description},                      red,  from=2-1, to=1-2]
  \arrow["y"{description},                      blue, from=2-2, to=2-1]
  \arrow["x"{description},                      red,  from=2-4, to=1-5]
  \arrow["y",                                   blue, from=2-5, to=2-4]
  \arrow["x"{description},                      red,  from=2-5, to=1-6]
  \arrow["y",                                   blue, from=2-6, to=2-5]
  \arrow["x"{description},                      red,  from=2-6, to=1-7]
  \arrow["y",                                   blue, from=2-7, to=2-6]
  \arrow["x"{description},                      red,  from=2-7, to=1-8]
  \arrow["y",                                   blue, from=2-8, to=2-7]
  \arrow["{d\textrm{ morphisms}}", shorten <=13pt, shorten >=13pt,
         Rightarrow, from=0, to=1]
\end{tikzcd} 
\end{center}

What about words?
Clearly $\pibar(\inner{w}) = 1$
for every word $1\ne w\in\FF$.
In \cite[Conjecture 3.3]{wise2003nonpositive},
Wise conjectured that
for every non-power word $w\in \FF$,
if $\Delta$ is a core graph
and $\Gamma_B(\inner{w})\times_{\Omega_B}\Delta$
contains the trivial $d$-covering of $\Gamma_B(\inner{w})$,
then the first Betti number $\beta_1(\Delta) \ge d$, and dedicated
the paper
\cite[Conjecture 1.1]{wise2005coherence}
to this conjecture.
In \cite[Theorem 1.3(2)]{wise2005coherence}, Wise also proved (assuming the SHNC)
that $\beta_1(\Delta) \ge d/\two$,
similarly to Neumann's theorem in
\cite[p.~128]{neumann1957intersection}.
By \cite[p.~605]{louder2014stacking}, Wise's conjecture follows from the following theorem, which
was proved in other forms:
\begin{theorem}[{Louder--Wilton, Helfer--Wise; see \cite[Theorem~1.2]{louder2014stacking} and
    \cite[Theorem~4.1]{helfer2016counting}}]
    \label{thm_Wilton_Louder_Helfer_Wise}
    Let $w\in \FF$ be a non-power word,
    and $\Delta$ a core graph such that
    $\Gamma_B(\inner{w})\times_{\Omega_B}\Delta$
    contains a $d$-covering $\tilde{\Gamma}$ of $\Gamma_B(\inner{w})$,
    that covers every edge of $\Delta$ at least twice
    through the projection $p_{\Delta}\colon\tilde{\Gamma}\to\Delta$.
    Then $\chi(\Delta) \le -d.$
\end{theorem}

In Theorem~\ref{thm_spiK_gap}, we prove an analog
of this theorem for modules over free group algebras.
The assumption that $w$ is not a power is
necessary.\footnote{
    Say $w=u^k$ with $k\ge 2$, and take $\Delta\defeq\Gamma_B(\inner{u})$.
    Then already for $d=1$, the pullback $\Gamma_B(\inner{w})\times_{\Omega_B}\Delta$ contains
    $\Gamma_B(\inner{w})$, which covers every edge of $\Delta$ exactly $k\ge 2$ times;
    yet $\chi(\Delta)=0$.
}
By replacing the geometric condition of
covering every edge at least twice
by the basis-independent condition that $p_\Delta$ is algebraic and not an isomorphism
(Definition~\ref{def_free_algebraic_morphism} below),
Wilton \cite[Definition 10.6]{wilton2022rational}
defined the stable primitivity rank $s\pi$ of words.
We give here a generalization to
not-necessarily cyclic subgroups, which was
defined by Puder and the author.
Recall that $H\le J$ is a \textbf{free factor} of $J$ if $J=H*H'$ for some
$H'\le J$. Kapovich and Myasnikov introduced the term \enquote{algebraic extension} in
\cite[Definition 11.1]{kapovich2002stallings}.

\begin{definition}[{\cite[Proposition 3.3]{miasnikov2007algebraic}}]
    \label{def_algebraic_extension}
    Let $H\le J$ be free groups. We say that $J$ is \textbf{algebraic over} $H$ if $H$ is not
    contained in any proper free factor of $J$.
\end{definition}

\begin{definition}[{\cite[Definitions 4.2 and 4.6]{HP22}}]
    \label{def_free_algebraic_morphism}
    A morphism $\eta\colon \Gamma\to \Delta$ of core graphs is \textbf{free} if, for every connected
    component $\Delta_0$ of $\Delta$ and every $v\in V(\Delta_0)$, with $\Gamma_1,\ldots,\Gamma_k$
    the connected components of $\eta^{-1}(\Delta_0)$, there are a subgroup $J_0$ and, for
    $1\le i\le k$, a vertex $u_i\in V(\Gamma_i)$ and an element $g_i\in\FF$ read along a path in
    $\Delta_0$ from $v$ to $\eta(u_i)$, such that the subgroups
    $J_i\defeq g_i\,\eta_*\pi_1(\Gamma_i,u_i)\,g_i^{-1}$ satisfy $\pi_1(\Delta_0,v)=J_1*\cdots*J_k*J_0$.
    It is \textbf{algebraic} if in every decomposition
    $\eta=\eta_2\circ\eta_1$ with $\eta_2$ free, the morphism $\eta_2$ is an
    isomorphism.
\end{definition}

\begin{definition}[{\cite[Definition 10.6]{wilton2022rational}; see also
    \cite[Definition 4.1]{puder2023stable}}]
    \label{def_stable_primitivity_rank}
    Let $H\le \FF$ be a finitely
    generated subgroup with
    Stallings core graph $\Gamma$.
    The \textbf{stable primitivity rank} of
    $H$ is $s\pi(H)\defeq\inf_{d\in\N} s\pi_d(H)$, where
    \[
        s\pi_d(H) \defeq \min
        \braces*{ \frac{-\chi(\Delta)}{d} \middle|
        \begin{array}{ll}
            & \Delta \textup{ is a connected core graph, and there is a } d\textup{-covering}\\
            & \tilde{\Gamma}\textup{ of }
            \Gamma \textup{ in } \Gamma\times_{\Omega_B}\Delta\textup{ such that the projection}\\
            & p_\Delta\colon
            \tilde{\Gamma} \to \Delta \textup{ is algebraic and not an isomorphism}
        \end{array}
    },
    \]
    where $\min\emptyset\defeq\infty$.
\end{definition}
For $1\ne w\in\FF$, denote $s\pi(w)\defeq s\pi(\inner{w})$.
By \cite[Sections~2.3 and~4]{puder2023stable}, $s\pi(w)$ equals the stable primitivity rank of $w$
defined in \cite[Definition 10.6]{wilton2022rational} and \cite[Definition 4.1]{puder2023stable}.
By \cite[Remark 7.9]{HP22}, when $H=\inner{w}$ for a non-power $w\in\FF$, the condition on
$p_\Delta$ in Definition~\ref{def_stable_primitivity_rank} implies that every edge of $\Delta$ is
covered at least twice by $\tilde{\Gamma}$. Hence, by Theorem~\ref{thm_Wilton_Louder_Helfer_Wise},
$s\pi(w)\ge 1$.
The name \enquote{stable primitivity rank} stems from the $d=1$ case:
in \cite[Definition 1.8]{Puder_2014}, Puder defined the \textbf{primitivity rank} of a
subgroup $H\le \FF$ as
\begin{equation}
    \label{eq_primitivity_rank}
    \pi(H)\defeq \min\braces*{
    \rk(J)\,\middle|\, H\le J\le \FF, \textup{ and }H\textup{ is not a free
    factor of }J},
\end{equation}
where $\pi(H)=\infty$ if $H$ is a free factor of $\FF$;
for $1\neq w\in\FF$ we define $\pi(w)\defeq\pi(\inner{w})$.
For a finitely generated subgroup $1\ne H\le\FF$, we have $\pi(H)\ge2$ if and only if $\rk(H)>1$ or
$H=\inner{w}$ for a non-power $w\in\FF$.
A subgroup $J$ attaining the minimum in \eqref{eq_primitivity_rank} is algebraic over $H$:
otherwise, $H\le J'$ for a proper free factor $J'$ of $J$, and $\rk(J')<\rk(J)$, while $H$ is not a
free factor of $J'$, as a free factor of $J'$ is a free factor of $J$. Conversely, if $J\ne H$ is
algebraic over $H$, then $H$ is not a free factor of $J$. Note that, as observed in
\cite[after (2.8)]{shomroniPHNC}, $s\pi_1(H)=\pi(H)-1$.
The following theorem implies Theorem~\ref{thm_Wilton_Louder_Helfer_Wise} and the inequality of
\cite[Theorem~C.4]{shomroniPHNC}; we prove it, and the first implication, at the end of this
subsection.

\begin{theorem}
    \label{thm_stable_compressed_rank}
    \label{thm_spi_gap_unified}
    Let $1\ne H\le\FF$ be a finitely generated subgroup. Then $s\pi(H)\ge\pibar(H)-1$, and
    $s\pi(H)\ge1$ if $\pi(H)\ge2$.

    More explicitly, and slightly more generally,
    let $\Gamma$ and $\Delta$ be core graphs, with $\Gamma$ connected and $\pi_1(\Gamma)=H$.
    Let $P\subseteq \Gamma\times_{\Omega_B}\Delta$ be a subgraph,
    such that the projection $p_{\Gamma}\colon P\to \Gamma$ is a covering map of degree $d$.
    Then $\chi(\Delta)\le\prn[\big]{1-\pibar(H)}\cdot d$. Moreover, if $H=\inner{w}$ for a non-power
    $w$ and the projection $p_{\Delta}\colon P\to\Delta$ covers every vertex of
    $\Delta$ at least twice, then $\chi(\Delta)\le -d$.
\end{theorem}

In particular, $s\pi(H)=\pi(H)-1$ for every finitely generated subgroup $1\ne H\le\FF$ with
$\pi(H)\le2$, and we get a \textbf{gap}
$\Img(s\pi) \cap [0,1] = \{0,1\}$.

Wilton \cite{wilton2021stable}
(see also \cite[Conjecture 4.7]{puder2023stable})
conjectured that
$s\pi(w)=\pi(w)-1$ for every $1\ne w\in \FF$;
this was disproved by
Noam Ta Shma \cite[Section 6.3]{TaShma26}, who found words $w$ with $s\pi(w)\in(1,2)$.
The bound $\chi(\Delta)\le\prn[\big]{1-\pibar(H)}\cdot d$ of
Theorem~\ref{thm_stable_compressed_rank} is an analog of this conjecture for
the compressed rank.
In Appendix~\ref{appendix_ta_shma}, joint with Noam Ta Shma, we prove the
lower bound
\[ s\pi_d(H)\;\ge\;\pibar(H)-1+\frac{\pi(H)-\pibar(H)}{d} \]
for every finitely generated subgroup $1\ne H\le\FF$ and every $d\in\N$
(Theorem~\ref{thm_gen_dependence_theorem}),
an analog of the \enquote{dependence theorem} proved by Louder and Wilton
\cite[Theorem 1.16]{louder2022negative}; for non-cyclic $H$ with $\pibar(H)=2$, the bound is
$1+(\pi(H)-2)/d$, which \cite{louder2022negative} proved for words $w$ with $\pi(w)\ge2$.
By Theorem~\ref{thm_stable_compressed_rank}, as observed in
\cite[Corollary~C.5]{shomroniPHNC}, $s\pi(H)=\pi(H)-1$ also
for every finitely generated subgroup $1\ne H\le\FF$ that is not \textbf{strictly compressed},
that is, such that $\rk(J)\le\rk(H)$ for some $H\lneqq J\le \FF$.

Wilton conjectured (see \cite[Conjecture 1]{hunt2015hanna}) the following \enquote{Inclusion
Exclusion HNC}:
$\prn[\big]{\rk(\inner{H,J})-1}\cdot\prn[\big]{\rk(H\cap J)-1}\le\prn[\big]{\rk(H)-1}\cdot\prn[\big]{\rk(J)-1}$;
this was disproved in \cite[Example 1]{hunt2015hanna}.\footnote{As also proved in
\cite[Theorem 2]{hunt2015hanna}, the Inclusion Exclusion HNC holds when $n\defeq[\inner{H,J}:J]<\infty$: then
$[H:H\cap J]\le n$, so, by Schreier's index formula,
$\prn[\big]{\rk(\inner{H,J})-1}\cdot\prn[\big]{\rk(H\cap J)-1}\le
n\cdot\prn[\big]{\rk(H)-1}\cdot\prn[\big]{\rk(\inner{H,J})-1}=\prn[\big]{\rk(H)-1}\cdot\prn[\big]{\rk(J)-1}$.}
The following variant follows from Theorem~\ref{thm_stable_compressed_rank}.

\begin{corollary}[{\cite[Corollary~C.6]{shomroniPHNC}}]
    \label{cor_iehnc}
    For all non-trivial finitely generated subgroups $H,J\le\FF$,
    \[
        \prn[\big]{\pibar(H)-1}\cdot
        \sum_{\substack{HgJ\in H\backslash\FF/J\\ [H:H\cap gJg^{-1}]<\infty}}\prn[\big]{\rk(H\cap gJg^{-1})-1}
        \le\prn[\big]{\rk(H)-1}\cdot\prn[\big]{\rk(J)-1}.
    \]
\end{corollary}

\subsubsection*{A unified proof for the \texorpdfstring{$s\pi$}{sπ} gap}
Let us now provide a proof of Theorem~\ref{thm_stable_compressed_rank}, using
Theorems~\ref{thm_Gamma_polymatroid_theorem} and~\ref{thm_tight_words} (for the same construction
of a $\Gamma$-polymatroid).
In the case $H=\inner{w}$ this is essentially the proof of
\cite[Sections 2 and 3]{louder2014stacking}, stated in the language of polymatroids; in the
case $\rk(H)>1$ it is a new proof of the special case $\chi(\Delta)\le-d$ of the SHNC, and it gives
the better bound $\chi(\Delta)\le\prn[\big]{1-\pibar(H)}\cdot d$.

Note that, in the setting of Theorem~\ref{thm_stable_compressed_rank}, covering every vertex of
$\Delta$ at least twice is a weaker condition than covering every edge at least twice (this is a
special case of Observation~\ref{obs_tight_on_edges}).
In the following proof we construct a $\Gamma$-polymatroid $\hp$ with $\hp(\{v\})=d$ and
$\chi(\hp)\ge\chi(\Delta)$.

\begin{proof}
    [Proof of Theorem~\ref{thm_stable_compressed_rank}]
    Define $\hp\colon 2^{V(\Gamma)}\to\R$ by 
    $\hp(U)\defeq |p_{\Delta}(p_{\Gamma}^{-1}(U))|$.
    By Example~\ref{example_polymatroids_as_unions}, $\hp$ is a polymatroid, since
    $\hp(U)=\abs*{\bigcup_{u\in U}p_{\Delta}(p_{\Gamma}^{-1}(\{u\}))}$.
    Let $b\in B$ and $E'\subseteq E_b(\Gamma)$.
    Since $p_{\Gamma}$ is a covering map,
    $\src(p_{\Gamma}^{-1}(E'))
    =p_{\Gamma}^{-1}(\src(E'))$,
    and since $p_{\Delta}$ is a morphism of $B$-graphs,
    $\src(p_{\Delta}(p_{\Gamma}^{-1}(E')))
    =p_{\Delta}(\src(p_{\Gamma}^{-1}(E')))
    =p_{\Delta}(p_{\Gamma}^{-1}(\src(E')))$,
    and similarly for $\tar$.
    Hence $\hp(\src(E'))=\abs{p_{\Delta}(p_{\Gamma}^{-1}(E'))}=\hp(\tar(E'))$, as $\src$ and $\tar$
    are injective on $E_b(\Delta)$, so $\hp$ is a $\Gamma$-polymatroid.
    Since $P\subseteq \Gamma\times_{\Omega_B}\Delta$,
    the projection $p_{\Delta}$ is injective on 
    $p_{\Gamma}^{-1}(\{v\})$ for every $v\in V(\Gamma)$, so 
    $\hp(\{v\})=|p_{\Gamma}^{-1}(\{v\})|=d$.
    We claim $\chi(\hp) 
    = \chi(\Img(p_{\Delta})) 
    \ge \chi(\Delta)$.
    Indeed, $\hp(V(\Gamma))
    =|p_{\Delta}(V(P))|$ and, for $b\in B$, we have
    $\hp(E_b(\Gamma))=|\src(p_{\Delta}(E_b(P)))|=|p_{\Delta}(E_b(P))|$, so
    $\chi(\hp)=|p_{\Delta}(V(P))|-\sum_{b\in B}|p_{\Delta}(E_b(P))|=\chi(\Img(p_{\Delta}))$; by
    \eqref{eq_chi_subgraph}, the inequality holds, as $\Img(p_{\Delta})$ is a subgraph of the core
    graph $\Delta$.
    Moreover, by Example~\ref{example_tight_polymatroids}, $\hp$ is 
    tight
    if and 
    only if 
    every element of 
    $\bigcup_{v\in V(\Gamma)} p_{\Delta}p_{\Gamma}^{-1}(\{v\})=V(\Img(p_{\Delta}))$
    is contained in at least two sets $p_{\Delta}p_{\Gamma}^{-1}(\{v\})$,
    or equivalently, is covered by at least two vertices of $V(P)$.
    By Theorem~\ref{thm_Gamma_polymatroid_theorem} for $\hp/d$, we have
    $\chi(\Delta)\le\chi(\hp)\le\prn[\big]{1-\pibar(H)}\cdot d$. If $\rk(H)>1$, then
    $\pibar(H)\ge2$, and hence $\chi(\Delta)\le-d$. If $H=\inner{w}$ for a non-power $w$ and
    every vertex of $\Delta$ is covered by at least two vertices of $V(P)$, then $\hp$ is tight, and,
    by Theorem~\ref{thm_tight_words} for $\hp/d$, we have
    $\chi(\Delta)\le\chi(\hp)\le-d$.

    The second paragraph for $P\defeq\tilde{\Gamma}$ implies the first, as $\tilde{\Gamma}$ covers
    every edge, hence every vertex, of $\Delta$ at least twice if $H=\inner{w}$ for a non-power $w$,
    by the paragraph after Definition~\ref{def_stable_primitivity_rank}.
\end{proof}

\subsection{The stable \texorpdfstring{$K$}{K}-primitivity rank and a
\texorpdfstring{$q$}{q}-analog of the HNC}
\label{subsec_spiK}

We now replace $B$-graphs by modules over the free group algebra $K[\FF]$.
Under this analogy, a subgroup $H\le \FF$ corresponds to the sub-group-algebra
$K[H]\le K[\FF]$, and a $d$-covering corresponds to a free module of rank $d$.

Following \cite{ernst2024word}, in this paper we work with right modules over group algebras.
Therefore, for a submodule $M\le N$, the quotient module is denoted by $M\backslash N$.

We use the following analog of the Nielsen--Schreier theorem.

\begin{theorem}[{\cite[Corollary 3]{cohn1964free}, \cite[Theorem 1]{lewin1969free}}]
    \label{thm_cohn_lewin}
    Let $K$ be a field. Every submodule of a free $K[\FF]$-module is free, and has a
    well-defined rank.
\end{theorem}

The following analog of Theorem~\ref{thm_stable_compressed_rank} was conjectured in
\cite[Conjecture~6.3]{shomroniProbabilisticHNC}:

\begin{theorem}
    \label{thm_stable_K_compressed_rank}
    Let $K$ be a field, let $1\ne H\le\FF$ be finitely generated, and let $d\in\N$. Then every
    finitely generated submodule $N\le K[\FF]^d$ with
    $\dim_K\prn[\big]{(N\cap K[H]^d)\backslash K[H]^d}=d$ has $\rk(N)\ge d\cdot\pibar(H)$.
    Moreover, the bound is attained: there is such $N$ with $\rk(N)=d\cdot\pibar(H)$.
\end{theorem}

A submodule $M\le N$ of a free module is a \textbf{direct
summand} if $N=M\oplus M'$ for some submodule $M'$, and then both $M$ and
$M'$ are free.

Let $K$ be a field, let $1\ne H\le\FF$ be finitely generated, and let $d\in\N$.
By \cite[Theorem 4: The Schreier formula]{lewin1969free},
for every
submodule $N\le K[\FF]^d$ with $\dim_K((N\cap K[H]^d)\backslash K[H]^d)=d$,
we have $\rk(N\cap K[H]^d)=d\cdot\rk(H)$, where $N\cap K[H]^d$
is considered as a right
$K[H]$-module.
Hence, if such an $N$ is finitely generated, then, by Theorem~\ref{thm_stable_K_compressed_rank},
\begin{equation}
    \label{eq_q_HNC_strong}
    \pibar(H)\cdot\rk(N\cap K[H]^d)=d\cdot\pibar(H)\cdot\rk(H)\le\rk(N)\cdot\rk(H).
\end{equation}
If $H$ is \noncyc, then \eqref{eq_q_HNC_strong} is a $K$-analog of the HNC \eqref{eq:HNC}.
Unlike the SHNC, if $N\cap K[H]^d$ does not have codimension $d$ in $K[H]^d$, then
$\pibar(H)\cdot\rk(N\cap K[H]^d)\le\rk(N)\cdot\rk(H)$ may fail.\footnote{
    For example, if $d=1$, $H=\inner{x,y^2,yxy^{-1}}$ and $N$ is the right ideal of $K[\FF]$
    generated by $y-1$, $xyx^{-1}-1$ and $x^2yx^{-2}-1$, then $N\cap K[H]$ has infinite codimension
    in $K[H]$, and $\pibar(H)\cdot\rk(N\cap K[H])=2\cdot5>3\cdot3=\rk(N)\cdot\rk(H)$.
}

We turn to the $K$-analog of the stable primitivity rank $s\pi$.
Ernst-West, Puder and Seidel
\cite[Definition 1.5]{ernst2024word}
defined, for a finite field of order $q$, a $q$-analog $\pi_q$
of the primitivity
rank $\pi$ (defined in \eqref{eq_primitivity_rank}), which naturally extends
to an arbitrary field $K$,
and, together with the author, a $K$-analog
$s\pi_K$
\cite[Appendix]{puder2023stable}
of
the stable primitivity rank
$s\pi$.
We slightly extend the domain of $s\pi_K$
given in \cite[Appendix]{puder2023stable}
to every finitely generated subgroup
$H\le \FF$.
The following modules are the analog of $d$-coverings of the Stallings core
graph of $H$.

\begin{definition}[{cf.\ \cite[Definition A.1]{puder2023stable}}]
    \label{def_H_module}
    An \textbf{\Hmod} (over $K$; not to be confused with a $K[H]$-module)
    is a right $K[\FF]$-module of the form
    \[ W = W_0 \otimes_{K[H]} K[\FF], \]
    where $W_0$ is a non-zero, finite dimensional right $K[H]$-module.
    The \textbf{degree} of $W$ is
    \[ \deg(W)\defeq \dim_K(W_0)\in \Z_{\ge 1}. \]
    A \textbf{sub-\Hmod{}} of $W$ is $W' = W_0'\otimes_{K[H]}K[\FF]$, where
    $W_0'\le W_0$ is a $K[H]$-submodule. A \textbf{quotient} of an \Hmod{}
    is $W'\backslash W\cong (W_0'\backslash W_0)\otimes_{K[H]}K[\FF]$, where $W'$ is a
    sub-\Hmod{} as above.\footnote{In Definition~\ref{def_H_module}, $W_0'$ may also be $0$ or
    $W_0$, so $W$ and $0$ are quotients of $W$.}
\end{definition}
A $K[\FF]$-module $Q$ is \textbf{finitely presented} if $Q\cong P_2\backslash P_1$ for
free $K[\FF]$-modules $P_1,P_2$ of finite rank. By \cite[after Definition A.2]{puder2023stable},
any two such presentations have the same value of $\rk(P_1)-\rk(P_2)$, called the
\textbf{Euler characteristic} $\chi(Q)$ of $Q$.
Following \cite[Appendix]{puder2023stable}, call a $K[\FF]$-module
\textbf{algebraic} if it has no non-zero free direct summand, or equivalently,
if it admits no non-zero free quotient.

\begin{definition}[{cf.\ \cite[Definition A.2]{puder2023stable}}]
\label{def_stable_K_primitivity_rank}
Let $H\le \FF$ be a finitely generated subgroup. Its \textbf{stable
$K$-primitivity rank} is $s\pi_K(H)\defeq\inf_{d\in\N}s\pi_{K,d}(H)$, where
\[ s\pi_{K,d}(H)\defeq \inf\braces*{
    \frac{-\chi(Q)}{d}
    \middle|\,\begin{array}{@{}l@{}}
    W\textup{ is an \Hmod{} of degree }d,\ \phi\colon W\twoheadrightarrow Q\textup{ is }K[\FF]\textup{-linear,}\\
    \ker(\phi)\textup{ is algebraic, }\phi\textup{ does not factor through a proper}\\
    \textup{quotient }W\overset{\not\cong}{\twoheadrightarrow}\overline{W}\textup{ of \Hmod{}s, and no non-zero}\\
    \textup{quotient }W\twoheadrightarrow\overline{W}\textup{ of \Hmod{}s factors through }\phi
\end{array}}, \]
where, as we show in Lemma~\ref{lemma_algebraic_kernel_fp}, $Q$ is finitely presented.
When $H=1$ we define $s\pi_K(H)=-1$.
\end{definition}

As for $s\pi$, if $H=\inner{w}$ is cyclic and $w=u^k$ is a power, for some $1\ne u\in\FF$ and $k\in\Z_{\ge2}$, then,
by \cite[after Remark A.3]{puder2023stable}, $s\pi_K(H)=0$.
Otherwise, if $H\ne1$, then $\pi(H)\ge 2$.
In \cite[Appendix]{puder2023stable}, Ernst-West, Puder, Seidel and the author asked whether
$s\pi_K$ of words has a gap in $(0,1)$. We give an affirmative answer, also for subgroups.
\begin{theorem}
    \label{thm_spiK_gap}
    Let $1\ne H\le \FF$ be finitely generated.
    Then $s\pi_K(H)\ge\pibar(H)-1$, and if $\pi(H)\ge 2$, then $s\pi_K(H)\ge 1$.
\end{theorem}

\begin{proposition}
    \label{prop_spibarK_module_form}
    Let $K$ be a field, let $H\le \FF$ be a finitely generated subgroup, let $d\in\N$, and let
    $N\le K[\FF]^d$ be a finitely generated submodule with $\dim_K((N\cap K[H]^d)\backslash K[H]^d)=d$.
    Then there are an
    \Hmod{} $W$ of degree $d$ and a surjective $K[\FF]$-linear map $\phi\colon W\twoheadrightarrow Q$
    that does not factor through a proper quotient of \Hmod{}s, with $Q$ finitely presented and
    $\chi(Q)=d-\rk(N)$.
\end{proposition}

Since $Q$ is finitely presented, $\chi(Q)$ is well-defined.
Since $K[\FF]$ is a free left $K[H]$-module, on a right transversal of $H$ in
$\FF$ containing $1$, the map $f\mapsto f\otimes 1$ embeds $W_0$ in
$W=W_0\otimes_{K[H]}K[\FF]$; we identify $W_0$ with its image, so that
$f\otimes g=fg$ for $f\in W_0$ and $g\in\FF$.

\begin{observation}
    \label{obs_phi_injective_on_W0}
    Let $W=W_0\otimes_{K[H]}K[\FF]$ be an \Hmod{} and let $\phi\colon W\to Q$
    be a homomorphism.
    Then $\phi$ factors through a proper quotient of \Hmod{}s if and only if
    $\phi$ is not injective on $W_0$.
    Indeed, the proper quotients of $W$ are
    $W\twoheadrightarrow (W_0'\otimes_{K[H]}K[\FF])\backslash W$ for $K[H]$-submodules
    $0\ne W_0'\le W_0$, where $W_0'\otimes_{K[H]}K[\FF]\le W$ is non-zero since
    $K[\FF]$ is a free left $K[H]$-module, and $\phi$ factors through such a quotient exactly when
    $\phi(W_0')=0$; the kernel of $\phi$ on $W_0$ is a $K[H]$-submodule.
\end{observation}

\begin{proof}
    [Proof of Proposition~\ref{prop_spibarK_module_form}]
    Denote by $e_1,\ldots,e_d$ the standard basis of $K[\FF]^d$.
    Then $W_0\defeq (N\cap K[H]^d)\backslash K[H]^d$ is a right $K[H]$-module of dimension $d$,
    the inclusion $K[H]^d\subseteq K[\FF]^d$ induces an injective
    $K[H]$-homomorphism $W_0\to Q\defeq N\backslash K[\FF]^d$, and it extends to a
    $K[\FF]$-linear map $\phi\colon W_0\otimes_{K[H]}K[\FF]\to Q$, which is surjective
    since its image contains the images of $e_1,\ldots,e_d$.
    The module $Q$ is finitely presented, as $N$ is finitely generated, and
    $\chi(Q)=d-\rk(N)$, as $N$ is free
    \cites[Corollary 3]{cohn1964free}[Theorem 1]{lewin1969free}.
    By Observation~\ref{obs_phi_injective_on_W0}, $\phi$ does not factor
    through a proper quotient of \Hmod{}s.
\end{proof}

\begin{lemma}[{for words, stated without proof in \cite[after Definition A.2]{puder2023stable}}]
    \label{lemma_algebraic_kernel_fp}
    Let $K$ be a field, let $H\le\FF$ be a finitely generated subgroup, let
    $W=W_0\otimes_{K[H]}K[\FF]$ be an \Hmod{}, and let $\phi\colon W\twoheadrightarrow Q$ be a
    surjective $K[\FF]$-linear map whose kernel is algebraic. Then $Q$ is finitely presented.
\end{lemma}

\begin{proof}
    Let $d\defeq\deg(W)$, let $f_1,\ldots,f_d$ be a $K$-basis of $W_0$, let $e_1,\ldots,e_d$ be the
    standard basis of $K[H]^d$, and let $R_0$ be the kernel of the $K[H]$-linear map
    $K[H]^d\to W_0$ that sends $e_i$ to $f_i$. As $R_0$ has codimension $d$ in $K[H]^d$, by
    \cite[Theorem 4]{lewin1969free}, it is free of rank $d\cdot\rk(H)$. As $K[\FF]$ is a free left
    $K[H]$-module, $R\defeq R_0K[\FF]$ is the kernel of the induced map
    $K[\FF]^d\twoheadrightarrow W$, and it is finitely generated. Let $N$ be the kernel of the
    composition $K[\FF]^d\twoheadrightarrow W\twoheadrightarrow Q$, so that
    $\ker(\phi)\cong R\backslash N$. By Theorem~\ref{thm_cohn_lewin}, $N$ has a basis $Y$,
    and, as $R$ is finitely generated, $R$ is contained in the $K[\FF]$-span $N'$ of a finite subset
    $Y_0\subseteq Y$. Let $N''$ be the $K[\FF]$-span of $Y\setminus Y_0$; then
    $\ker(\phi)\cong(R\backslash N')\oplus N''$, so the free module $N''$ is $0$, as
    $\ker(\phi)$ is algebraic. Hence $N=N'$ is finitely generated, and $Q\cong N\backslash K[\FF]^d$
    is finitely presented.
\end{proof}

To prove Theorem~\ref{thm_spiK_gap} we use the following construction.

\begin{definition}
    \label{def_L_of_a_vertex}
    Let $1\ne H\le\FF$ be a finitely generated subgroup, let
    $W=W_0\otimes_{K[H]}K[\FF]$ be an \Hmod{} of degree $d$, and let
    $\phi\colon W\to Q$ be a $K[\FF]$-linear map.
    Recall that $\Gamma_B(H)$ is the core of the Schreier graph
    $H\backslash\textup{Cay}(\FF,B)$, whose vertices are the cosets $Hg$ and
    whose $b$-labeled edges are $Hg\to Hgb$ (for $g\in\FF$ and $b\in B$).
    For a coset $Hg$ define
    \begin{equation}
        \label{eq_L_of_a_vertex}
        \mathcal{L}(Hg)\defeq\phi(W_0)\,g\subseteq Q,
        \qquad
        \mathcal{L}(U)\defeq\sum_{u\in U}\mathcal{L}(u)
        \quad(\forall U\subseteq H\backslash\FF\textup{ finite}),
    \end{equation}
    where $\mathcal{L}(Hg)$ depends only on $Hg$, because
    $\phi(W_0)h=\phi(W_0h)=\phi(W_0)$ for every $h\in H$.
    Define $\hp(U)\defeq\dim_K\mathcal{L}(U)\le d\abs{U}$ for finite $U\subseteq H\backslash\FF$; by
    Example~\ref{example_polymatroids_as_unions}, $\hp\restriction_U$ is a polymatroid on $U$.
    We stress that $\mathcal{L}$ and $\hp$ are defined on every finite subset
    of $H\backslash\FF$.
\end{definition}

In a forthcoming paper, Ernst-West and Puder proved the following theorem, stated here in our
notation:

\begin{theorem}[{Ernst-West and Puder \cite{ernstwestPuderCoresInPrep}}]
    \label{thm_no_lonely_edges}
    Let $w\in\FF$ be a non-power, let $\Gamma\defeq\Gamma_B(\inner{w})$, and let $W$ and
    $\phi\colon W\twoheadrightarrow Q$ satisfy the conditions of
    Definition~\ref{def_stable_K_primitivity_rank} for $H=\inner{w}$.
    Then, for every $b\in B$ and every $e\in E_b(\Gamma)$, we have
    $\mathcal{L}(\src(e))\subseteq
    \sum_{e'\in E_b(\Gamma)\setminus\{e\}}\mathcal{L}(\src(e'))$.
\end{theorem}

For $\Gamma\defeq\Gamma_B(\inner{w})$, Theorem~\ref{thm_no_lonely_edges}
says exactly that the restriction of $\hp$ to $\src(E_b(\Gamma))$ is tight
for every $b\in B$ (Example~\ref{example_tight_polymatroids}).
This implies that $\hp\restriction_{\Gamma}$
is tight (by Observation~\ref{obs_tight_on_edges}, and since $\hp\restriction_{\Gamma}$ is a
$\Gamma$-polymatroid by the following Lemma~\ref{lemma_module_polymatroid}).

\begin{lemma}
    \label{lemma_module_polymatroid}
    Let $1\ne H\le\FF$ be finitely generated, denote $\Gamma\defeq\Gamma_B(H)$,
    let $W=W_0\otimes_{K[H]}K[\FF]$ be an \Hmod{} of degree $d$, and let
    $\phi\colon W\twoheadrightarrow Q$ be a surjective $K[\FF]$-linear map that
    does not factor through a proper quotient of \Hmod{}s, with $Q$ finitely
    presented.
    Let $\hp(U)=\dim_K\mathcal{L}(U)$ be the polymatroid from
    Definition~\ref{def_L_of_a_vertex}.
    Then the restriction $\hp\restriction_{\Gamma}$ of $\hp$ to $V(\Gamma)$ is a
    $\Gamma$-polymatroid with $\hp(\{v\})=d$ for every $v\in V(\Gamma)$,
    and $\chi(Q)\le\chi(\hp\restriction_{\Gamma})$.
    Moreover, if $H=\inner{w}$ for a non-power $w\in\FF$, and $\ker(\phi)$ is
    algebraic, and no non-zero quotient $W\twoheadrightarrow\overline{W}$ of
    \Hmod{}s factors through $\phi$, then $\hp\restriction_{\Gamma}$ is tight.
\end{lemma}

In the following proof we use properties of $\Gamma$-polymatroids that we
show in Section~\ref{section_proof_of_Gamma_poly_thm}.

\begin{proof}
    By Observation~\ref{obs_phi_injective_on_W0}, $\phi$ is injective on
    $W_0$, so $\dim_K\phi(W_0)=d$, and $\hp(\{Hg\})=d$ for every coset $Hg$,
    because right multiplication by $g$ is a $K$-linear automorphism of $Q$.
    Denoting $Ub\defeq\{ub : u\in U\}$ for $b\in B$, we have
    $\mathcal{L}(Ub)=\mathcal{L}(U)b$ and hence $\hp(Ub)=\hp(U)$.
    For every finite subgraph $\Delta$ of the Schreier graph,
    $\tar(E_b(\Delta))=\src(E_b(\Delta))b$, so the restriction
    $\hp\restriction_{\Delta}$ of $\hp$ to $V(\Delta)$ is a $\Delta$-polymatroid, with Euler
    characteristic
    \[ \chi(\hp\restriction_{\Delta})\defeq\hp(V(\Delta))
    -\sum_{b\in B}\hp(\src(E_b(\Delta))). \]
    In particular $\hp\restriction_{\Gamma}$ is a $\Gamma$-polymatroid.

    Let $f_1,\ldots,f_d$ be a $K$-basis of $W_0$, let $e_1,\ldots,e_d$ be the
    standard basis of $K[\FF]^d$, and let $N$ be the kernel of the
    $K[\FF]$-linear map $K[\FF]^d\to Q$ that sends $e_i$ to $\phi(f_i)$, which is
    surjective since $\phi(W_0)$ generates $Q$.
    As $K[\FF]^d$ is finitely generated and $Q$ is finitely presented, $N$ is
    finitely generated, and $\chi(Q)=d-\rk(N)$; identifying $Q$ with
    $N\backslash K[\FF]^d$, we have $\mathcal{L}(Hg)=\spn_K\braces{e_ig+N}_{i=1}^d$ for
    every $g\in\FF$.
    As in \cite[Section 3]{ernst2024word}, identify the monomials $e_ig$
    (for $i\le d$ and $g\in\FF$) with the vertices of $d$ copies of
    $\textup{Cay}(\FF,B)$, and recall that the \textbf{support} of an element
    of $K[\FF]^d$ is the set of monomials appearing in it.
    Fix a finite generating set of $N$, and let
    $\T\subseteq\textup{Cay}(\FF,B)$ be a finite subtree containing $1$, the
    prefixes of a generating set of $H$, and every $g\in\FF$ with $e_ig$ in
    the support of one of these generators.
    Let $\T^d$ be the union of the $d$ copies of $\T$, a forest with $d$
    connected components.
    The image $\Gamma'$ of $\T$ under $g\mapsto Hg$ is a finite connected
    subgraph of the Schreier graph of $H\backslash\FF$, and it contains
    $\Gamma$ (as it contains the closed walks at $H$ reading the generators
    of $H$), so its core is $\Gamma$ and $\pi_1(\Gamma')=\pi_1(\Gamma)$.

    We claim that $\chi(Q)=\chi(\hp\restriction_{\Gamma'})$.
    For a set $S$ of monomials let $N|_S$ be the $K$-space of elements of $N$
    supported on $S$.
    Since $N$ is generated by elements supported on $\T^d$, by
    the proof of \cite[Lemma 3.4]{ernst2024word} and by \cite[Theorem 3.8]{ernst2024word},\footnote{
        Both hold over an arbitrary field
        \cite[the opening of Section 3]{ernst2024word}.
    }
    \[ \rk(N)=\dim_K N|_{V(\T^d)}
    -\sum_{b\in B}\dim_K N|_{\src(E_b(\T^d))}. \]
    For every set $S$ of monomials, the kernel of the $K$-linear map
    $\spn_K(S)\to Q$ that sends $s$ to $s+N$ is $N|_S$, so
    $\dim_K N|_S=|S|-\dim_K\spn_K\braces{s+N}_{s\in S}$.
    Every $b$-labeled edge of $\Gamma'$ is the image of a $b$-labeled edge of
    $\T$, and $\mathcal{L}$ depends only on the coset, so the images in $Q$ of
    the monomials in $V(\T^d)$ and in $\src(E_b(\T^d))$ span
    $\mathcal{L}(V(\Gamma'))$ and $\mathcal{L}(\src(E_b(\Gamma')))$,
    respectively.
    Therefore $\dim_K N|_{V(\T^d)}=\abs{V(\T^d)}-\hp(V(\Gamma'))$ and
    $\dim_K N|_{\src(E_b(\T^d))}=\abs{\src(E_b(\T^d))}-\hp(\src(E_b(\Gamma')))$, so
    \[ \rk(N)=\abs*{V(\T^d)}-\sum_{b\in B}\abs*{\src(E_b(\T^d))}
    -\chi(\hp\restriction_{\Gamma'})
    =d-\chi(\hp\restriction_{\Gamma'}), \]
    where the last equality holds because $\T^d$ is a forest with $d$
    connected components (so it has $\abs{V(\T^d)}-d$ edges) and $\src$ is injective on
    $E_b(\T^d)$. This proves the claim, as $\chi(Q)=d-\rk(N)$.

    Finally, $\Gamma'$ is a finite connected $B$-graph whose core is $\Gamma$, and
    $\hp\restriction_{\Gamma'}$ is a $\Gamma'$-polymatroid, so, by Lemma~\ref{lemma_leaf_removal},
    ${\chi(\hp\restriction_{\Gamma})\ge\chi(\hp\restriction_{\Gamma'})=\chi(Q)}$.

    For the last part, let $H=\inner{w}$ for a non-power $w\in\FF$, and assume that
    $\ker(\phi)$ is algebraic and that no
    non-zero quotient of \Hmod{}s factors through $\phi$.
    Then $\hp\restriction_{\Gamma}$ is tight by
    Theorem~\ref{thm_no_lonely_edges} and Observation~\ref{obs_tight_on_edges}.
\end{proof}

\begin{proof}[Proof of Theorem~\ref{thm_stable_K_compressed_rank}]
    Denote $\Gamma\defeq\Gamma_B(H)$. Let $N\le K[\FF]^d$ be a finitely generated submodule with
    $\dim_K((N\cap K[H]^d)\backslash K[H]^d)=d$. By Proposition~\ref{prop_spibarK_module_form},
    there are an \Hmod{} $W$ of degree $d$ and a surjective $K[\FF]$-linear map
    $\phi\colon W\twoheadrightarrow Q$ that does not factor through a proper quotient of \Hmod{}s,
    with $Q$ finitely presented and $\chi(Q)=d-\rk(N)$. Let $\hp\restriction_{\Gamma}$ be the
    $\Gamma$-polymatroid from Lemma~\ref{lemma_module_polymatroid}. By
    Lemma~\ref{lemma_module_polymatroid} and by Theorem~\ref{thm_Gamma_polymatroid_theorem} for
    $\frac1d\hp\restriction_{\Gamma}$, we have
    $\chi(Q)\le\chi(\hp\restriction_{\Gamma})\le d\cdot\prn[\big]{1-\pibar(H)}$, so
    $\rk(N)=d-\chi(Q)\ge d\cdot\pibar(H)$.

    It remains to find $N$ with equality. Let $J\le\FF$ be a subgroup with $H\le J$ and
    $\rk(J)=\pibar(H)$, let $I_J\le K[J]$ be the augmentation ideal of $K[J]$, and let
    $I_J^\FF\defeq I_JK[\FF]$ be the right ideal of $K[\FF]$ that it generates. By
    \cite[Proposition~3.12]{ernst2024word}, whose proof does not use that the field is finite, we
    have $\rk(I_J^\FF)=\rk(J)$. As $K[\FF]$ is a free left $K[J]$-module
    on a right transversal $T$ of $J$ in $\FF$ with $1\in T$, we have
    $I_J^\FF=\bigoplus_{t\in T}I_Jt$, so
    $I_J^\FF\cap K[H]=I_J\cap K[H]$ is the augmentation ideal of $K[H]$, which has codimension $1$ in
    $K[H]$. Hence $N\defeq(I_J^\FF)^d\le K[\FF]^d$ satisfies $\rk(N)=d\cdot\pibar(H)$ and
    $\dim_K((N\cap K[H]^d)\backslash K[H]^d)=d$.
\end{proof}

\begin{proof}
    [Proof of Theorem~\ref{thm_spiK_gap}]
    Denote $\Gamma\defeq\Gamma_B(H)$.
    Let $d\in\N$, and let $W$ and $\phi\colon W\twoheadrightarrow Q$ satisfy
    the conditions of Definition~\ref{def_stable_K_primitivity_rank}.
    By Lemma~\ref{lemma_algebraic_kernel_fp}, $Q$ is finitely presented; let
    $\hp\restriction_{\Gamma}$ be the $\Gamma$-polymatroid from
    Lemma~\ref{lemma_module_polymatroid}.
    By Lemma~\ref{lemma_module_polymatroid} and by Theorem~\ref{thm_Gamma_polymatroid_theorem} for
    $\frac1d\hp\restriction_{\Gamma}$, we have
    $\chi(Q)\le\chi(\hp\restriction_{\Gamma})\le d\cdot\prn[\big]{1-\pibar(H)}$, so
    $-\chi(Q)/d\ge\pibar(H)-1$.
    If $\pi(H)\ge2$, then either $\rk(H)>1$, so that $\pibar(H)-1\ge1$, or $H=\inner{w}$ for a
    non-power $w\in\FF$. In the second case, $\hp\restriction_{\Gamma}$ is tight by
    Lemma~\ref{lemma_module_polymatroid}, so, by
    Theorem~\ref{thm_tight_words} for $\frac1d\hp\restriction_{\Gamma}$, we have
    $\chi(Q)\le\chi(\hp\restriction_{\Gamma})\le-d$, that is,
    $-\chi(Q)/d\ge1$.
    As $W$, $\phi$ and $d$ were arbitrary, $s\pi_K(H)\ge\pibar(H)-1$, and $s\pi_K(H)\ge1$ if
    $\pi(H)\ge2$.
\end{proof}

Theorems~\ref{thm_stable_K_compressed_rank} and~\ref{thm_spiK_gap} can also be proved without
Lemma~\ref{lemma_leaf_removal}. One first conjugates $H$ so that the coset $H$ is a
vertex of $\Gamma$, and reduces to the case where $\ker(\phi)$ is algebraic, by replacing $Q$ with
$A\backslash W$, where $\ker(\phi)=A\oplus P$ and $P$ is free of maximal rank. By
\cite[Corollary 3.10]{ernst2024word} (which holds over any field), for every finite subtree
$\T\subseteq\textup{Cay}(\FF,B)$, if $M\le N\le K[\FF]^d$ are finitely generated, no proper direct
summand of $N$ contains $M$, and $M$ is generated by elements supported on $\T^d$ (defined in the
proof of Lemma~\ref{lemma_module_polymatroid}), then so is $N$. Hence $\T$
can be chosen in the proof of Lemma~\ref{lemma_module_polymatroid} so that $\Gamma'=\Gamma$.

\begin{remark}
For a finitely generated subgroup $1\ne H\le\FF$, an \Hmod{} $W$ and a $K[\FF]$-linear map
$\phi\colon W\to Q$, let $\hp$ be the polymatroid from Definition~\ref{def_L_of_a_vertex}, and
denote $\Gamma\defeq\Gamma_B(H)$.
The subspaces $\mathcal{L}(V(\Gamma))$ and $\mathcal{L}(\src(E_b(\Gamma)))$ for $b\in B$ form a sheaf
on $\Omega_B$, in the sense of \cite[Definition 1.1]{friedman2015sheaves}: its value at $v_B$ is
$\mathcal{L}(V(\Gamma))$, its value at the loop $b$ is $\mathcal{L}(\src(E_b(\Gamma)))$, and its two
restriction maps $\mathcal{L}(\src(E_b(\Gamma)))\to\mathcal{L}(V(\Gamma))$ are the inclusion and the
right multiplication by $b$. Its Euler characteristic, defined in
\cite[Section 1.2.1]{friedman2015sheaves}, is
${\dim_K\mathcal{L}(V(\Gamma))-\sum_{b\in B}\dim_K\mathcal{L}(\src(E_b(\Gamma)))}=\chi(\hp\restriction_{\Gamma})$.
The proof of Theorem~\ref{thm_Gamma_polymatroid_theorem}, however, also uses the values
of a $\Gamma$-polymatroid on other subsets of $V(\Gamma)$.
\end{remark}

\subsection{Reiter's conjecture and small actions}
\label{subsec_Reiter}

This section is about probability in finite groups, and was the original
motivation for this paper.
Choose two permutations $\sigma,\tau\in S_n$
independently and uniformly at random.
Dixon \cite{Dixon1969} proved
$\PR\prn*{\inner*{\sigma,\tau}\supseteq A_n}\to_{n\to\infty} 1$,
confirming a conjecture of Netto.
Babai \cite{Babai1989} proved the following conjecture of Dixon:
\begin{equation}
    \label{eq_Dixon_conjecture}
    \PR\prn*{\inner*{\sigma,\tau}\supseteq A_n}
    = 1 - n^{-1} + O(n^{-2})\qquad\textup{as }n\to\infty.
\end{equation}
The main obstruction for generating $A_n$
is the event that both permutations
have a common fixed point,
providing the $n^{-1}$ term.\footnote{
Dixon \cite{dixon2005asymptotics} later sharpened \eqref{eq_Dixon_conjecture} into an asymptotic
series in $n^{-1}$; in particular, $\PR\prn*{\inner*{\sigma,\tau}\supseteq A_n}
=1-n^{-1}-n^{-2}-4n^{-3}-23n^{-4}+O(n^{-5})$ as $n\to\infty$.
}

Alex Lubotzky conjectured the following generalization of Dixon's result (personal communication):
even if $\sigma$ and $\tau$ are replaced by
$w_1(\sigma, \tau)$ and $w_2(\sigma, \tau)$ for non-commuting words
$w_1, w_2$ in two letters, still
\[ \PR\prn*{\inner*{w_1(\sigma, \tau),w_2(\sigma, \tau)}\supseteq A_n}
\to_{n\to\infty} 1, \]
and more generally,
that if $H\le \FF$ has $1 < \rk(H) < \infty$ and
$\alphaSimUHomFSn$ is a random homomorphism, then
$\PR\prn*{\alpha(H)\supseteq A_n} \to_{n\to\infty} 1$.
For example, if $H = \inner{x,yxy^{-1}}$, then
${\alpha(H) = \inner{\alpha(x), \alpha(yxy^{-1})}}$
is generated by two random conjugate permutations.
Puder (Appendix~\ref{appendix_random_words_gen_A_n}) observed that this generalization
follows from \cite[Theorem 3.14]{chen2024new}.

Asael Reiter, while working on this conjecture of Lubotzky, came up with the following idea:
Since the main obstruction for generating $A_n$ is
having a small invariant set,
it is useful to bound, for every $d\in\N$, the expected number of
common invariant subsets of size $d$ of
$\alpha(H)$ (and thus to bound the
probability of having such a small invariant set);
we denote this expectation by $\EHtoFSnActsND$.
More generally:
\begin{definition}
    \label{def_EHtoFSnActsND}
    Let $H\le \FF$ be a finitely generated subgroup, and let $G$ be a
    finite group acting on a set $X$.
    We denote the expected number of common fixed points of $\alpha(H)$ in
    $X$ by
    \[
        \EHtoFVarActsVar{G}{X} \defeq \E_{\alpha}
        \brackets*{\abs*{X^{\alpha(H)}}}\qquad\textup{for }\alphaSimUHomFVar{G},
    \]
    where, here and below,
    whenever a group $G$ acts on a set $X$ we denote the set of $G$-fixed points by $X^G$.
    In particular, for $d\in \N$, the expected number of common invariant sets of size $d$ of
    $\alpha(H)$ is $\EHtoFSnActsND$.
\end{definition}

\begin{example}
For $H=\FF$, with $r\defeq\abs*{B}$, the random subgroup
$\alpha(\FF) \le S_n$
is generated by the $r$ independent uniformly random
permutations $\alpha(b)$ for $b\in B$.
Each $d$-subset of $[n]$ has probability
$\binom{n}{d}^{-r}$ to be invariant under
$\alpha(\FF)$, so
$
\EHtoFSnActsND = \binom{n}{d}^{1-r}
$
and in particular
$\PR(\textup{There is an invariant set of size }d) = O(n^{(1-r)d})$.
\end{example}

Let $H\le\FF$ be a finitely generated subgroup, and denote by $\textup{Crit}(H)$ the set of the
subgroups $J$ attaining the minimum in the definition \eqref{eq_primitivity_rank} of the primitivity
rank $\pi(H)$. By \cite[Theorem 1.8]{PP15},
$\EHtoFVarActsVar{S_n}{[n]}=n^{1-\rk(H)}+\abs{\textup{Crit}(H)}\,n^{1-\pi(H)}+O(n^{-\pi(H)})$ as
$n\to\infty$. As
$\pibar(H)=\min\{\rk(H),\pi(H)\}$ (if $H$ is a free factor of $J$, then $\rk(J)\ge\rk(H)$, with
equality only for $J=H$), it follows
  that
for $d=1$, the expected number of common fixed points of $\alpha(H)$ is
\[ \EHtoFVarActsVar{S_n}{[n]}
= n^{1-\overline{\pi}(H)}\cdot (|\overline{\textup{Crit}}(H)| + O(n^{-1})), \]
where $\overline{\textup{Crit}}(H)\defeq \braces*{
    J\,\middle|\,
H\le J,\,\,
\rk(J) = \overline{\pi}(H)
}$ was defined in \cite[Corollary 1.5]{jaikin2024free}.
For $d>1$, the problem of computing
$\EHtoFVarActsVar{S_n}{\binom{[n]}{d}}$ is more difficult,
and has more complicated solutions;
see Table~\ref{tab_EHtoFSnActs} for examples.

\begin{table}[ht]
  \centering
  \begin{subtable}[t]{0.46\textwidth}
    \centering
    \begin{tabular}{c|c}
      $H$ & $\EHtoFVarActsVar{S_n}{[n]}$ \\ \hline
      $\FF$ & $n^{-2}$ \\[2pt]
      $\inner{x,y}$ & $n^{-1}$ \\[2pt]
      $\inner{xy^{-1},x^{3},y^{3}}$ & $(n-1)^{-1}$ \\[2pt]
      $\inner{xyx,yx^{2}}$ & $2\,n^{-1}$ \\[2pt]
      $\inner{[x,y],z^{210}}$ & $16\,(n-1)^{-1}$ \\
    \end{tabular}
    \caption{The case $d=1$.}
    \label{tab_EHtoFSnActsN}
  \end{subtable}
  \hfill
  \begin{subtable}[t]{0.46\textwidth}
    \centering
    \begin{tabular}{c|c}
      $H$ & $\EHtoFSnActsND$ \\ \hline
      $\FF$ & $\binom{n}{d}^{-2}$ \\[2pt]
      $\inner{x,y}$ & $\binom{n}{d}^{-1}$ \\[2pt]
      $\inner{x,y^2}$ & $(d+1)\binom{n}{d}^{-1}$ \\[2pt]
      $\inner{[x,y], z}$ & $(1+\varepsilon)\binom{n}{d}^{-1}$ \\
    \end{tabular}
    \caption{General $d$.}
    \label{tab_EHtoFSnActsND}
  \end{subtable}
  \caption{Examples where $B=\{x,y,z\}$, valid on the left for $n\ge210$ and on the right for $n\ge2d$;
  on the right,
  $\varepsilon = \sum_{k=1}^d \prn*{\binom{n}{k} - \binom{n}{k-1}}^{-1}$.}
  \label{tab_EHtoFSnActs}
\end{table}

Still, whenever $d$ is fixed (and $n\to\infty$),
Reiter was able to prove that
for finitely generated \noncyc subgroups $H\le \FF$,
the probability of having an invariant set of size $d$
decays to $0$: by \cite[Claim 4.7]{reiter19} and the proof of \cite[Corollary 4.6]{reiter19},
$\EHtoFSnActsND = O\prn*{n^{-d/\two}}$.
Similarly to Hanna Neumann,
Reiter conjectured \cite[Chapter 7]{reiter19} that the \two factor can be
removed, that is, that
$\EHtoFSnActsND = O\prn*{n^{-d}}$.
This was proved in the previous version of this paper \cite[Theorem~2.28]{shomroniPHNC}, together
with the exact decay rate (Theorem~\ref{thm_Sn_spibard} below).

    \begin{theorem}[{cf.\ \cite[Theorem~2.28]{shomroniPHNC}}]
        \label{thm_Sn_spibard}
        Let $H\le \FF$ be a finitely generated subgroup, and let
        $d\in \N$.
        Then, as $n\to\infty$,
        \[ \EHtoFSnActsND =
        \Theta\prn*{\binom{n}{d}^{1-\overline{\pi}(H)}}. \]
        More generally, for every sequence of transitive actions
        $S_n\acts X_n$ with $\abs*{X_n}=n^{O(1)}$, the same result holds:
        $\EHtoFVarActsVar{S_n}{X_n}=\Theta\prn*{\abs*{X_n}^{1-\pibar(H)}}$.
    \end{theorem}
For example, by Theorem~\ref{thm_Sn_spibard}, for the set $[n]_d$ of $d$-tuples of distinct elements
of $[n]$,
\begin{equation}
    \label{eq_EHtoFSnActsTuples}
    \EHtoFVarActsVar{S_n}{[n]_d} =
    \Theta\prn*{n^{-d\cdot (\overline{\pi}(H)-1)}}.
\end{equation}

We also show the following $q$-analog of Theorem~\ref{thm_Sn_spibard}:\footnote{For $H\ne1$, the
first part of Theorem~\ref{thm_spibarqd} also follows from \cite[Theorem~2.16]{shomroniPHNC} and
Theorem~\ref{thm_stable_K_compressed_rank}; our proof uses neither.}

\begin{theorem}
    \label{thm_spibarqd}
    Let $H\le\FF$ be a finitely generated subgroup, let $q$ be a prime power, and let $d\in\N$. Then, as
    $n\to\infty$,
    \[
        \EHtoFVarActsVar{\GLnFq}{\Grasm_d(\F_q^n)}=\Theta\prn*{q^{-nd(\pibar(H)-1)}}.
    \]
    More generally, for every sequence of transitive actions $\GLnFq\acts X_n$ with
    $\abs*{X_n}=q^{O(n)}$, the same result holds:
    $\EHtoFVarActsVar{\GLnFq}{X_n}=\Theta\prn*{\abs*{X_n}^{1-\pibar(H)}}$.
\end{theorem}

It is possible to compute the exact leading coefficients for every action above, both in
Theorem~\ref{thm_Sn_spibard} and in Theorem~\ref{thm_spibarqd}, using the technique from the previous
version of this paper \cite[Section~4]{shomroniPHNC}. These coefficients, as opposed to the uniform formula
$\abs*{X_n}^{1-\pibar(H)}$, depend on the specific action.

The following theorem is much stronger than Reiter's conjecture \eqref{eq_intro_reiter}, which the
author proved in a previous version of this paper \cite[Theorem~2.29]{shomroniPHNC}:

\begin{theorem}
    \label{thm_reiter_conjecture}
    Let $H\le \FF$ be a finitely generated subgroup and denote
    $t\defeq \abs*{V(\Gamma_B(H))}$.
    Then for every finite group $G$ acting transitively on a set $X$,
    \[ \EHtoFVarActsVar{G}{X}\le\abs*{X^{t}/G}\cdot\abs*{X}^{1-\pibar(H)}, \]
    where $X^{t}/G$ is the set of orbits of the diagonal action of $G$ on
    $X^{t}$.
\end{theorem}
Equivalently, for a point $x_0\in X$, we have
$\PR_{\alphaSimUHomFVar{G}}\prn*{\alpha(H).x_0=x_0}\le\abs*{X^{t}/G}/\abs*{X}^{\pibar(H)}$.

\begin{remark}
Let $H=\inner{w}$ for $1\ne w\in\FF$, and let $t\defeq\abs{V(\Gamma_B(H))}$. As $\pibar(H)=1$, by
Theorem~\ref{thm_reiter_conjecture}, we have the bound $\EHtoFVarActsVar{G}{X}\le\abs*{X^{t}/G}$ for every
finite group $G$ acting transitively on a set $X$.
It is attained, for example, when $w=b^2$ for some $b\in B$ and the action $G\acts X$ is generously transitive,
that is, for every $p, p'\in X$ there is $g\in G$ switching between them: $g.p=p', g.p'=p$.\footnote{By \cite[Proposition 2]{alejandro2003association}, the action $G\acts X$ is generously transitive if and only if the irreducible constituents of its permutation representation are realizable over $\R$ and pairwise non-isomorphic.
One can prove the claim above using the Frobenius--Schur formula for $\E_{a\sim U(G)}[\chi(a^2)]$ for irreducible characters $\chi$.}
This much easier bound is already useful.
Larsen and Shalev \cite[Corollary 4.6]{larsen2018words} proved that for every $w\ne 1$, for almost
simple groups $G$, we have $\PR_{\alphaSimUHomFVar{G}}\prn*{\alpha(w)=1}\to0$ as $\abs*{G}\to\infty$; the
case where the rank of $G$ grows to $\infty$ (including the symmetric groups) also follows from the
inequality $\PR_{\alphaSimUHomFVar{G}}\prn*{\alpha(w).x_0=x_0}\le\abs*{X^{t}/G}/\abs*{X}$ for
$x_0\in X$.\footnote{We
use here the classification of finite simple groups.}
\end{remark}

Theorem~\ref{thm_reiter_conjecture} is most useful for \textbf{small} actions, that is, for sequences of
actions $G_n\acts X_n$ with $\abs*{X_n^t/G_n}=O(1)$ as $n\to\infty$ for every $t\in\N$, like the actions
in Theorems~\ref{thm_Sn_spibard} and~\ref{thm_spibarqd}.
Sequences of primitive actions $G_n\acts X_n$ of almost simple groups with
$|X_n|\to_{n\to\infty}\infty$ but $|X_n^t / G_n| = O(1)_{n\to\infty}$ for every $t\in \N$ are rare:
for large $n$, such actions are \textbf{standard},\footnote{
    Following \cite{burness2018base}, a primitive action of an almost simple group $G$ with socle $G_0$
    on a set $X$ is standard if $G_0=A_m$ and $X$ is an orbit of subsets or of partitions of
    $[m]$, or $G_0$ is a classical group and $X$ is an orbit of subspaces, or of pairs of subspaces, of
    its natural module, or $G_0=\textup{Sp}_m(\F_q)$ with $q$ even and the stabilizer $G_p$ of a point
    $p\in X$ satisfies $G_p\cap G_0=\textup{O}^{\pm}_m(\F_q)$.
    By the Cameron--Kantor conjecture \cite{cameron1993random}, proved by Liebeck and Shalev
    \cite{liebeck1999simple}, with the constant $7$ found by Burness and his coauthors
    (see \cite{burness2018base}), every non-standard primitive action of an almost simple group $G$ on a
    set $X$ has a base of at most $7$ points, that is, at most $7$ points with trivial pointwise
    stabilizer. Then $\abs*{G}\le\abs*{X}^{7}$, so
    $\abs*{X^t/G}\ge\abs*{X}^{t}/\abs*{G}\ge\abs*{X}^{t-7}$.}
like the actions of $S_n$ on $\binom{[n]}{d}$ and of $\GLnFq$ on $\Grasm_d(\F_q^n)$ (through
$\textup{PGL}_n(\F_q)$) in
Theorems~\ref{thm_Sn_spibard} and~\ref{thm_spibarqd}.

Allowing $\abs*{X_n^t/G_n}\to_{n\to\infty}\infty$ gives examples of a different kind, such as
solvable groups.
For example, let $T_n$ be the rooted binary tree with $2^n$ leaves.
Its automorphism group is the iterated wreath product $G_n\defeq \Z/2\wr\Z/2\wr\ldots \wr\Z/2$ ($n$ times).
For finitely generated $H\le\FF$, Theorem~\ref{thm_reiter_conjecture} for the action of $G_n$ on the
set $X_n$ of leaves of $T_n$ gives
$\EHtoFVarActsVar{G_n}{X_n}
\le\frac{\textup{poly}(n)}{2^{n(\pibar(H)-1)}}$.
It is an interesting problem to find a corresponding \enquote{binary tree version} of the HNC.

\subsubsection*{Proof of Reiter's conjecture
(Theorem~\ref{thm_reiter_conjecture})}
\label{subsec_equations}

In the rest of Section~\ref{subsec_Reiter}, by convention,
groups act on sets from the right: $p.g$ denotes the image of $p$ under $g$, so that
$p.(g_1g_2)=p.g_1.g_2$. This is less common than $g.p$, but it suits words in $\FF$, which are
read from left to right.

The proof given by Reiter in \cite[the opening of Chapter 5]{reiter19} is
very general: Reiter observed that
for a finitely generated subgroup
$H=\pi_1(\Gamma, v_0)
\le \pi_1(\Omega_B) = \FF$
and a finite group action 
$G\acts X$, 
for every homomorphism
$\alpha\in\Hom(\FF,G)$,
there is a bijective correspondence
between $\alpha(H)$-fixed points
$x_0\in X$ and functions
$f\colon V(\Gamma)\to X$
mapping $f(v_0) = x_0$ that are
$\alpha$\textbf{-valid}, that is,
for every $b\in B$ and $e\in E_b(\Gamma)$,
\begin{equation}
    \label{eq_valid_func}
    f(\src(e)).\alpha(b)=f(\tar(e)).
\end{equation}

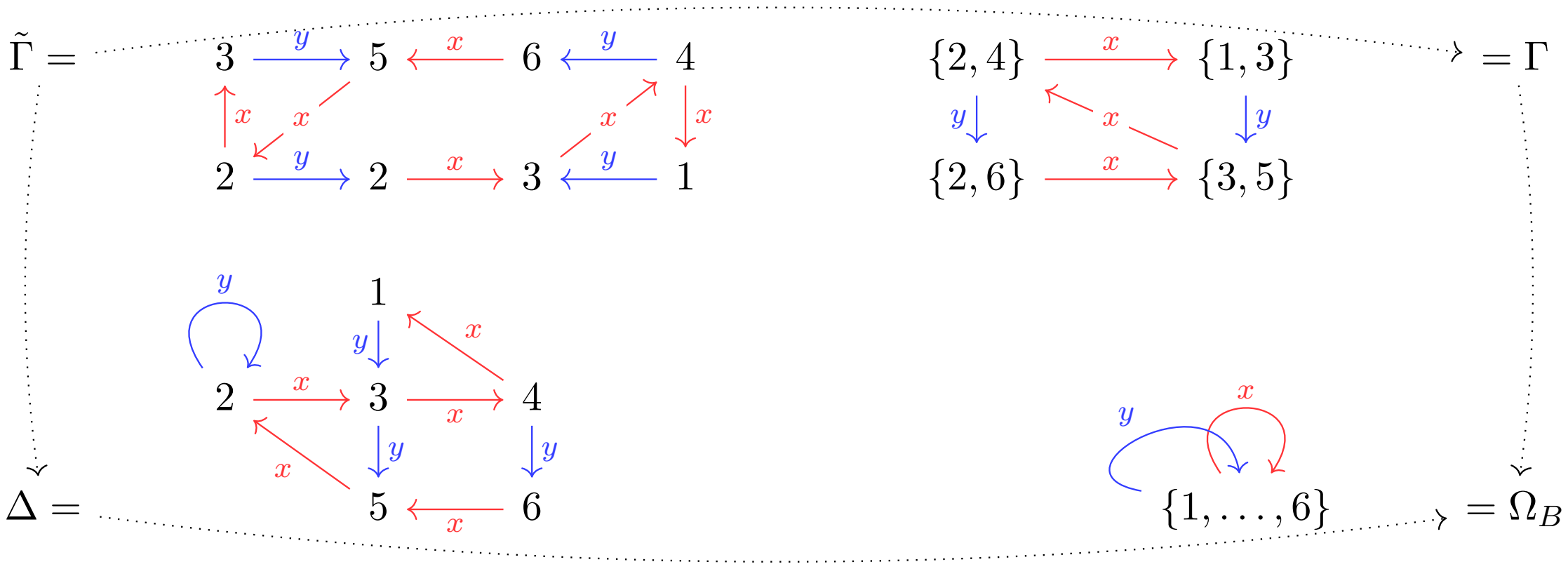
\begin{figure}[t]
    \centering

\begin{tikzcd}[ampersand replacement=\&, row sep=1.2em]
	{\tilde{\Gamma}=} \& 3 \& 5 \& 6 \& 4 \&\& {\{2,4\}} \& {\{1,3\}} \& {=\Gamma} \\
	\& 2 \& 2 \& 3 \& 1 \&\& {\{2,6\}} \& {\{3,5\}} \\
	\&\& 1 \\
	\& 2 \& 3 \& 4 \\
	{\Delta=} \&\& 5 \& 6 \&\&\&\& {\{1,\ldots,6\}} \& {=\Omega_B}
	\arrow[curve={height=-18pt}, dotted, from=1-1, to=1-9]
	\arrow[curve={height=6pt}, dotted, from=1-1, to=5-1]
	\arrow["y", color={rgb,255:red,51;green,61;blue,255}, from=1-2, to=1-3]
	\arrow["x"{description}, color={rgb,255:red,255;green,51;blue,54}, from=1-3, to=2-2]
	\arrow["x"', color={rgb,255:red,255;green,51;blue,54}, from=1-4, to=1-3]
	\arrow["y"', color={rgb,255:red,51;green,61;blue,255}, from=1-5, to=1-4]
	\arrow["x", color={rgb,255:red,255;green,51;blue,54}, from=1-5, to=2-5]
	\arrow["x", color={rgb,255:red,255;green,51;blue,54}, from=1-7, to=1-8]
	\arrow["y"', color={rgb,255:red,51;green,61;blue,255}, from=1-7, to=2-7]
	\arrow["y", color={rgb,255:red,51;green,61;blue,255}, from=1-8, to=2-8]
	\arrow[curve={height=-6pt}, dotted, from=1-9, to=5-9]
	\arrow["x"', color={rgb,255:red,255;green,51;blue,54}, from=2-2, to=1-2]
	\arrow["y", color={rgb,255:red,51;green,61;blue,255}, from=2-2, to=2-3]
	\arrow["x", color={rgb,255:red,255;green,51;blue,54}, from=2-3, to=2-4]
	\arrow["x"{description}, color={rgb,255:red,255;green,51;blue,54}, from=2-4, to=1-5]
	\arrow["y"', color={rgb,255:red,51;green,61;blue,255}, from=2-5, to=2-4]
	\arrow["x", color={rgb,255:red,255;green,51;blue,54}, from=2-7, to=2-8]
	\arrow["x"{description}, color={rgb,255:red,255;green,51;blue,54}, from=2-8, to=1-7]
	\arrow["y"', color={rgb,255:red,51;green,61;blue,255}, from=3-3, to=4-3]
	\arrow["y", color={rgb,255:red,51;green,61;blue,255}, from=4-2, to=4-2, loop, in=55, out=125, distance=10mm]
	\arrow["x", color={rgb,255:red,255;green,51;blue,54}, from=4-2, to=4-3]
	\arrow["x"', color={rgb,255:red,255;green,51;blue,54}, from=4-3, to=4-4]
	\arrow["y", color={rgb,255:red,51;green,61;blue,255}, from=4-3, to=5-3]
	\arrow["x"', color={rgb,255:red,255;green,51;blue,54}, from=4-4, to=3-3]
	\arrow["y", color={rgb,255:red,51;green,61;blue,255}, from=4-4, to=5-4]
	\arrow[curve={height=18pt}, dotted, from=5-1, to=5-9]
	\arrow["x", color={rgb,255:red,255;green,51;blue,54}, from=5-3, to=4-2]
	\arrow["x", color={rgb,255:red,255;green,51;blue,54}, from=5-4, to=5-3]
	\arrow["x", color={rgb,255:red,255;green,51;blue,54}, from=5-8, to=5-8, loop, in=55, out=125, distance=10mm]
	\arrow["y", color={rgb,255:red,51;green,61;blue,255}, from=5-8, to=5-8, loop, in=100, out=170, distance=10mm]
\end{tikzcd}
    \caption{A system of equations
    on $\Gamma$ over the action 
    $S_6\acts \binom{\{1\ldots 6\}}{2}$.}
    \label{fig_Sn_pairs}
\end{figure}

The pair $(\Gamma, f)$ can be 
regarded as a system of equations:
The validity constraints 
\eqref{eq_valid_func}
can be seen as equations with 
variables $\{\alpha(b)\}_{b\in B}$ 
and constants $f(V)\subseteq X$;
see Figure~\ref{fig_Sn_pairs}
for an example.
A substitution
$\alpha\colon B\to G$
may or may not satisfy the 
system of equations;
let $\PR_{\alpha}(\Gamma, f)$ denote
the probability over a random 
$\alpha\sim \textup{Unif}(G^B)$
of satisfying $(\Gamma,f)$.
The group $G$ acts diagonally on
$X^{V(\Gamma)}$, and acts diagonally on
$G^B$ by conjugation.
For $g\in G$, note that
$\alpha$ satisfies $(\Gamma,f)$
if and only if
$\alpha'=g^{-1}\alpha g$ satisfies 
$(\Gamma, f.g)$, which is given by
the equations
\[f(\src(e)).g.\alpha'(b)=f(\tar(e)).g.\]
Therefore $\PR_{\alpha}(\Gamma,f)
=\PR_{\alpha}(\Gamma,f.g)$
depends only on the orbit
$\mathcal{O}(f)\subseteq X^{V(\Gamma)}$
under the diagonal action of $G$.
Reiter's observation then gives
\begin{equation}
    \label{eq_EHtoFGActsX_to_sum_O_P_O}
    \EHtoFVarActsVar{G}{X}
= \sum_{f\colon V(\Gamma)\to X}
\PR_{\alphaSimUHomFVar{G}}
(f\textup{ is }
\alpha\textup{-valid})
= \sum_{\mathcal{O}\in 
X^{V(\Gamma)}/G} |\mathcal{O}|
\cdot \PR(\mathcal{O}),
\end{equation}
where 
$\PR(\mathcal{O})\defeq 
\PR_{\alpha}(\Gamma, f)$ for some
arbitrary representative
$f\in \mathcal{O}$.

For example, if
$G$ is an abelian group acting
transitively on $X$, and $\Gamma$ 
is connected, then for every $f$, we have
$|\mathcal{O}(f)|=|X|$ 
and $\PR_{\alpha}(\Gamma, f)
\in \{0, |X|^{-r}\}$,
where ${r\defeq\abs{\braces{b\in B\mid E_b(\Gamma)\ne\emptyset}}}$.
As a last example, for $H=\inner{x^k}$, we have
$\PR_{\alpha}(\Gamma, f)\cdot
|\mathcal{O}(f)| \in\{0,1\}$ for every $f$.
In the language of systems of equations, the bound Reiter proved in
\cite[Corollary 5.6]{reiter19} is
\[ \PR_{\alpha}(\Gamma, f)\cdot |\mathcal{O}(f)| \le |X|^{-1/\two} \]
for every connected core graph $\Gamma$ with $\chi(\Gamma)<0$ and
every system $(\Gamma,f)$, and
Theorem~\ref{thm_reiter_conjecture} replaces the exponent $1/\two$ by $\pibar(\pi_1(\Gamma))-1$.

If $\chi(\Gamma)=0$, that is,
$\pi_1(\Gamma)=\Z$ corresponds to a
word $w\in \FF$, there are
many systems $f$ of equations on $\Gamma$
that violate the bound proved by Reiter; for example, if $\Gamma$ has one vertex, then
$\PR_{\alpha}(\Gamma, f)\cdot|\mathcal{O}(f)|=1$ for every $f\colon V(\Gamma)\to X$.

For a connected core graph $\Gamma$ with $\chi(\Gamma)<0$, the following proposition was proved in
\cite[Proposition~2.32]{shomroniPHNC} with the bound $\abs{X}^{-1}$, by the argument below.

\begin{proposition}
    \label{thm_equations_in_group_actions}
    Let $\Gamma$ be a finite connected $B$-graph, let $v_0\in V(\Gamma)$, and let
    $H\defeq\pi_1(\Gamma,v_0)$.
    Then for every finite transitive group action $G\acts X$ and every
    $f\colon V(\Gamma)\to X$,
    \[ |\mathcal{O}(f)|\cdot \PR_{\alpha}(\Gamma,f)\le |X|^{1-\pibar(H)}. \]
\end{proposition}
For $H\ne1$, Theorem~\ref{thm_reiter_conjecture} follows from Reiter's observation
\eqref{eq_EHtoFGActsX_to_sum_O_P_O} and Proposition~\ref{thm_equations_in_group_actions}, applied
to $\Gamma\defeq\Gamma_B(H)$ and a vertex $v_0\in V(\Gamma)$: as $\abs{V(\Gamma)}=t$,
\[
    \EHtoFVarActsVar{G}{X}=\sum_{\mathcal{O}\in X^{V(\Gamma)}/G}\abs{\mathcal{O}}\cdot\PR(\mathcal{O})
    \le\abs{X^t/G}\cdot\abs{X}^{1-\pibar(H)}.
\]
For $H=1$, we have $\pibar(H)=0$, $t=0$, $\abs{X^0/G}=1$ and $\EHtoFVarActsVar{G}{X}=\abs{X}$ for every
action $G\acts X$, so Theorem~\ref{thm_reiter_conjecture} holds.

Now we aim to conclude
Proposition~\ref{thm_equations_in_group_actions} from
Theorem~\ref{thm_Gamma_polymatroid_theorem}.
Let $G$ be a finite group, $V$ a finite set,
and for each $v\in V$ let $G_v\le G$ be a subgroup.
In \cite[Theorem 3.1]{chan2002relation}, 
Chan and Yeung showed that the 
function $\hp\colon 2^V\to \R$ defined by
\[\forall U\subseteq V:\,\,\, \hp(U)\defeq
\log\prn[\big]{\brackets[\big]{G:\bigcap\nolimits_{v\in U} G_v}}\]
is an entropy function, and hence a polymatroid.
We are interested in the special case where 
all the subgroups $G_v$ are conjugate;
equivalently, there is a transitive group action $G\acts X$
and $f\colon V\to X$ such that $G_v$ is the stabilizer of $f(v)$.
Recall that in Proposition~\ref{thm_equations_in_group_actions}, 
we are also given a finite connected
$B$-graph $\Gamma$ with $V(\Gamma)=V$ and fundamental group $H\le \FF$,
and a random $\alphaSimUHomFVar{G}$,
and we wish to bound  $|\mathcal{O}(f)|
    \cdot \PR_{\alpha}(\Gamma,f)
    \le |X|^{1-\pibar(H)}$.

\begin{proof}
        [Proof of Proposition~\ref{thm_equations_in_group_actions}]
    Note that $\hp(V)=\log|\mathcal{O}(f)|$ is the logarithm of the orbit
    size of $f$ under the diagonal action of $G$ on $X^V$.
    If $\PR_{\alpha}(\Gamma,f)=0$ the claimed bound is vacuous.
    Otherwise, there is some 
    $\alpha_0\in G^B$ for which all the equations 
    $f(\src(e)).\alpha_0(b)=f(\tar(e))\,\, (b\in B,e\in E_b(\Gamma))$
    hold, so $\hp$ is invariant:
    \[\forall b\in B:\, \forall E'\subseteq E_b(\Gamma):\,\,\,\,
    \hp(\tar(E'))
    = \log\abs*{\mathcal{O}\prn*{f\restriction_{\tar(E')}}}
    = \log\abs*{\mathcal{O}\prn*{f\restriction_{\src(E')}.\alpha_0(b)}}
    = \hp(\src(E')),\]
    and thus $\hp$ is a $\Gamma$-polymatroid.
    By Theorem~\ref{thm_Gamma_polymatroid_theorem},
    $\chi(\hp)\le(1-\pibar(H))\,\hp(\{v\})$ for every $v\in V(\Gamma)$.
    Here $\hp(\{v\})=\log\brackets*{G:G_v}=\log|X|$, since $G\acts X$ is
    transitive.
    Since $\braces*{\alpha(b)}$ are independent, uniform $G$-elements,
    $\log\PR_{\alpha}(\Gamma,f)=-\sum_{b\in B} \hp(E_b(\Gamma))$, so
    \[ \chi(\hp)=\hp(V)-\sum_{b\in B}\hp(E_b(\Gamma))
    =\log\abs*{\mathcal{O}(f)}+\log\PR_{\alpha}(\Gamma,f), \]
    so
    $\abs*{\mathcal{O}(f)}\cdot\PR_{\alpha}(\Gamma,f)\le\abs*{X}^{1-\pibar(H)}$.
\end{proof}

\subsubsection*{Proof of Theorems~\ref{thm_Sn_spibard} and~\ref{thm_spibarqd}}
\label{subsec_small_actions}

By Theorem~\ref{thm_reiter_conjecture}, the upper bounds in Theorems~\ref{thm_Sn_spibard}
and~\ref{thm_spibarqd} follow once we show that the actions there are small (defined after
Theorem~\ref{thm_reiter_conjecture}). For the lower bounds, we use
large orbits of tuples that are invariant under permuting the coordinates. We start with an example;
let $n,t\in\N$ and $d\in\Z_{\ge0}$.

As in \cite[Example~2.30]{shomroniPHNC}, two $t$-tuples of elements of $[n]_d$ are in one $S_n$-orbit
if and only if the same pairs of their $dt$ entries are equal, so $\abs{[n]_d^t/S_n}$ is at most the number
$B_{dt}$ of equivalence relations on $dt$ points (the Bell number). For $m\in\N$ and $n\ge2dm$, the set
$\mathcal{O}$ of the $m$-tuples of elements of $[n]_d$ whose $dm$ entries are distinct is an $S_n$-orbit
that is invariant under permuting the $m$ coordinates, and
$\abs{\mathcal{O}}=n(n-1)\cdots(n-dm+1)\ge(n/2)^{dm}\ge2^{-dm}\abs{[n]_d}^m$.

Thus the actions of $S_n$ on $[n]_d$ are small, and they have
the following property of a sequence of transitive actions $G_n\acts X_n$ of finite groups:
\begin{enumerate}[label=\textup{(G)}]
    \item\label{item_general_position} for every $m\in\N$ there is $c_m>0$ such that, for every large
    enough $n$, some $G_n$-orbit $\mathcal{O}\subseteq X_n^m$ that is invariant under permuting the $m$
    coordinates satisfies $\abs*{\mathcal{O}}\ge c_m\abs*{X_n}^m$.
\end{enumerate}

\begin{lemma}
    \label{lemma_general_position}
    Let $1\ne J\le\FF$ be a finitely generated subgroup, let $\Delta\defeq\Gamma_B(J)$, and let
    $m\defeq\abs{V(\Delta)}$. Let a finite group $G$ act on a finite set $X$, and let $\mathcal{O}\subseteq X^m$ be
    a $G$-orbit that is invariant under permuting the $m$ coordinates. Then for every finitely generated
    $H\le J$,
    \[
        \EHtoFVarActsVar{G}{X}\ge\abs*{\mathcal{O}}\cdot\abs*{X}^{-\abs{E(\Delta)}}.
    \]
\end{lemma}

\begin{proof}
    Identify $X^m$ with $X^{V(\Delta)}$ by a bijection between $[m]$ and $V(\Delta)$. As $H\le J$, we have
    $X^{\alpha(J)}\subseteq X^{\alpha(H)}$ for every $\alpha\in\Hom(\FF,G)$. Hence, by
    \eqref{eq_EHtoFGActsX_to_sum_O_P_O} for $J$ and $\Delta$,
    \[
        \EHtoFVarActsVar{G}{X}\ge\EX_{\alpha}\brackets*{\abs*{X^{\alpha(J)}}}
        =\sum_{f\colon V(\Delta)\to X}\PR_{\alpha}(\Delta,f)\ge\sum_{f\in\mathcal{O}}\PR_{\alpha}(\Delta,f).
    \]
    Let $f\in\mathcal{O}$. For every $b\in B$, as $\src$ and $\tar$ are injective on $E_b(\Delta)$, there
    is a permutation $\sigma$ of $V(\Delta)$ with $\sigma(\src(e))=\tar(e)$ for every $e\in E_b(\Delta)$;
    as $f\circ\sigma\in\mathcal{O}$, there is $g\in G$ with $f\circ\sigma=f.g$, so that
    $f(\src(e)).g=f(\tar(e))$ for every $e\in E_b(\Delta)$. Hence $\PR_{\alpha}(\Delta,f)>0$, and, as in
    the proof of Proposition~\ref{thm_equations_in_group_actions},
    \[
        \PR_{\alpha}(\Delta,f)=\prod_{b\in B}\abs*{\mathcal{O}\prn*{f\restriction_{\src(E_b(\Delta))}}}^{-1}
        \ge\prod_{b\in B}\abs*{X}^{-\abs{E_b(\Delta)}}=\abs*{X}^{-\abs{E(\Delta)}}.\qedhere
    \]
\end{proof}

\begin{proposition}
    \label{prop_small_actions}
    Let $G_n\acts X_n$ be a small sequence of transitive actions of finite groups that satisfies
    \ref{item_general_position}. Then for every finitely generated $H\le\FF$, as $n\to\infty$,
    \[
        \EHtoFVarActsVar{G_n}{X_n}=\Theta\prn*{\abs*{X_n}^{1-\pibar(H)}}.
    \]
\end{proposition}

\begin{proof}
    The upper bound follows from Theorem~\ref{thm_reiter_conjecture}, as the sequence is small. If $H=1$,
    then $\EHtoFVarActsVar{G_n}{X_n}=\abs*{X_n}$ and $\pibar(H)=0$. If $H\ne1$, let $J\le\FF$ with $H\le J$
    and $\rk(J)=\pibar(H)$, let $\Delta\defeq\Gamma_B(J)$ and $m\defeq\abs{V(\Delta)}$, and, for large
    $n$, let $\mathcal{O}\subseteq X_n^m$ be a $G_n$-orbit given by \ref{item_general_position}. As
    $m-\abs{E(\Delta)}=\chi(\Delta)=1-\rk(J)$, by Lemma~\ref{lemma_general_position},
    \[
        \EHtoFVarActsVar{G_n}{X_n}\ge c_m\abs*{X_n}^{m-\abs{E(\Delta)}}=c_m\abs*{X_n}^{1-\pibar(H)}.\qedhere
    \]
\end{proof}

The first parts of Theorems~\ref{thm_Sn_spibard} and~\ref{thm_spibarqd} are the cases
$X_n=\binom{[n]}{d}$ and $X_n=\Grasm_d(\F_q^n)$ of their second parts, as
$\abs{\Grasm_d(\F_q^n)}=\Theta(q^{nd})$. The following observation is a variant of
\cite[Observation~4.14]{shomroniPHNC}, proved by the map used there.

\begin{observation}
\label{obs_index_sandwich}
    For $n\in\N$, let $G_{1,n}\le G_{2,n}\le G_n$ be finite groups. If the sequence of actions
    $G_n\acts G_{1,n}\backslash G_n$ is small and satisfies \ref{item_general_position}, then the
    sequence $G_n\acts G_{2,n}\backslash G_n$ is small and satisfies \ref{item_general_position} as well.
    Indeed, the map $G_{1,n}g\mapsto G_{2,n}g$ commutes with the
    action of $G_n$, and each of its fibers has
    $[G_{2,n}:G_{1,n}]=\abs{G_{1,n}\backslash G_n}/\abs{G_{2,n}\backslash G_n}$ points. Hence, for every
    $t\in\N$, the map applied in every coordinate of $t$-tuples commutes with permuting the coordinates,
    and it maps every
    $G_n$-orbit $\mathcal{O}$ onto a $G_n$-orbit with at least $[G_{2,n}:G_{1,n}]^{-t}\abs{\mathcal{O}}$
    elements.
\end{observation}

By \cite[Section~5.9]{DixonMortimer1996}, the following classification of the subgroups of small index in
$S_n$ goes back to Jordan; the modern formulation is due to Liebeck.

\begin{theorem}[Jordan--Liebeck, {\cite[Theorem 5.2B]{DixonMortimer1996}}]
\label{thm_jordan_liebeck}
    Let $r\in\Z_{\ge1}$. For every large enough $n$, if $P_n\le S_n$ satisfies
    $[S_n : P_n] < \binom{n}{r}$, then, up to conjugation of $P_n$, we have
    $\{1\}\times A_{n-d}\le P_n\le S_d\times S_{n-d}$ for some $d<r$, where
    $S_d\times S_{n-d}\le S_n$ is the setwise stabilizer of $[d]$.\footnote{
        In the other cases of \cite[Theorem 5.2B]{DixonMortimer1996}, $n\le 8$, or $n$ is even and
        $[S_n:P_n]=\frac12\binom{n}{n/2}$, which is larger than $\binom{n}{r}$ for large $n$.}
\end{theorem}

For the second part of Theorem~\ref{thm_Sn_spibard}, we follow the proof of
\cite[Theorem~2.28]{shomroniPHNC}, with Proposition~\ref{prop_small_actions} in place of
\cite[Propositions~4.13 and~4.15]{shomroniPHNC}.

\begin{proof}[Proof of the second part of Theorem~\ref{thm_Sn_spibard}]
    Let $S_n\acts X_n$ be transitive with $\abs*{X_n}=n^{O(1)}$, and let $P_n\le S_n$ be the stabilizer
    of a point of $X_n$, so that $X_n\cong P_n\backslash S_n$. There is $r\in\Z_{\ge1}$ with $[S_n:P_n]=\abs*{X_n}<\binom{n}{r}$ for
    large $n$. By Theorem~\ref{thm_jordan_liebeck}, for a suitable choice of the point,
    $\{1\}\times A_{n-d}\le P_n$ for an integer $0\le d<r$, which may depend on $n$; below, we denote
    $\{1\}\times A_{n-d}$ by $A_{n-d}$. Let $S_n$ act on $Y_n\defeq[n]_d\times\{\pm1\}$ by
    $(p,s).g\defeq(p.g,s\sgn(g))$. For $n\ge d+2$, the map $A_{n-d}g\mapsto((1.g,\ldots,d.g),\sgn(g))$ is
    an $S_n$-equivariant bijection from $A_{n-d}\backslash S_n$ to $Y_n$. Hence, by
    Observation~\ref{obs_index_sandwich} and Proposition~\ref{prop_small_actions}, it suffices to show that
    the actions $S_n\acts Y_n$ are small and satisfy \ref{item_general_position}, with bounds that depend
    only on $r$.

    For $t\in\N$, the map $Y_n^t\to[n]_d^t$ that forgets the signs commutes with the action of $S_n$, and each of its
    fibers has $2^t$ points; hence $\abs{Y_n^t/S_n}\le2^t\abs{[n]_d^t/S_n}\le2^tB_{dt}\le2^tB_{rt}$. For
    $m\in\N$ and $n\ge2rm+2$, let $\mathcal{O}\subseteq[n]_d^m$ be the orbit of the tuples with $dm$
    distinct entries, and let $\mathcal{O}'$ be the set of $((p_1,s_1),\ldots,(p_m,s_m))\in Y_n^m$ with
    $(p_1,\ldots,p_m)\in\mathcal{O}$ and $s_1=\cdots=s_m$. The set $\mathcal{O}'$ is invariant under $S_n$ and under permuting
    the coordinates, and it is one $S_n$-orbit: as $\mathcal{O}$ is one orbit, it remains to note that the
    pointwise stabilizer in $S_n$ of the $dm\le n-2$ entries of a tuple in $\mathcal{O}$ contains a
    transposition, which changes all the signs. Finally,
    $\abs{\mathcal{O}'}=2\abs{\mathcal{O}}\ge2^{1-dm}\abs{[n]_d}^m=2^{1-dm-m}\abs{Y_n}^m\ge2^{1-rm-m}\abs{Y_n}^m$.
\end{proof}

In \cite{shomroniSmallActions}, the following theorem was deduced from the description of the subgroups
of small index in $\SL_n(\F_q)$ in \cite[Proposition~5.2 and Theorem~4.1]{liebeck1983graphs}.

\begin{theorem}[{\cite[Theorem~1.2]{shomroniSmallActions}}]
    \label{thm_tuples_GL}
    Let $q$ be a prime power, let $r,t\in\N$, and let $c\ge1$ be a real number. For every large enough $n$
    and every transitive action $\GLnFq\acts X$ with $\abs*{X}\le c\,q^{rn}$, we have
    $\abs*{X^t/\GLnFq}\le q^{r^2t^2+t}$, and there is a $\GLnFq$-orbit $\mathcal{O}\subseteq X^t$ that is
    invariant under permuting the $t$ coordinates and satisfies
    $\abs*{\mathcal{O}}\ge\abs*{X}^t/(4q^{r^2t^2+t})$.
\end{theorem}
In \cite{shomroniSmallActions}, $r$ is denoted $d$.

\begin{proof}[Proof of the second part of Theorem~\ref{thm_spibarqd}]
    Let $\GLnFq\acts X_n$ be transitive with $\abs*{X_n}=q^{O(n)}$, and let $r\in\N$ with
    $\abs*{X_n}\le q^{rn}$ for every large enough $n$. By Theorem~\ref{thm_tuples_GL} for $c=1$, the
    sequence of these actions is small and satisfies \ref{item_general_position} with
    $c_m\defeq1/(4q^{r^2m^2+m})$. Hence the claim follows from Proposition~\ref{prop_small_actions}.
\end{proof}

\subsection{Bowen's \texorpdfstring{$f$}{f}-invariant and conditional entropy}
\label{section_f_invariant}

This subsection is about measurable dynamics. The rest of the paper does not depend
on it.
Here Theorem~\ref{thm_Gamma_polymatroid_theorem} is applied for a
polymatroid whose values are conditional Shannon entropies
\eqref{eq_conditional_entropy} and the subgroup $H\le \FF$ fixing a generating
partition.

We follow the definitions in \cite[Section 1.2]{Bowen2009AbramovRohlin}.
Let $\FF$ act by measure preserving transformations on a
standard probability space $(X,\mathcal{X},\mu)$,\footnote{
    That is, a space isomorphic modulo null sets to an interval with Lebesgue
    measure together with countably many atoms.
} and let
$\mathcal{A}\subseteq \mathcal{X}$ be an $\FF$-invariant sub-$\sigma$-algebra;
all $\sigma$-algebras and partitions here are understood modulo null sets.
The \textbf{join} $\alpha\vee\beta$ of two partitions is the partition into the
sets $C\cap C'$ with $C\in\alpha$ and $C'\in\beta$, and
$\bigvee_{i=1}^k \alpha_i$ is defined inductively.
The Shannon entropy of a countable partition $\alpha$, and its conditional
entropy given $\mathcal{A}$, are
\begin{equation}
    \label{eq_conditional_entropy}
    \mathcal{H}_\mu(\alpha)\defeq-\sum_{C\in\alpha}\mu(C)\log\mu(C),
\qquad
\mathcal{H}_\mu(\alpha\mid \mathcal{A})\defeq
-\sum_{C\in\alpha}\int_X \E_\mu\brackets*{\one_C\mid \mathcal{A}}
\log \E_\mu\brackets*{\one_C\mid \mathcal{A}}\,d\mu,
\end{equation}
with $0\log 0=0$.
Finally, $\alpha$ is \textbf{generating} if the smallest $\FF$-invariant
$\sigma$-algebra containing it is $\mathcal{X}$.
For a partition $\beta$ with $\mathcal{H}_\mu(\beta)<\infty$, Bowen defined
\cite[Section 1.2]{Bowen2009AbramovRohlin}
\begin{equation}
    \label{eq_Phi}
    \Phi_B(\beta\mid \mathcal{A})
    \defeq (1-2|B|)\mathcal{H}_\mu(\beta\mid \mathcal{A})
    +\sum_{b\in B}\mathcal{H}_\mu(\beta\vee b^{-1}\beta\mid \mathcal{A}),
\end{equation}
and, if $\beta$ is generating, the \textbf{relative $f$-invariant} of the action over
$\mathcal{A}$ \cite[Definition 14]{Bowen2009AbramovRohlin},
\begin{equation}
    \label{eq_relative_f}
    f_{\FF}(X,\mu/\mathcal{A})\defeq\inf\nolimits_{n\ge 0}
    \Phi_B\prn[\big]{\bigvee_{g\in \B_n}g\beta\mid \mathcal{A}},
\end{equation}
where $\B_n\subseteq \FF$ is the ball of radius $n$ in
$\textup{Cay}(\FF,B)$.\footnote{
    In \cite[Theorem B]{Shriver2023RelativeF}, Shriver expressed $f_{\FF}(X,\mu/\mathcal{A})$ as the
    exponential growth rate of an expected number of good models over random sofic approximations
    drawn from a stochastic block model, when $\mathcal{X}$ and $\mathcal{A}$ are generated by the
    translates of finite partitions and the quotient of $X$ by $\mathcal{A}$ has finite $f$-invariant.
}
Bowen proved \cite[Theorem 5.3]{Bowen2009AbramovRohlin} that this definition
does not depend on which generating $\beta$ with $\mathcal{H}_\mu(\beta)<\infty$ is
taken.
We abbreviate $f_{\FF}(X,\mu)\defeq f_{\FF}(X,\mu/\{\emptyset,X\})$, as in
\cite{Bowen2010Invariant}.
The $f$-invariant can be negative: it is $(1-\abs{B})\log N$ for every action on $N$ points with the
uniform measure. Unlike the Kolmogorov--Sinai entropy of a single transformation, it can increase
under a factor map: for $\abs{B}=2$, the factor map constructed by Ornstein and Weiss
\cite{OrnsteinWeiss1987}, recalled in \cite[Section 1]{Bowen2010Invariant}, maps a system with
$f$-invariant $\log 2$ onto a system with $f$-invariant $\log 4$.

We improve two bounds on the $f$-invariant, in the case where some generating
partition $\alpha$ has a large stabilizer
$\stab_{\FF}(\alpha)\defeq\braces*{g\in \FF: g\alpha=\alpha}$.\footnote{
    Recall from Section~\ref{section_intro} that $g\in\stab_{\FF}(\alpha)$ is
    allowed to permute the pieces of $\alpha$.
}
Throughout, $\alpha$ is a countable generating partition with
$\mathcal{H}_\mu(\alpha)<\infty$.
The stabilizer hypothesis depends on which generating partition is taken; the
$f$-invariant $f_{\FF}(X,\mu/\mathcal{A})$ in Theorem~\ref{thm_entropic_stabilizer_gap} does not
depend on $\alpha$.
As $\stab_{\FF}(\alpha)$ need not be finitely generated, we define
$\pibar(S)\defeq\min\braces*{\rk(J)\,\middle|\,S\le J\le\FF}$ for every subgroup $S\le\FF$, as in
\eqref{eq_compressed_rank}.
In \cite[Theorem~2.33]{shomroniPHNC}, the following theorem was proved for
$\pibar(\stab_{\FF}(\alpha))\le2$.

\begin{theorem}
    \label{thm_entropic_stabilizer_gap}
    Let $\mathcal{A}$ be an $\FF$-invariant sub-$\sigma$-algebra. Then
    \[
        f_{\FF}(X,\mu/\mathcal{A})
        \le\prn[\big]{1-\pibar(\stab_{\FF}(\alpha))}\cdot\mathcal{H}_\mu(\alpha\mid\mathcal{A}).
    \]
\end{theorem}

For $\stab_{\FF}(\alpha)=1$, as $\pibar(1)=0$, the bound of Theorem~\ref{thm_entropic_stabilizer_gap}
is $f_{\FF}(X,\mu/\mathcal{A})\le\mathcal{H}_\mu(\alpha\mid\mathcal{A})$.
By \cite[Section~1 and Theorem~3.5]{Seward2016FiniteEntropy}, this bound is not new.
It is an immediate corollary of the definitions \eqref{eq_Phi} and
\eqref{eq_relative_f}, since
$\mathcal{H}_\mu(\beta\vee b^{-1}\beta\mid \mathcal{A})\le 2\mathcal{H}_\mu(\beta\mid \mathcal{A})$.
For non-trivial $\stab_{\FF}(\alpha)$, as $\pibar(\stab_{\FF}(\alpha))\ge1$,
Theorem~\ref{thm_entropic_stabilizer_gap} implies $f_{\FF}(X,\mu/\mathcal{A})\le0$, which also follows
from the formula for the relative $f$-invariant in \cite[Theorem 3.5]{Seward2016FiniteEntropy}
together with \cite[Lemma 3.6]{Seward2016FiniteEntropy}.
For non-cyclic $\stab_{\FF}(\alpha)$, as $\pibar(\stab_{\FF}(\alpha))\ge2$,
Theorem~\ref{thm_entropic_stabilizer_gap} implies
$f_{\FF}(X,\mu/\mathcal{A})\le-\mathcal{H}_\mu(\alpha\mid\mathcal{A})$.\footnote{
    In the special case where $a^k,b^m\in\stab_{\FF}(\alpha)$ for some distinct $a,b\in B$ and
    $k,m\in\Z\setminus\{0\}$, this also follows from
    \cite[Theorem 3.5 and Lemma 3.6]{Seward2016FiniteEntropy}.
}

Let $\pi\colon X\to Y$ be a factor onto a standard probability space and denote
$\mathcal{A}=\pi^{-1}(\mathcal{Y})$.
Bowen proved the Abramov--Rohlin formula
\cites[Theorem 1.3]{Bowen2009AbramovRohlin}[Section 2]{BowenGutman2013Corrigendum}
\begin{equation}
    \label{eq_abramov_rohlin}
    f_{\FF}(X,\mu)=f_{\FF}(Y,\nu)+f_{\FF}(X,\mu/\mathcal{A})
\end{equation}
whenever $X$ and $Y$ have generating partitions of finite Shannon entropy, and
the inequality
\begin{equation}
    \label{eq_bowen_absolute}
    f_{\FF}(Y,\nu)\ge f_{\FF}(X,\mu)-\mathcal{H}_\mu(\alpha)
\end{equation}
when $\alpha$ is finite and $Y$ has a finite generating partition
\cite[Theorem 1.7]{Bowen2010FactorBound}.
We improve the inequality \eqref{eq_bowen_absolute} and \cite[Corollary~2.34]{shomroniPHNC}:

\begin{corollary}
    [Factor monotonicity and strictness]
    \label{thm_f_factor_monotonicity}
    Let $\pi\colon (X,\mathcal{X},\mu)\to (Y,\mathcal{Y},\nu)$ be a factor map onto a standard
    probability space, and assume that $X$ and $Y$ have finite real $f$-invariants. Then
    $f_{\FF}(Y,\nu)\ge f_{\FF}(X,\mu)
    +\prn[\big]{\pibar(\stab_{\FF}(\alpha))-1}\cdot\mathcal{H}_\mu\prn*{\alpha\mid \pi^{-1}(\mathcal{Y})}$.
    In particular:
    \begin{enumerate}[label=\textup{(\alph*)}]
        \item \label{item_factor_monotone}
        If $\stab_{\FF}(\alpha)$ is non-trivial, then
        $f_{\FF}(Y,\nu)\ge f_{\FF}(X,\mu)$.
        \item \label{item_factor_gap}
        If $\stab_{\FF}(\alpha)$ is \noncyc, then
        \[
            f_{\FF}(Y,\nu)\ge f_{\FF}(X,\mu)
            +\mathcal{H}_\mu\prn*{\alpha\mid \pi^{-1}(\mathcal{Y})}.
        \]
        Consequently every proper factor has a strictly larger $f$-invariant, and
        equality of the two $f$-invariants holds only if $\pi$ is an isomorphism
        modulo null sets.
    \end{enumerate}
    If $f_{\FF}(X,\mu)$ is a finite real number and $\stab_{\FF}(\alpha)$ is \noncyc, then the action
    is \textbf{coalescent}: every measure preserving $\FF$-equivariant endomorphism of $X$ is an
    isomorphism.
\end{corollary}

\begin{proof}
    [Proof of Corollary~\ref{thm_f_factor_monotonicity} from
    Theorem~\ref{thm_entropic_stabilizer_gap}]
    Let $\mathcal{A}=\pi^{-1}(\mathcal{Y})$. As $f_{\FF}(X,\mu)$ and $f_{\FF}(Y,\nu)$ are finite, by
    the Abramov--Rohlin formula
    \eqref{eq_abramov_rohlin} and by Theorem~\ref{thm_entropic_stabilizer_gap},
    \[
        f_{\FF}(Y,\nu)=f_{\FF}(X,\mu)-f_{\FF}(X,\mu/\mathcal{A})
        \ge f_{\FF}(X,\mu)+\prn[\big]{\pibar(\stab_{\FF}(\alpha))-1}\cdot\mathcal{H}_\mu(\alpha\mid\mathcal{A}).
    \]

    If $f_{\FF}(Y,\nu)=f_{\FF}(X,\mu)$, for example if $Y=X$, then
    $0\ge\mathcal{H}_\mu(\alpha\mid\mathcal{A})$ by \ref{item_factor_gap}, so
    $\mathcal{H}_\mu(\alpha\mid\mathcal{A})=0$. Then $\alpha$ is $\mathcal{A}$-measurable;
    as $\mathcal{A}$ is invariant and $\alpha$ is generating, $\mathcal{A}=\mathcal{X}$, so
    $\pi$ is an isomorphism modulo null sets, because the spaces are standard.
\end{proof}

\begin{example}
    \label{example_homogeneous_processes}
    Let $I$ be a transitive right $\FF$-set, fix $i_0\in I$, and let
    $J\defeq\stab_{\FF}(i_0)$, so that $I$ is identified with
    $J\backslash\FF$.
    For a finite or countable alphabet $\Sigma$, the group $\FF$ acts on $\Sigma^I$ by
    $(g.x)_i=x_{ig}$.
    Let $\mu$ be any invariant probability measure on $\Sigma^I$, and let
    $\xi\defeq\braces*{\{x\in \Sigma^I: x_{i_0}=a\}: a\in \Sigma}$ be the partition
    according to the coordinate at $i_0$.
    Then $\xi$ is generating and $J\le \stab_{\FF}(\xi)$.
    If $\mathcal{H}_\mu(\xi)<\infty$, then by
    Theorem~\ref{thm_entropic_stabilizer_gap} with $\alpha=\xi$, we have
    $f_{\FF}(\Sigma^I,\mu/\mathcal{A})\le 0$ for every invariant $\mathcal{A}$ if
    $J$ is non-trivial, and
    $f_{\FF}(\Sigma^I,\mu/\mathcal{A})\le -\mathcal{H}_\mu(\xi\mid \mathcal{A})$
    if $J$ is \noncyc. Hence, by
    Corollary~\ref{thm_f_factor_monotonicity}, the process is coalescent if
    $J$ is \noncyc and its $f$-invariant is a finite real number.

    Some product measures attain the bound of Theorem~\ref{thm_entropic_stabilizer_gap}.
    Assume now that $J$ is finitely generated and that $\mu$ is a product measure with
    $\mathcal{H}_\mu(\xi)<\infty$. By the proof of \cite[Proposition~6.6]{Seward2016FiniteEntropy},
    which Seward credited to Bowen, $f_{\FF}(\Sigma^I,\mu')=0$ for some product measure $\mu'$
    when $J=\inner{t}$ with $t\in B$. For $n\in\Z_{\ge0}$, denote by $\Delta_n$ the subgraph of the
    Schreier graph $J\backslash\textup{Cay}(\FF,B)$ induced on $I_n\defeq\{i_0g:g\in\B_n\}$. The
    partition $\bigvee_{g\in\B_n}g\xi$ is the partition according to the coordinates at $i_0g^{-1}$ for
    $g\in\B_n$, that is, in $I_n$. For $b\in B$, denote $I_nb\defeq\{ib:i\in I_n\}$; then
    $b^{-1}\bigvee_{g\in\B_n}g\xi$ is the partition according to the coordinates in $I_nb$. Since
    $\abs{I_nb}=\abs{I_n}$, we have
    $\abs{E_b(\Delta_n)}=\abs{I_n\cap I_nb}=2\abs{I_n}-\abs{I_n\cup I_nb}$. As the coordinates are
    independent and identically distributed, by the definition \eqref{eq_Phi},
    \[
        \Phi_B\prn[\big]{\bigvee_{g\in\B_n}g\xi\mid\{\emptyset,\Sigma^I\}}
        =\Bigl((1-2\abs{B})\abs{I_n}+\sum_{b\in B}\abs{I_n\cup I_nb}\Bigr)\cdot\mathcal{H}_\mu(\xi)
        =\chi(\Delta_n)\cdot\mathcal{H}_\mu(\xi).
    \]
    The graph $\Delta_n$ is connected, and its fundamental group at $i_0$ is a free factor of
    $J$, equal to $J$ when $\B_n$ contains a finite generating set of $J$, as $\Delta_n$ then contains
    the closed walks at $i_0$ reading these generators. Hence
    $\chi(\Delta_n)=1-\rk\prn[\big]{\pi_1(\Delta_n,i_0)}\ge1-\rk(J)$, with equality for large $n$,
    so, by the definition \eqref{eq_relative_f},
    $f_{\FF}(\Sigma^I,\mu)=\prn[\big]{1-\rk(J)}\cdot\mathcal{H}_\mu(\xi)$.
    Consequently, if $\rk(J)=\pibar(J)$, then, as $\pibar(J)\le\pibar(\stab_{\FF}(\xi))$, we have
    $f_{\FF}(\Sigma^I,\mu)=\prn[\big]{1-\pibar(J)}\cdot\mathcal{H}_\mu(\xi)
    \ge\prn[\big]{1-\pibar(\stab_{\FF}(\xi))}\cdot\mathcal{H}_\mu(\xi)$, so the bound of
    Theorem~\ref{thm_entropic_stabilizer_gap} with $\alpha=\xi$ and $\mathcal{A}=\{\emptyset,\Sigma^I\}$
    is attained.
\end{example}

\subsubsection*{Entropy on a Stallings core graph}
\label{subsec_entropy_on_a_core}

Let $H\le \stab_{\FF}(\alpha)$ be a non-trivial finitely generated subgroup,
and let $\Gamma\defeq\Gamma_B(H)$ be its Stallings core graph, which is the
core of the Schreier graph $H\backslash\textup{Cay}(\FF,B)$, so that
$V(\Gamma)\subseteq H\backslash\FF$.
For a coset $v=Hg$ let $\alpha_v\defeq g^{-1}\alpha$, which is well defined
because every element of $H$ fixes $\alpha$, and for a finite set $U$ of cosets
define
\begin{equation}
    \label{eq_core_rank}
    \hp(U)\defeq \mathcal{H}_\mu\prn[\big]{\bigvee_{v\in U}\alpha_v\mid \mathcal{A}},
    \qquad \hp(\emptyset)\defeq 0 .
\end{equation}
For finite sets $U\subseteq U'$ and $W$ of cosets, by the chain rule for conditional
entropy,
\[
    \hp(U\cup W)-\hp(U)
    =\mathcal{H}_\mu\prn[\big]{\bigvee_{v\in W}\alpha_v\mid
    \mathcal{A}\vee\bigvee_{v\in U}\alpha_v}\ge 0,
\]
and, as conditioning does not increase entropy,
$\hp(U'\cup W)-\hp(U')\le\hp(U\cup W)-\hp(U)$. Hence $\hp$ is monotone and
submodular, that is, a polymatroid.
We stress that $\hp$ is defined on every finite subset of $H\backslash\FF$.

\begin{lemma}
    \label{lemma_core_upper_bound}
    The restriction $\hp\restriction_{\Gamma}$ of $\hp$ to $V(\Gamma)$ is a
    $\Gamma$-polymatroid, with $\hp(\{v\})=\mathcal{H}_\mu(\alpha\mid \mathcal{A})$ for
    every $v\in V(\Gamma)$, and
    $f_{\FF}(X,\mu/\mathcal{A})\le \chi(\hp\restriction_{\Gamma})$.
\end{lemma}

\begin{proof}
    For every finite $U\subseteq H\backslash\FF$ and $b\in B$ denote
    $Ub\defeq\{Hgb: Hg\in U\}$.
    For $g\in\FF$ and $b\in B$, by definition,
    $\alpha_{Hgb}=b^{-1}\alpha_{Hg}$, so
    $\bigvee_{v\in Ub}\alpha_v=b^{-1}\bigvee_{v\in U}\alpha_v$, and
    as $\mu$ and $\mathcal{A}$ are invariant, $\hp(Ub)=\hp(U)$; in particular
    $\hp(\tar(E'))=\hp(\src(E'))$ for every $E'\subseteq E_b(\Gamma)$.
    Similarly
    $\hp(\{Hg\})=\mathcal{H}_\mu(g^{-1}\alpha\mid\mathcal{A})
    =\mathcal{H}_\mu(\alpha\mid\mathcal{A})$ for every $g\in\FF$.
    Then $\src(E_b(\Gamma))\cdot b=V(\Gamma)\cap V(\Gamma)\cdot b$, since an edge of the Schreier
    graph between two vertices of $\Gamma$ is in $\Gamma$: otherwise, followed by a non-backtracking
    path in $\Gamma$ back to its source, it would form a non-trivial cyclically non-backtracking
    closed walk that is not contained in the core $\Gamma$ of the Schreier graph, contrary to
    Definition~\ref{def_stallings_core_graph}. By submodularity,
    \begin{equation}
        \label{eq_union_bound}
        \begin{split}
            \hp(V(\Gamma)\cup V(\Gamma)b)
            &\le \hp(V(\Gamma))+\hp(V(\Gamma)b)-\hp(V(\Gamma)\cap V(\Gamma)b)\\
            &= 2\hp(V(\Gamma))-\hp(\src(E_b(\Gamma))).
        \end{split}
    \end{equation}
    Let $\beta\defeq\bigvee_{v\in V(\Gamma)}\alpha_v$.
    Every $\alpha_v$ is a translate of the generating partition $\alpha$, so
    $\beta$ is generating, $\mathcal{H}_\mu(\beta)\le\abs{V(\Gamma)}\,\mathcal{H}_\mu(\alpha)<\infty$, and
    $\mathcal{H}_\mu(\beta\mid \mathcal{A})=\hp(V(\Gamma))$, while
    $\mathcal{H}_\mu(\beta\vee b^{-1}\beta\mid \mathcal{A})
    =\hp(V(\Gamma)\cup V(\Gamma)b)$.
    By the definition \eqref{eq_Phi} and the bound \eqref{eq_union_bound},
    \[ \Phi_B(\beta\mid \mathcal{A})
    =(1-2\abs{B})\hp(V(\Gamma))+\sum_{b\in B}\hp(V(\Gamma)\cup V(\Gamma)b)
    \le\hp(V(\Gamma))-\sum_{b\in B}\hp(\src(E_b(\Gamma)))
    =\chi(\hp\restriction_{\Gamma}), \]
    and $f_{\FF}(X,\mu/\mathcal{A})\le\Phi_B(\beta\mid \mathcal{A})$ by the
    definition \eqref{eq_relative_f}, with $n=0$.
\end{proof}

\begin{observation}
    \label{lemma_pibar_fg_subgroups}
    If $S\le\FF$, then
    $\pibar(S)=\max\braces*{\pibar(H)\,\middle|\,H\le S\textup{ is finitely generated}}$.
\end{observation}

\begin{proof}
    For a subgroup $H\le S$, every subgroup $J\ge S$ contains $H$, so $\pibar(H)\le\pibar(S)$. As $S$
    is countable, it is the union of finitely generated subgroups $H_1\le H_2\le\cdots$. Similarly,
    $\pibar(H_1)\le\pibar(H_2)\le\cdots\le\rk(\FF)$, so there is $\ell\in\N$ with
    $\pibar(H_i)=\pibar(H_\ell)$ for every $i\ge\ell$. Denote
    $\overline{\Crit}(H_i)\defeq\braces*{J\,\middle|\,H_i\le J\le\FF,\ \rk(J)=\pibar(H_i)}$; it is
    non-empty, and it contains $\overline{\Crit}(H_{i+1})$ if $i\ge\ell$. Every
    $J\in\overline{\Crit}(H_i)$ is algebraic over $H_i$, that is, $H_i$ is not contained in any proper
    free factor of $J$, because a proper free factor of $J$ containing $H_i$ would have rank smaller
    than $\rk(J)=\pibar(H_i)$. By \cite[Proposition~3.7(ii)]{miasnikov2007algebraic}, only finitely
    many subgroups of $\FF$ are algebraic over $H_i$; hence $\overline{\Crit}(H_i)$ is finite.
    Therefore some $J$ belongs to $\bigcap_{i\ge\ell}\overline{\Crit}(H_i)$. Then $J$ contains every
    $H_i$, hence $S$, so $\pibar(S)\le\rk(J)=\pibar(H_\ell)$, and the maximum is attained at $H_\ell$.
\end{proof}

\begin{proof}
    [Proof of Theorem~\ref{thm_entropic_stabilizer_gap}]
    The case $\stab_{\FF}(\alpha)=1$ was proved in the paragraph after
    Theorem~\ref{thm_entropic_stabilizer_gap}. If $\stab_{\FF}(\alpha)\ne1$, then, by
    Observation~\ref{lemma_pibar_fg_subgroups}, some finitely generated subgroup $H\le\stab_{\FF}(\alpha)$
    satisfies $\pibar(H)=\pibar(\stab_{\FF}(\alpha))\ge1$, so $H\ne1$, and, by
    Lemma~\ref{lemma_core_upper_bound} for this $H$ and by Theorem~\ref{thm_Gamma_polymatroid_theorem},
    \[
        f_{\FF}(X,\mu/\mathcal{A})\le\chi(\hp\restriction_{\Gamma})
        \le\prn[\big]{1-\pibar(H)}\cdot\mathcal{H}_\mu(\alpha\mid\mathcal{A}).
        \qedhere
    \]
\end{proof}

\subsection{Entropy in symmetric groups}
\label{section_entropy_Sn}

This subsection depends only on the introduction, and the rest of the paper does not depend on it. We
prove Conjecture~3 of Alekseev, Schneider and Thom \cite{AlekseevSchneiderThom2025}, Theorem~\ref{thm_AST}
below, and an effective version of it, Corollary~\ref{cor_AST_effective}. We deduce them from an entropy
bound, Theorem~\ref{thm_entropy_restriction}, by two known transport-entropy inequalities,
Theorems~\ref{thm_Samson} and~\ref{thm_tensorization}: one on $S_n$, in the form proved by Samson
\cite{Samson2017}, and its tensorization, which is obtained by the method introduced by Marton in
\cite{Marton1996}. We prove Theorem~\ref{thm_entropy_restriction} by applying
Theorem~\ref{thm_Gamma_polymatroid_theorem} to $\Gamma$-polymatroids of conditional entropies.

By convention (as in the rest of this paper), permutations act from the right:
$i.(\sigma\tau)=(i.\sigma).\tau$. Let $\textup{Unif}(\Omega)$ be the uniform distribution on a finite set
$\Omega$. As in \cite[Sections~1 and~4.2]{AlekseevSchneiderThom2025}, for $n,d\in\N$, we denote the
normalized Hamming distance on $S_n^d$ by
$\dHam((\sigma_j)_{j\in[d]},(\tau_j)_{j\in[d]})\defeq\sum_j\abs{\{i\in[n]:i.\sigma_j\ne i.\tau_j\}}/n$. For
two distributions $\mu$ and $\nu$ on a finite set equipped with a metric $\mathrm{dist}$ (on $S_n^d$, we
use $\dHam$), the \textbf{Kantorovich--Rubinstein distance} $W_1(\mu,\nu)$ is the minimum of
$\E[\mathrm{dist}(X,Y)]$ over the pairs $(X,Y)$ of random variables on the same probability space with
marginal distributions $X\sim\mu$ and $Y\sim\nu$.

\begin{theorem}[{\cite[Conjecture~3]{AlekseevSchneiderThom2025}}]
    \label{thm_AST}
    Let $d\in\N$, and let $w_1,\ldots,w_d\in\FF$. If $H\defeq\inner{w_1,\ldots,w_d}$ is compressed of rank
    $d$ (see after \eqref{eq_compressed_rank}), then $(w_1,\ldots,w_d)$ is \textbf{simultaneously asymptotically equidistributed}, that is, for
    $n\in\N$ and $\alphaSimUHomFSn$, the distribution $\nu_n$ of the tuple $(\alpha(w_1),\ldots,\alpha(w_d))$ satisfies
    $W_1(\nu_n,\textup{Unif}(S_n^d))\to0$ as $n\to\infty$.
\end{theorem}

In \cite[Corollary~1.3 and Proposition~4.6]{AlekseevSchneiderThom2025}, Alekseev, Schneider and Thom proved
Theorem~\ref{thm_AST} for $d=1$ (i.e., a single word), for the pairs $(x,y^k)$ with $0\ne k\in\Z$, and for
$(x,yxy^{-1})$.

Recall that the \textbf{entropy} of a random variable $X$ with finite support is
\[
    \mathcal{H}(X)\defeq-\sum_{a\in\supp(X)}\PR(X=a)\log\PR(X=a).
\]
For the sake of concreteness in our next theorem, for a finitely generated subgroup $H\le\FF$, denote
$C_H\defeq(\abs{B}+1)\prn[\big]{\pibar(H)+2\abs{V(\Gamma_B(H))}}$.

\begin{theorem}
    \label{thm_entropy_restriction}
    Let $H\le\FF$ be a finitely generated subgroup. For every $n\ge2$ and $\alphaSimUHomFSn$, we have
    $0\le\pibar(H)\log(n!)-\mathcal{H}(\alpha{\restriction}_H)\le C_H\sqrt{n}\,(\log(n+1))^2$.
\end{theorem}

\begin{corollary}
    \label{cor_AST_effective}
    Let $d\in\N$, let $w_1,\ldots,w_d\in\FF$, and let $H\defeq\inner{w_1,\ldots,w_d}$. If $\pibar(H)=d$, then,
    for every $n\ge2$ and $\alphaSimUHomFSn$, the distribution $\nu$ of $(\alpha(w_1),\ldots,\alpha(w_d))$
    satisfies $W_1(\nu,\textup{Unif}(S_n^d))\le\sqrt{2d\,C_H}\,n^{-1/4}\log(n+1)$. Hence Theorem~\ref{thm_AST}
    holds.
\end{corollary}

\subsubsection*{Proof of Corollary~\ref{cor_AST_effective}}

For distributions $\nu$ and $\mu$ on a finite set $\Omega$ and $X\sim\nu$, the \textbf{relative entropy} is
$D(\nu\,\|\,\mu)\defeq\E[\log(\nu(X)/\mu(X))]\ge0$, with $\log(c/0)\defeq\infty$ for $c>0$; thus
$D(\nu\,\|\,\textup{Unif}(\Omega))=\log\abs{\Omega}-\mathcal{H}(X)$.

\begin{theorem}[{\cite[Theorem~1.6(a)]{Samson2017}}]
    \label{thm_Samson}
    Let $n\ge2$. For the metric $n\,\dHam$ on $S_n$, every distribution $\nu$ on $S_n$ satisfies
    $\tfrac{1}{2}\,W_1(\nu,\textup{Unif}(S_n))^2\le(n-1)\,D(\nu\,\|\,\textup{Unif}(S_n))$.
\end{theorem}

In \cite{Samson2017}, $D(\nu\,\|\,\mu)$ is written $H(\nu|\mu)$ and $n\,\dHam$ is written $d_H$;
Theorem~\ref{thm_Samson} is the case $\nu_2=\mu=\textup{Unif}(S_n)$ of the inequality
\cite[(1.7)]{Samson2017} for the $2$-local group $S_n$, with $c(2)=2$ and $K_n=n-1$. In the second comment
after \cite[Theorem~1.6]{Samson2017}, Samson noted that Hoeffding's inequality for bounded martingales also
implies the dual form \cite[(1.11)]{Samson2017} of Theorem~\ref{thm_Samson}, a bound on exponential moments
of $1$-Lipschitz functions.

\begin{theorem}[{\cite[Corollary~4.16]{vanHandel2016}}]
    \label{thm_tensorization}
    Let $d\in\N$ and $\kappa>0$. For $j\in[d]$, let $\mu_j$ be a distribution on a finite set $\Omega_j$ with
    a metric $\mathrm{dist}_j$ such that $W_1(\nu,\mu_j)\le\sqrt{2\kappa\,D(\nu\,\|\,\mu_j)}$ for every
    distribution $\nu$ on $\Omega_j$, and let $c_j>0$, with $\sum_jc_j^2=1$. Then, for
    $\Omega\defeq\Omega_1\times\cdots\times\Omega_d$ with the metric
    $(\omega,\omega')\mapsto\sum_jc_j\,\mathrm{dist}_j(\omega_j,\omega'_j)$ and for
    $\mu\defeq\mu_1\otimes\cdots\otimes\mu_d$, every distribution $\nu$ on $\Omega$ satisfies $W_1(\nu,\mu)\le\sqrt{2\kappa\,D(\nu\,\|\,\mu)}$.
\end{theorem}

In \cite{vanHandel2016}, $\kappa$ is written $\sigma^2$, the $\Omega_j$ need not be finite, and $W_1$ is
defined by Lipschitz functions; by \cite[Definition~4.6 and Theorem~4.13]{vanHandel2016}, on finite sets, it
is the $W_1$ defined here.

\begin{proof}[End of the proof of Corollary~\ref{cor_AST_effective}]
    By Theorem~\ref{thm_Samson}, Theorem~\ref{thm_tensorization} applies to $\mu_j=\textup{Unif}(S_n)$,
    $\mathrm{dist}_j=n\,\dHam$, $\kappa=n-1$ and $c_j=d^{-1/2}$; then $\mu=\textup{Unif}(S_n^d)$, and the
    metric in Theorem~\ref{thm_tensorization} on $S_n^d$ is $n\,d^{-1/2}\dHam$. As
    $(\alpha(w_1),\ldots,\alpha(w_d))$ and $\alpha{\restriction}_H$ are functions of each other, we have
    $D(\nu\,\|\,\textup{Unif}(S_n^d))=d\log(n!)-\mathcal{H}(\alpha{\restriction}_H)$. Hence, by
    Theorem~\ref{thm_entropy_restriction} for $\pibar(H)=d$, and as ${(n-1)}\sqrt{n}\le n^{3/2}$,
    \[
        W_1\prn[\big]{\nu,\textup{Unif}(S_n^d)}
        \le\frac{\sqrt{d}}{n}\sqrt{2(n-1)\prn[\big]{d\log(n!)-\mathcal{H}(\alpha{\restriction}_H)}}
        \le\sqrt{2d\,C_H}\,n^{-1/4}\log(n+1).
    \]
    As $\pibar(H)\le\rk(H)\le d$, the subgroup $H$ is compressed of rank $d$ if and only if $\pibar(H)=d$;
    hence, as $\lim_{n\to\infty}n^{-1/4}\log(n+1)=0$, Theorem~\ref{thm_AST} holds.
\end{proof}

\subsubsection*{Proof of Theorem~\ref{thm_entropy_restriction}}

We obtain a uniformly random homomorphism $\FF\to S_n$ by inserting the points $2,\ldots,n$, one at a time,
into the cycles of the permutations $\alpha(b)$ for $b\in B$, or as new fixed points. We bound from below, by
Theorem~\ref{thm_Gamma_polymatroid_theorem}, the increase of the entropy of the restriction to $H$ at each
insertion, up to an error that we control by averaging; we explain this in more detail after setting up
the notation.

We start by recalling some properties and notation regarding entropy. Let $X$, $Y$ and $Z$ be random
variables, and let $c$ be a value of $Y$. We denote by $\mathcal{H}(X\mid Y=c)$ the entropy of the
conditional distribution of $X$ given $Y=c$, and
$\mathcal{H}(X\mid Y)\defeq\sum_c\PR(Y=c)\,\mathcal{H}(X\mid Y=c)$. The identity
$\mathcal{H}(X,Y\mid Z)=\mathcal{H}(X\mid Z)+\mathcal{H}(Y\mid X,Z)$
\cite[the corollary of Theorem~2.2.1]{CoverThomas2006} is called the \emph{chain rule}. By
\cite[Lemma~2.1.1 and Theorems~2.6.4 and~2.6.5]{CoverThomas2006}, applied to the conditional distributions
given each value of $Y$, we have $0\le\mathcal{H}(X\mid Y)\le\log\abs{\supp(X)}$ if $\abs{\supp(X)}<\infty$,
with $\mathcal{H}(X\mid Y)=\log\abs{\supp(X)}$ if the conditional distribution of $X$ given $Y=c$ is
$\textup{Unif}(\supp(X))$ for every value $c$ of $Y$, and \emph{conditioning on more reduces entropy}:
$\mathcal{H}(X\mid Y,Z)\le\mathcal{H}(X\mid Y)$. If each of $X$ and $Y$ is a function of the other, we say
that $X$ and $Y$ \textbf{determine each other}, and denote this by $X\equiv Y$; then $X$ and $Y$ can replace
each other in every entropy and conditional entropy. If $(X,Z)\equiv(Y,Z)$, then, by the chain rule,
$\mathcal{H}(X\mid Z)=\mathcal{H}(Y\mid Z)$. For every function $f$, as $X\equiv(f(X),X)$, by the chain rule,
$\mathcal{H}(X)=\mathcal{H}(f(X))+\mathcal{H}(X\mid f(X))\ge\mathcal{H}(f(X))$.

Let $H\le\FF$ be a finitely generated subgroup, let $n\ge2$, and let $\alphaSimUHomFSn$. By the definition
\eqref{eq_compressed_rank} of $\pibar(H)$, there is a subgroup $J\ge H$ of $\FF$ of rank $\pibar(H)$. As
$\alpha{\restriction}_H$ is a function of $\alpha{\restriction}_J$, it takes at most
$\abs{\Hom(J,S_n)}=(n!)^{\pibar(H)}$ values; hence $\mathcal{H}(\alpha{\restriction}_H)\le\pibar(H)\log(n!)$.

Let $\Gamma\defeq\Gamma_B(H)$. We may assume that $H\ne1$ and that $H=\pi_1(\Gamma,v_0)$ for some vertex
$v_0\in V(\Gamma)$. Fix a spanning tree $T$ of $\Gamma$. For $v\in V(\Gamma)$, let $g_v\in\FF$ be read along
the path in $T$ from $v_0$ to $v$, and, for $b\in B$ and $e\in E_b(\Gamma)$, let
$h_e\defeq g_{\src(e)}\,b\,g_{\tar(e)}^{-1}\in H$. If $e\in E(T)$, then $g_{\tar(e)}=g_{\src(e)}b$, so
$h_e=1$; by \cite[Lemma~6.1]{kapovich2002stallings}, the elements $h_e$ for $e\in E(\Gamma)\setminus E(T)$
form a basis of $H$. In particular, $\alpha{\restriction}_H\equiv(\alpha(h_e))_{e\in E(\Gamma)\setminus E(T)}$.

For $m\ge1$, we identify $S_m$ with the stabilizer of $m+1$ in $S_{m+1}$. For $\alpha_m\in\Hom(\FF,S_m)$ and
$i\in[m+1]$, let $\rho_m(i)\colon V(\Gamma)\to[m+1]$ be given by $\rho_m(i)(v)\defeq i.\alpha_m(g_v)^{-1}$,
and, for $Q\subseteq[m+1]$, let $\rho_m(Q)\defeq(\rho_m(i))_{i\in Q}$. Thus $\rho_m(i)(v_0)=i$, and
$\rho_m(m+1)$ is constant. For $0\le k\le m$, and for $\alpha_m\sim\textup{Unif}(\Hom(\FF,S_m))$ and
$I\sim\textup{Unif}([m+1])$ independent of $\alpha_m$, let $\mathcal{E}_m(k)\in\R$ and
$\hp_{m,k}\colon2^{V(\Gamma)}\to\R$ be given by
\[
    \mathcal{E}_m(k)\defeq\mathcal{H}\prn[\big]{\alpha_m{\restriction}_H,\rho_m([k])}
    \qquad\text{and}\qquad
    \hp_{m,k}(A)\defeq\mathcal{H}\prn[\big]{\rho_m(I){\restriction}_A\mid\alpha_m{\restriction}_H,\rho_m([k])}.
\]
Thus $\mathcal{E}_m(0)=\mathcal{H}(\alpha_m{\restriction}_H)$.

We now explain the idea of the proof in more detail. For $m\in\N$, let
$\alpha_m\sim\textup{Unif}(\Hom(\FF,S_m))$. As $\mathcal{H}(\alpha_1{\restriction}_H)=0$, it suffices to show that
$\mathcal{H}(\alpha_{m+1}{\restriction}_H)-\mathcal{H}(\alpha_m{\restriction}_H)\ge\pibar(H)\log(m+1)$, up to a
small error, for $1\le m<n$.
Let $m\ge1$. For $p,q\in[m+1]$, let $(p\;\,q)\in S_{m+1}$ be the transposition of $p$ and $q$ if $p\ne q$,
and $(p\;\,p)\defeq\mathrm{id}_{m+1}$. Recall that the map $S_m\times{[m+1]}\to S_{m+1}$ sending
$(\tau,p)\mapsto(p\;\,m{+}1)\tau$ is a bijection.\footnote{It is injective, as
$p=(m+1).((p\;\,m{+}1)\tau)^{-1}$, and $\abs{S_m\times[m+1]}=\abs{S_{m+1}}$.} We couple $\alpha_m$ and
$\alpha_{m+1}$ into the same probability space by introducing points $p_b\sim\textup{Unif}([m+1])$ for
every $b\in B$, such that $\alpha_m$ and the points $p_b$ are independent, and defining
$\alpha_{m+1}\in\Hom(\FF,S_{m+1})$ by $\alpha_{m+1}(b)\defeq(p_b\;\,m{+}1)\,\alpha_m(b)$; by the bijection,
indeed $\alpha_{m+1}\sim\textup{Unif}(\Hom(\FF,S_{m+1}))$. For $b\in B$, denote
$\rho_b\defeq\rho_m(p_b){\restriction}_{\src(E_b(\Gamma))}\colon\src(E_b(\Gamma))\to[m+1]$. The main idea is
that, if we knew both $\alpha_{m+1}{\restriction}_H$ and $\rho_{m+1}(m+1)\colon V(\Gamma)\to[m+1]$, that is,
how the point $m+1$ propagates through $\Gamma$, we could determine both $\alpha_m{\restriction}_H$ and
$\rho_b$ for every $b\in B$, by propagating the transpositions $(\rho_b(\src(e))\;\,m{+}1)$ assigned to the
edges $e\in E_b(\Gamma)$ for $b\in B$; we prove this in Lemma~\ref{lemma_insertion} below. Therefore,
\begin{align*}
    \mathcal{H}(\alpha_{m+1}{\restriction}_H)+\mathcal{H}\prn[\big]{\rho_{m+1}(m+1)\mid\alpha_{m+1}{\restriction}_H}
    &=\mathcal{H}\prn[\big]{\alpha_{m+1}{\restriction}_H,\rho_{m+1}(m+1)}
    \ge\mathcal{H}\prn[\big]{\alpha_m{\restriction}_H,(\rho_b)_{b\in B}}\\
    &=\mathcal{H}(\alpha_m{\restriction}_H)+\mathcal{H}\prn[\big]{(\rho_b)_{b\in B}\mid\alpha_m{\restriction}_H}.
\end{align*}
By the symmetry in Observation~\ref{obs_symmetry}\ref{item_symmetry} below and by the chain rule, for
$I\sim\textup{Unif}([m+1])$ independent of $\alpha_{m+1}$, we have
$\mathcal{H}(\rho_{m+1}(I)\mid\alpha_{m+1}{\restriction}_H)
=\log(m+1)+\mathcal{H}(\rho_{m+1}(m+1)\mid\alpha_{m+1}{\restriction}_H)$. Hence, by replacing the
deterministic point $m+1$ by $I$, we get
\begin{align*}
    \mathcal{H}(\alpha_{m+1}{\restriction}_H)-\mathcal{H}(\alpha_m{\restriction}_H)
    &\ge\mathcal{H}\prn[\big]{(\rho_b)_{b\in B}\mid\alpha_m{\restriction}_H}
    -\mathcal{H}\prn[\big]{\rho_{m+1}(I)\mid\alpha_{m+1}{\restriction}_H}+\log(m+1)\\
    &\approx\sum_{b\in B}\hp_{m,0}\prn[\big]{\src(E_b(\Gamma))}-\hp_{m,0}(V(\Gamma))+\log(m+1)\\
    &=\log(m+1)-\chi(\hp_{m,0})\ge\pibar(H)\log(m+1),
\end{align*}
where the approximation is inaccurate due to the dependence between the $\rho_b$ for different $b$ and the
passage from $m+1$ to $m$ points, and the last inequality holds by
Theorem~\ref{thm_Gamma_polymatroid_theorem}, as, by Proposition~\ref{prop_entropy_polymatroid}\ref{item_hp_Gamma}
below, $\hp_{m,0}$ is a $\Gamma$-polymatroid with $\hp_{m,0}(\{v\})=\log(m+1)$ for every $v\in V(\Gamma)$. To
control the errors of the approximation, we condition also on $\rho_m([k])$, and average over $k$; we explain
this after Lemma~\ref{lemma_insertion}.

\begin{observation}
    \label{obs_symmetry}
    Let $m\ge1$, let $\alpha_m\sim\textup{Unif}(\Hom(\FF,S_m))$, let $0\le k\le m$, and let $Q\subseteq[m+1]$
    with $\abs{Q\setminus\{m+1\}}=k$.
    \begin{enumerate}[label=\textup{(\alph*)}]
        \item \label{item_symmetry}
        We have $\mathcal{H}(\alpha_m{\restriction}_H,\rho_m(Q))=\mathcal{E}_m(k)$, and every
        $I\sim\textup{Unif}([m+1])$ independent of $\alpha_m$ satisfies
        $\mathcal{H}(\rho_m(I){\restriction}_A\mid\alpha_m{\restriction}_H,\rho_m(Q))=\hp_{m,k}(A)$ for every
        $A\subseteq V(\Gamma)$.
        \item \label{item_increment}
        If $k<m$ and $i\in[m]\setminus Q$, then
        $\mathcal{H}(\rho_m(i)\mid\alpha_m{\restriction}_H,\rho_m(Q))=\mathcal{E}_m(k+1)-\mathcal{E}_m(k)
        \in[0,\abs{V(\Gamma)}\log m]$.
    \end{enumerate}
\end{observation}

\begin{proof}
    \ref{item_symmetry} For $\sigma\in S_m$, the homomorphism $\alpha_m^\sigma$ given by
    $\alpha_m^\sigma(g)\defeq\sigma^{-1}\alpha_m(g)\sigma$ for $g\in\FF$ is uniformly random, and, for
    $i\in[m+1]$, the function $\rho_m(i.\sigma)$ defined by $\alpha_m^\sigma$ is $v\mapsto\rho_m(i)(v).\sigma$.
    Hence, as $(\alpha_m^\sigma,I.\sigma)$ has the distribution of $(\alpha_m,I)$, the entropy and the conditional
    entropy in \ref{item_symmetry} do not change when $Q$ is replaced by $\{i.\sigma:i\in Q\}$ or, as
    $\rho_m(m+1)$ is constant, by $Q\setminus\{m+1\}$. Thus, as $S_m$ is transitive on the $k$-subsets of
    $[m]$, we can replace $Q$ by $[k]$.

    \ref{item_increment} As $\rho_m(i)\in[m]^{V(\Gamma)}$, the entropy
    $\mathcal{H}(\rho_m(i)\mid\alpha_m{\restriction}_H,\rho_m(Q))$ is in $[0,\abs{V(\Gamma)}\log m]$, and, by the
    chain rule and by~\ref{item_symmetry}, it is
    $\mathcal{H}(\alpha_m{\restriction}_H,\rho_m(Q\cup\{i\}))-\mathcal{H}(\alpha_m{\restriction}_H,\rho_m(Q))
    =\mathcal{E}_m(k+1)-\mathcal{E}_m(k)$.
\end{proof}

\begin{proposition}
    \label{prop_entropy_polymatroid}
    Let $m\ge1$ and $0\le k\le m$.
    \begin{enumerate}[label=\textup{(\alph*)}]
        \item \label{item_hp_Gamma}
        The function $\hp_{m,k}$ is a $\Gamma$-polymatroid, and $\hp_{m,k}(\{v\})=\log(m+1)$ for every
        $v\in V(\Gamma)$.
        \item \label{item_hp_V}
        If $k<m$, then
        $\hp_{m,k}(V(\Gamma))=\log(m+1)+\frac{m-k}{m+1}\prn{\mathcal{E}_m(k+1)-\mathcal{E}_m(k)}$.
    \end{enumerate}
\end{proposition}

\begin{proof}
    Let $\alpha_m\sim\textup{Unif}(\Hom(\FF,S_m))$ and $I\sim\textup{Unif}([m+1])$ be independent, and
    denote the random variable $Y\defeq(\alpha_m{\restriction}_H,\rho_m([k]))$. As $\rho_m(I)(v_0)=I$, we have
    $\hp_{m,k}(\{v_0\})=\mathcal{H}\prn[\big]{\rho_m(I){\restriction}_{\{v_0\}}\mid\alpha_m{\restriction}_H,\rho_m([k])}
    =\mathcal{H}(I\mid Y)$, which is $\log(m+1)$, as $I$ is uniform and independent of $Y$.

    \ref{item_hp_Gamma} As in Section~\ref{section_f_invariant}, by \cite[Section~3]{Fujishige1978}, the joint
    entropy of random variables, and in particular the function
    $A\mapsto\mathcal{H}(\rho_m(I){\restriction}_A\mid Y=c)$, is a polymatroid (for every value $c$ of $Y$);
    hence so is their non-negative linear combination $\hp_{m,k}$. Let $b\in B$ and
    $E'\subseteq E_b(\Gamma)$. The point $I'\defeq I.\alpha_m(b)$ is uniform and independent of $\alpha_m$. For $e\in E'$, as $b\,g_{\tar(e)}^{-1}=g_{\src(e)}^{-1}h_e$, we have
    $\rho_m(I')(\tar(e))=I.\alpha_m(b\,g_{\tar(e)}^{-1})=\rho_m(I)(\src(e)).\alpha_m(h_e)$, and $\alpha_m(h_e)$
    is a function of $Y$. Hence
    $(\rho_m(I'){\restriction}_{\tar(E')},Y)\equiv(\rho_m(I){\restriction}_{\src(E')},Y)$, and
    $\hp_{m,k}(\tar(E'))=\mathcal{H}(\rho_m(I'){\restriction}_{\tar(E')}\mid Y)=\hp_{m,k}(\src(E'))$.
    Thus $\hp_{m,k}$ is a $\Gamma$-polymatroid, and, as $\Gamma$ is connected,
    $\hp_{m,k}(\{v\})=\hp_{m,k}(\{v_0\})$ for every ${v\in V(\Gamma)}$.

    \ref{item_hp_V} As $I$ is uniform and independent of $\alpha_m$, as $\rho_m(i)$ is a function of $Y$ for
    $i\in[k]\cup\{m+1\}$, and by Observation~\ref{obs_symmetry}\ref{item_increment} (for $Q=[k]$),
    \begin{align*}
        \hp_{m,k}(V(\Gamma))
        &=\mathcal{H}\prn[\big]{\rho_m(I)\mid Y}=\mathcal{H}(I\mid Y)+\mathcal{H}\prn[\big]{\rho_m(I)\mid I,Y}\\
        &=\log(m+1)+\frac{1}{m+1}\sum_{i=1}^{m+1}\mathcal{H}\prn[\big]{\rho_m(i)\mid Y}\\
        &=\log(m+1)+\frac{1}{m+1}\sum_{i=k+1}^{m}\mathcal{H}\prn[\big]{\rho_m(i)\mid Y}\\
        &=\log(m+1)+\frac{m-k}{m+1}\prn[\big]{\mathcal{E}_m(k+1)-\mathcal{E}_m(k)}.
        \qedhere
    \end{align*}
\end{proof}

\begin{lemma}
    \label{lemma_insertion}
    Let $m\ge1$ and $0\le k\le m$, and let $\alpha_m\sim\textup{Unif}(\Hom(\FF,S_m))$ and the points
    $p_b\in[m+1]$ for $b\in B$ be uniformly random and independent. Then
    \begin{equation}
        \label{eq_insertion}
        \mathcal{E}_{m+1}(k+1)\ge\mathcal{E}_m(k)
        +\mathcal{H}\prn[\big]{(\rho_b)_{b\in B}\mid\alpha_m{\restriction}_H,\rho_m([k])}.
    \end{equation}
\end{lemma}

\begin{proof}
    For $v\in V(\Gamma)$, denote $\del_v\defeq\alpha_{m+1}(g_v)\,\alpha_m(g_v)^{-1}\in S_{m+1}$; thus, for
    $i\in[m+1]$,
    \begin{equation}
        \label{eq_rho_translate}
        \rho_m(i)(v)=\rho_{m+1}(i)(v).\del_v;\qquad\text{in particular,}\qquad
        \rho_{m+1}(m+1)(v)=(m+1).\del_v^{-1}.
    \end{equation}
    For $b\in B$ and $e\in E_b(\Gamma)$, denote $i_e\defeq\rho_m(p_b)(\src(e))\in[m+1]$; thus
    $\rho_b\equiv(i_e)_{e\in E_b(\Gamma)}$. Let $b\in B$ and $e\in E_b(\Gamma)$. As
    $\sigma(p\;\,m{+}1)\sigma^{-1}=(p.\sigma^{-1}\;\,m{+}1)$ for $\sigma\in S_m$ and $p\in[m+1]$,
    \begin{equation}
        \label{eq_insertion_edge}
        \begin{split}
            \del_{\src(e)}^{-1}\,\alpha_{m+1}(h_e)\,\del_{\tar(e)}
            &=\alpha_m(g_{\src(e)})\,\alpha_{m+1}(g_{\src(e)})^{-1}\,\alpha_{m+1}(h_e)\,
            \alpha_{m+1}(g_{\tar(e)})\,\alpha_m(g_{\tar(e)})^{-1}\\
            &=\alpha_m(g_{\src(e)})\,\alpha_{m+1}\prn[\big]{g_{\src(e)}^{-1}h_e\,g_{\tar(e)}}\,
            \alpha_m(g_{\tar(e)})^{-1}\\
            &=\alpha_m(g_{\src(e)})\,\alpha_{m+1}(b)\,\alpha_m(g_{\tar(e)})^{-1}\\
            &=\alpha_m(g_{\src(e)})\,(p_b\;\,m{+}1)\,\alpha_m(b)\,\alpha_m(g_{\tar(e)})^{-1}\\
            &=(i_e\;\,m{+}1)\,\alpha_m\prn[\big]{g_{\src(e)}\,b\,g_{\tar(e)}^{-1}}
            =(i_e\;\,m{+}1)\,\alpha_m(h_e).
        \end{split}
    \end{equation}
    Denote $z\defeq\rho_{m+1}(m+1)\colon V(\Gamma)\to[m+1]$. We claim that every $\del_v$ (for
    $v\in V(\Gamma)$) is a function of $z$. Indeed, let $e\in E(T)$. By the identity
    \eqref{eq_insertion_edge} with $h_e=1$, and as $(i_e\;\,m{+}1)^2=\mathrm{id}_{m+1}$, we have
    $\del_{\tar(e)}=\del_{\src(e)}(i_e\;\,m{+}1)$ and $\del_{\src(e)}=\del_{\tar(e)}(i_e\;\,m{+}1)$. Hence
    \[
        z(\tar(e))=(m+1).\del_{\tar(e)}^{-1}=(m+1).(i_e\;\,m{+}1)\,\del_{\src(e)}^{-1}=i_e.\del_{\src(e)}^{-1},
    \]
    and similarly $z(\src(e))=i_e.\del_{\tar(e)}^{-1}$. Thus
    $\del_{\tar(e)}=\del_{\src(e)}\prn[\big]{z(\tar(e)).\del_{\src(e)}\;\,m{+}1}$ and
    $\del_{\src(e)}=\del_{\tar(e)}\prn[\big]{z(\src(e)).\del_{\tar(e)}\;\,m{+}1}$. As
    $\del_{v_0}=\mathrm{id}_{m+1}$, by induction along the paths in $T$ from $v_0$, every $\del_v$ is a function
    of $z$. Hence, by the identity \eqref{eq_rho_translate}, $\rho_m([k])$ is a function of
    $\rho_{m+1}([k]\cup\{m+1\})$, and, by the identity \eqref{eq_insertion_edge} and the bijection
    $(\tau,p)\mapsto(p\;\,m{+}1)\tau$, the pair $(\alpha_m(h_e),i_e)$ is a function of
    $(\alpha_{m+1}(h_e),z)$ for every $e\in E(\Gamma)$. As the elements $h_e$ generate $H$, the tuple
    $(\alpha_m{\restriction}_H,\rho_m([k]),(\rho_b)_{b\in B})$ is a function of
    $(\alpha_{m+1}{\restriction}_H,\rho_{m+1}([k]\cup\{m+1\}))$. Hence,
    \begin{align*}
        \mathcal{E}_{m+1}(k+1)&=\mathcal{H}\prn[\big]{\alpha_{m+1}{\restriction}_H,\rho_{m+1}([k]\cup\{m+1\})}
        \ge\mathcal{H}\prn[\big]{\alpha_m{\restriction}_H,\rho_m([k]),(\rho_b)_{b\in B}}\\
        &=\mathcal{E}_m(k)+\mathcal{H}\prn[\big]{(\rho_b)_{b\in B}\mid\alpha_m{\restriction}_H,\rho_m([k])}.
        \qedhere
    \end{align*}
\end{proof}

We now explain how to control the errors of the approximation in the idea before
Observation~\ref{obs_symmetry}. We condition also on $\rho_m([k])$, and average over
$1\le k\le\ceil{\sqrt{n}}$. With this conditioning, we replace the approximation by inequalities:
the right-hand side of the inequality \eqref{eq_insertion} involves only $m$ points; by
Proposition~\ref{prop_insertion} below,
$\mathcal{H}((\rho_b)_{b\in B}\mid\alpha_m{\restriction}_H,\rho_m([k]))\ge\sum_{b\in B}\hp_{m,k+\abs{B}-1}(E_b(\Gamma))$;
and we compute $\hp_{m,k+\abs{B}-1}(V(\Gamma))$ exactly in
Proposition~\ref{prop_entropy_polymatroid}\ref{item_hp_V}. The resulting inequality,
Corollary~\ref{cor_entropy_recursion} below, is a lower bound on $\mathcal{E}_{m+1}(k+1)-\mathcal{E}_m(k)$, not on
$\mathcal{E}_{m+1}(k)-\mathcal{E}_m(k)$; we handle the shift from $k$ to $k+1$ by averaging over $k$, as we explain before
the end of the proof.

\begin{proposition}
    \label{prop_insertion}
    Let $m\ge1$ and $0\le k\le m-\abs{B}$, and let $\alpha_m\sim\textup{Unif}(\Hom(\FF,S_m))$ and the points
    $p_b\in[m+1]$ for $b\in B$ be uniformly random and independent. Then
    $\mathcal{H}\prn[\big]{(\rho_b)_{b\in B}\mid\alpha_m{\restriction}_H,\rho_m([k])}
    \ge\sum_{b\in B}\hp_{m,k+\abs{B}-1}(E_b(\Gamma))$.
\end{proposition}

\begin{proof}
    Fix a total order $<$ on $B$. By the chain rule, since $\rho_{b'}$ is a function of $\rho_m(p_{b'})$,
    \begin{align*}
        \mathcal{H}\prn[\big]{(\rho_b)_{b\in B}\mid\alpha_m{\restriction}_H,\rho_m([k])}
        &=\sum_{b\in B}\mathcal{H}\prn[\big]{\rho_b\mid\alpha_m{\restriction}_H,\rho_m([k]),(\rho_{b'})_{b'<b}}\\
        &\ge\sum_{b\in B}\mathcal{H}\prn[\big]{\rho_b\mid\alpha_m{\restriction}_H,\rho_m([k]),
        (\rho_m(p_{b'}))_{b'<b}}.
    \end{align*}
    Let $b\in B$. For a tuple $q=(q_{b'})_{b'<b}$ of points $q_{b'}\in[m+1]$, let
    $Q_q\defeq[k]\cup\{q_{b'}:b'<b\}$; thus $\abs{Q_q\setminus\{m+1\}}\le k+\abs{B}-1$. As
    $p_{b'}=\rho_m(p_{b'})(v_0)$ for $b'<b$, and as these points are independent of $(\alpha_m,p_b)$, by the
    definition of conditional entropy,
    \begin{align*}
        \mathcal{H}\prn[\big]{\rho_b\mid\alpha_m{\restriction}_H,\rho_m([k]),(\rho_m(p_{b'}))_{b'<b}}
        &=\sum_q\PR\prn[\big]{(p_{b'})_{b'<b}=q}\,\mathcal{H}\prn[\big]{\rho_b\mid\alpha_m{\restriction}_H,\rho_m(Q_q)}\\
        \text{(by Observation~\ref{obs_symmetry}\ref{item_symmetry} for $I=p_b$)}\quad
        &=\sum_q\PR\prn[\big]{(p_{b'})_{b'<b}=q}\,\hp_{m,\abs{Q_q\setminus\{m+1\}}}(E_b(\Gamma))\\
        \text{(as conditioning on more reduces entropy)}\quad
        &\ge\hp_{m,k+\abs{B}-1}(E_b(\Gamma)).
        \qedhere
    \end{align*}
\end{proof}

\begin{corollary}
    \label{cor_entropy_recursion}
    Let $m\ge1$, let $0\le k\le m-\abs{B}$, and let $j\defeq k+\abs{B}-1$. Then
    ${\mathcal{E}_{m+1}(k+1)-\mathcal{E}_m(k)}\ge\pibar(H)\log(m+1)
    +\frac{m-j}{m+1}\prn{\mathcal{E}_m(j+1)-\mathcal{E}_m(j)}$.
\end{corollary}

\begin{proof}
    Let $\alpha_m\sim\textup{Unif}(\Hom(\FF,S_m))$ and the points $p_b\in[m+1]$ for $b\in B$ be uniformly
    random and independent. By the inequality \eqref{eq_insertion},
    \begin{align*}
        \mathcal{E}_{m+1}(k+1)-\mathcal{E}_m(k)
        &\ge\mathcal{H}\prn[\big]{(\rho_b)_{b\in B}\mid\alpha_m{\restriction}_H,\rho_m([k])}\\
        \text{(by Proposition~\ref{prop_insertion})}\quad
        &\ge\sum_{b\in B}\hp_{m,j}(E_b(\Gamma))\\
        \text{(by the definition of $\chi$)}\quad
        &=\hp_{m,j}(V(\Gamma))-\chi(\hp_{m,j})\\
        \text{(by Proposition~\ref{prop_entropy_polymatroid}\ref{item_hp_Gamma} and
        Theorem~\ref{thm_Gamma_polymatroid_theorem})}\quad
        &\ge\hp_{m,j}(V(\Gamma))-\prn[\big]{1-\pibar(H)}\log(m+1)\\
        \text{(by Proposition~\ref{prop_entropy_polymatroid}\ref{item_hp_V}, as $j<m$)}\quad
        &=\pibar(H)\log(m+1)\\
        &\qquad+\frac{m-j}{m+1}\prn[\big]{\mathcal{E}_m(j+1)-\mathcal{E}_m(j)}.
        \qedhere
    \end{align*}
\end{proof}

We explain why the computation below works. Let $m\ge1$ and $1\le r\le m-\abs{B}+1$. For $0\le k<r$ and
$j\defeq k+\abs{B}-1$, by Corollary~\ref{cor_entropy_recursion},
\[
    \mathcal{E}_{m+1}(k+1)-\mathcal{E}_m(k+1)\ge\pibar(H)\log(m+1)
    +\frac{m-j}{m+1}\prn[\big]{\mathcal{E}_m(j+1)-\mathcal{E}_m(j)}-\prn[\big]{\mathcal{E}_m(k+1)-\mathcal{E}_m(k)}.
\]
By Observation~\ref{obs_symmetry}\ref{item_increment},
$0\le\mathcal{E}_m(k+1)-\mathcal{E}_m(k)\le\abs{V(\Gamma)}\log m$ for every $0\le k<m$, and $\abs{V(\Gamma)}\log m$
may exceed $\pibar(H)\log(m+1)$. However, most of these increments cancel in the sum over $0\le k<r$:
\[
    \sum_{k=0}^{r-1}\prn[\big]{\mathcal{E}_m(j+1)-\mathcal{E}_m(j)-\mathcal{E}_m(k+1)+\mathcal{E}_m(k)}
    =\mathcal{E}_m(r+\abs{B}-1)-\mathcal{E}_m(r)-\mathcal{E}_m(\abs{B}-1)+\mathcal{E}_m(0),
\]
which is at least $-(\abs{B}-1)\abs{V(\Gamma)}\log m$. Hence, if ${(m-j)}/{(m+1)}$ were $1$, then we would have
${\frac{1}{r}\sum_{k=1}^r(\mathcal{E}_{m+1}(k)-\mathcal{E}_m(k))}\ge
\pibar(H)\log(m+1)-\frac{\abs{B}-1}{r}\abs{V(\Gamma)}\log m$. The factor
${(m-j)}/{(m+1)}$, the insertions of the first points, and the passage from the average over $k$ back to
$\mathcal{E}_n(0)$ cost more; for $r=\ceil{\sqrt{n}}$, the total loss is $O(\sqrt{n}\,(\log n)^2)$ as
$n\to\infty$, as we now compute.

\begin{proof}
    [End of the proof of Theorem~\ref{thm_entropy_restriction}]
    Let $r\defeq\ceil{\sqrt{n}}$ and $m_0\defeq r+\abs{B}-1$. Assume first that $n>m_0$, and let
    $m_0\le m<n$. By Observation~\ref{obs_symmetry}\ref{item_increment},
    $0\le\mathcal{E}_m(k+1)-\mathcal{E}_m(k)\le\abs{V(\Gamma)}\log n$ for every $0\le k<m$. Let $0\le k<r$ and
    $j\defeq k+\abs{B}-1$. Then $k+\abs{B}\le m_0\le m$; hence, by Corollary~\ref{cor_entropy_recursion},
    \begin{align}
        \mathcal{E}_{m+1}(k+1)-\mathcal{E}_m(k)-\pibar(H)\log(m+1)
        &\ge\frac{m-j}{m+1}\prn[\big]{\mathcal{E}_m(j+1)-\mathcal{E}_m(j)}\notag\\
        \text{(as $m-j\ge m+1-m_0$)}\quad
        &\ge\prn*{1-\frac{m_0}{m+1}}\prn[\big]{\mathcal{E}_m(j+1)-\mathcal{E}_m(j)}\notag\\
        \text{(as $j<m$)}\quad
        &\ge\mathcal{E}_m(j+1)-\mathcal{E}_m(j)-\frac{m_0}{m+1}\abs{V(\Gamma)}\log n.
        \label{eq_recursion_k}
    \end{align}
    By the inequality \eqref{eq_recursion_k} for $0\le k<r$,
    \begin{align}
        \sum_{k=0}^{r-1}\prn[\big]{\mathcal{E}_{m+1}(k+1)-\mathcal{E}_m(k)}
        &\ge r\,\pibar(H)\log(m+1)+\sum_{k=0}^{r-1}\prn[\big]{\mathcal{E}_m(k+\abs{B})-\mathcal{E}_m(k+\abs{B}-1)}\notag\\
        &\qquad-\frac{r\,m_0}{m+1}\abs{V(\Gamma)}\log n\notag\\
        &=r\,\pibar(H)\log(m+1)+\mathcal{E}_m(m_0)-\mathcal{E}_m(\abs{B}-1)
        -\frac{r\,m_0}{m+1}\abs{V(\Gamma)}\log n\notag\\
        \text{(by Observation~\ref{obs_symmetry}\ref{item_increment})}\quad
        &\ge r\,\pibar(H)\log(m+1)+\mathcal{E}_m(r)-\mathcal{E}_m(0)\notag\\
        &\qquad-\prn*{\abs{B}-1+\frac{r\,m_0}{m+1}}\abs{V(\Gamma)}\log n.
        \label{eq_sum_k}
    \end{align}
    As $\mathcal{E}_{m_0}(k)\ge0$ for $1\le k\le r$,
    \begin{align}
        \sum_{k=1}^r\mathcal{E}_n(k)
        &\ge\sum_{m=m_0}^{n-1}\sum_{k=1}^r\prn[\big]{\mathcal{E}_{m+1}(k)-\mathcal{E}_m(k)}\notag\\
        &=\sum_{m=m_0}^{n-1}\prn*{\sum_{k=0}^{r-1}\prn[\big]{\mathcal{E}_{m+1}(k+1)-\mathcal{E}_m(k)}
        -\mathcal{E}_m(r)+\mathcal{E}_m(0)}\notag\\
        \text{(by the inequality \eqref{eq_sum_k})}\quad
        &\ge\sum_{m=m_0}^{n-1}\prn*{r\,\pibar(H)\log(m+1)-\prn*{\abs{B}-1+\frac{r\,m_0}{m+1}}\abs{V(\Gamma)}\log n}
        \notag\\
        \text{(as $\textstyle\sum_{m=m_0}^{n-1}\frac{1}{m+1}\le\log n$)}\quad
        &\ge r\,\pibar(H)\log\frac{n!}{m_0!}-\prn[\big]{n(\abs{B}-1)+r\,m_0\log n}\abs{V(\Gamma)}\log n.
        \label{eq_sum_En}
    \end{align}
    By Observation~\ref{obs_symmetry}\ref{item_increment},
    $\mathcal{E}_n(0)\ge\mathcal{E}_n(k)-r\abs{V(\Gamma)}\log n$ for $1\le k\le r$. Hence, by the inequality
    \eqref{eq_sum_En}, and as ${\log(m_0!)\le m_0\log n}$,
    \begin{align}
        \pibar(H)\log(n!)-\mathcal{E}_n(0)
        &\le\pibar(H)\log(n!)-\frac{1}{r}\sum_{k=1}^r\mathcal{E}_n(k)+r\abs{V(\Gamma)}\log n\notag\\
        &\le\pibar(H)\,m_0\log n+\prn*{\frac{n}{r}(\abs{B}-1)+r+m_0\log n}\abs{V(\Gamma)}\log n.
        \label{eq_entropy_deficit}
    \end{align}
    If $n\le m_0$, then the inequality \eqref{eq_entropy_deficit} holds as well, as $\mathcal{E}_n(0)\ge0$
    and $\log(n!)\le n\log n\le m_0\log n$. Finally, as $r=\ceil{\sqrt{n}}$, we have
    $m_0\le(\abs{B}+1)\sqrt{n}$, and, as $n/r\le\sqrt{n}$ and $r\le2\sqrt{n}$, also
    $\frac{n}{r}(\abs{B}-1)+r\le(\abs{B}+1)\sqrt{n}$. Hence, by the inequality \eqref{eq_entropy_deficit},
    and as $\log(n+1)\ge\log3>1$,
    \begin{align*}
        \pibar(H)\log(n!)-\mathcal{E}_n(0)
        &\le(\abs{B}+1)\sqrt{n}\prn[\big]{\pibar(H)\log n+(1+\log n)\abs{V(\Gamma)}\log n}\\
        &\le C_H\sqrt{n}\,(\log(n+1))^2.
        \qedhere
    \end{align*}
\end{proof}

\appendix

\section{Random words generate \texorpdfstring{$A_n$}{Aₙ}}
\label{appendix_random_words_gen_A_n}

The content of this appendix was observed by Doron Puder. 

\begin{theorem}
    Let $H\le \FF$ be a \noncyc subgroup, and 
    $\alphaSimUHomFSn$ a random homomorphism. Then
    $\Pr(\alpha(H)\supseteq A_n)\to_{n\to\infty} 1$.
\end{theorem}

\begin{proof}
Let $u, v\in H$ be non-commuting words.
Let $\rho'\colon S_n\to \textup{GL}_{(n)_6}(\Z)$ be the permutation representation given by the action of $S_n$ on tuples $(x_1,\ldots, x_6)\in [n]^6$ with distinct numbers.
Let $\rho=\rho'\restriction_{(1,\ldots,1)^{\bot}}$ be the sub-representation of vectors with sum $0$.

By \cite[Theorem 3.14]{chen2024new}, 
the random matrix
$M_n\defeq \rho(\alpha(u)) + \rho(\alpha(u^{-1})) + \rho(\alpha(v)) + \rho(\alpha(v^{-1}))$
strongly converges to the operator
$M_{\infty}\defeq 
 u + u^{-1} + v + v^{-1}\in \Z[\FF]$, and in particular,
the spectral radius of $M_n$ is, with probability $1-o(1)$ as $n\to\infty$, 
at most $2\sqrt{3}+o(1)<4$, where $2\sqrt{3}$ is the spectral radius of $M_{\infty}$
(by \cite[Theorem 3]{Kesten1959SymmetricRandomWalks}).
It follows that the Schreier graph of the action of
$S_n$ on $[n]_6$ with edges given by
$\{\Vec{x},\sigma(\Vec{x})\}$ for $\Vec{x}\in [n]^6$ 
with distinct numbers and 
$\sigma\in \{\alpha(u),\alpha(v)\}$ 
is an expander graph (as $n\to\infty$) 
with probability $1-o(1)$, and in particular connected. 
Therefore the subgroup 
$\alpha(H)\le S_n$ acts 6-transitively, 
thus by \cite[Section 7.4, page 229]{DixonMortimer1996} it contains $A_n$.
\end{proof}

If one wishes to avoid the use of the classification of finite simple groups,
which is needed for \cite[Section 7.4, page 229]{DixonMortimer1996},
replace $[n]^6$ by $[n]^{\ceil{3\log_2(n)}}$; now strong convergence 
is given by \cite[Theorem 1.10]{cassidy2024random} and containment of $A_n$ 
follows from \cite[Theorem 5.7.2]{Hall1959TheoryOfGroups}.

\section{The dependence theorem (joint with Noam Ta Shma)}
\label{appendix_ta_shma}

Louder and Wilton proved the dependence theorem \cite[Theorem 1.16]{louder2022negative}
(Theorem~\ref{thm_LW_dependence} below), which strengthens Theorem~\ref{thm_Wilton_Louder_Helfer_Wise}.
We prove an analog of the dependence theorem for finitely generated subgroups of $\FF$:
Theorem~\ref{thm_gen_dependence_theorem}, whose bound involves both the primitivity rank and the
compressed rank. This appendix revises \cite[Appendix~B]{shomroniPHNC}, where the bound
$s\pi_d(H)\ge1+(\pi(H)-2)/d$ was proved for every $d\in\N$ and every finitely generated $H\le\FF$
with $\pi(H)\ge2$.

For a connected core graph $\Gamma$ and $v_0\in V(\Gamma)$, we denote by $\pi(\Gamma)$ and
$\pibar(\Gamma)$ the primitivity rank \eqref{eq_primitivity_rank} and the compressed rank
\eqref{eq_compressed_rank} of $\pi_1(\Gamma,v_0)\le\FF$.
Recall the notions of a free and of an algebraic morphism of core graphs
from Definition~\ref{def_free_algebraic_morphism}.
For a morphism $\eta\colon\Gamma\to\Xi$ of core graphs, let $\Xi_0$ be the connected component of $\Xi$
that contains $\eta(\Gamma)$. Then $\eta$ is free if and only if $\eta_*\pi_1(\Gamma,u)$ is a free factor
of $\pi_1(\Xi_0,\eta(u))$ for every $u\in V(\Gamma)$. Hence, as $\pi_1(\Xi_0)$ has rank
$1-\chi(\Xi_0)\le1-\chi(\Xi)$, because every connected component of a core graph has non-positive Euler
characteristic,
\begin{equation}
    \label{eqn_pi_of_immersion}
    \pi(\Gamma)=\min\braces*{1-\chi(\Xi)\,\middle|\,
    \begin{array}{l}
        \Xi\textup{ is a core graph, and }\Gamma\to\Xi\textup{ is a}\\
        \textup{morphism of $B$-graphs that is not free}
    \end{array}},
\end{equation}
where the minimum of the empty set is $\infty$; the minimum is attained by $\Xi=\Gamma_B(J)$, for a
subgroup $J$ attaining the minimum \eqref{eq_primitivity_rank}.

Recall from Definition~\ref{def_pullback} that the pullback $\Gamma\times_{\Omega_B}\Delta$ of two
$B$-graphs is the core of their fiber product, and
from Definition~\ref{def_stable_primitivity_rank} that $s\pi_d(H)$ is the minimum of
$-\chi(\Delta)/d$ over the connected core graphs $\Delta$ such that $\Gamma_B(H)\times_{\Omega_B}\Delta$
contains a $d$-covering of $\Gamma_B(H)$ whose projection to $\Delta$ is algebraic and not an
isomorphism.

\begin{theorem}[The dependence theorem, generalized]
    \label{thm_gen_dependence_theorem}
    For every finitely generated subgroup $1\ne H\le \FF$ and every $d\in\N$,
    \begin{equation}
        \label{generalized_dependence_thm_inequality}
        s\pi_d(H)\ge\pibar(H)-1+\frac{\pi(H)-\pibar(H)}{d}.
    \end{equation}

    More explicitly, let $\Gamma$ and $\Delta$ be core
    graphs, with $\Gamma$ connected, let $P\subseteq \Gamma\times_{\Omega_B}\Delta$ be a subgraph, and
    assume that
    the projection $p_{\Gamma}\colon P\to \Gamma$
    is a $d$-covering
    and the projection
    $p_{\Delta}\colon P\to \Delta$
    is algebraic and is not an isomorphism (see the diagram \eqref{eqn_dependence_thm_setting}).
    Then
    \begin{equation}
        \label{eqn_gen_dependence_graphs}
        -\chi(\Delta)\ge d\cdot\prn[\big]{\pibar(\Gamma)-1}+\pi(\Gamma)-\pibar(\Gamma).
    \end{equation}
\end{theorem}

This strengthens the conclusion of
Theorem~\ref{thm_stable_compressed_rank}: the inequality
$-\chi(\Delta)\ge d\cdot\prn[\big]{\pibar(\Gamma)-1}$ is never an equality when
$\pi(\Gamma)>\pibar(\Gamma)$, that is, when $\pi_1(\Gamma,v_0)\le\FF$ is strictly compressed for
every $v_0\in V(\Gamma)$.\footnote{Some
applications of the dependence theorem use its bound itself, and not only that $-\chi(\Delta)>d$. For example, Louder and Wilton deduced from it
\cite[Proposition 6.19]{louder2022negative} that if a word $1\ne w\in\FF$, which is not a proper
power, is contained in two subgroups $H_1,H_2\le\FF$ of rank $2$ and is primitive in neither, then
$\rk\inner{H_1,H_2}=2$.}
Louder and Wilton derived their applications from the dependence theorem, the main technical
theorem in their paper, stated as \cite[Theorems 1.16 and 2.21]{louder2022negative}. They stated
\cite[Theorem 1.16]{louder2022negative} in the
language of graphs of groups, and Hanany and Puder, in \cite[Remark 7.10]{HP22},\footnote{Hanany and
Puder cited it as Theorem 1.11, its number in the first arXiv version of \cite{louder2022negative}.}
translated the theorem into the language of core graphs, which we use.

\begin{theorem}[{Louder--Wilton \cite[Theorem 1.16]{louder2022negative}}]
    \label{thm_LW_dependence}
    For every $d\in\N$ and every $1\ne w\in\FF$ with $\pi(w)\ge2$, that is, every non-power $w\ne1$,
    \begin{equation}
        \label{eq_LW_dependence}
        s\pi_d(\inner{w})\ge1+\frac{\pi(w)-2}{d}.
    \end{equation}
\end{theorem}

The proof of Louder and Wilton, however, is written in a completely different language,
using homological algebra and ideas reminiscent of Morse theory. We found that the essence of their proof can be extracted into a
definition of a $\Gamma$-polymatroid $\hp$; then Theorem~\ref{thm_Gamma_polymatroid_theorem} implies
Theorem~\ref{thm_gen_dependence_theorem}. The
$\Gamma$-polymatroid $\hp$ we obtain is not necessarily tight, so to prove
Theorem~\ref{thm_LW_dependence}, one needs also \cite[Lemma 4.8]{louder2022negative}, the
\enquote{up-down lemma}. Moreover, unlike us, Louder and Wilton assumed that $w$ is a non-power.
For such $w$, the case $H=\inner{w}$ of Theorem~\ref{thm_gen_dependence_theorem} is weaker than
Theorem~\ref{thm_LW_dependence}: as $\pibar(\inner{w})=1$, the inequality
\eqref{generalized_dependence_thm_inequality} is $s\pi_d(\inner{w})\ge(\pi(w)-1)/d$, and
$(\pi(w)-1)/d<1+(\pi(w)-2)/d$ if $d\ge2$ and $\pi(w)<\infty$. The case $\pibar(H)=2$ of
\eqref{generalized_dependence_thm_inequality}, in contrast, is $s\pi_d(H)\ge1+(\pi(H)-2)/d$, which
is \eqref{eq_LW_dependence} with $H$ in place of $\inner{w}$.

In the rest of this appendix, a \textbf{graph} is a directed graph, possibly with loops and multiple
edges, and a \textbf{morphism} of graphs is a map of directed graphs.
We denote by $C(\Gamma)\defeq V(\Gamma)\uplus E(\Gamma)$ the set of \textbf{cells} of a graph
$\Gamma$. In this appendix, we use at most one morphism from any graph to another, so we often
denote it by an arrow between them, such as $P\to\Gamma$ for $p_{\Gamma}$.

\begin{definition}
    \label{def_core_graph_pushout}
    Let $P$, $\Gamma_1$ and $\Gamma_2$ be finite $B$-graphs, and let $p_{i}\colon P\to \Gamma_i$, for
    $i=1,2$, be morphisms of $B$-graphs.
    The \textbf{pushout} $\Gamma_1\sqcup_P \Gamma_2$ of $p_1,p_2$ \emph{in the category of
    graphs} is obtained from the disjoint union $\Gamma_1\sqcup\Gamma_2$ by gluing $p_1(r)$
    to $p_2(r)$ for every cell $r$ of $P$; that is,
    \begin{equation}
        \label{eqn_pushout_as_quotient}
        C\prn*{\Gamma_1\sqcup_P \Gamma_2}
        = \prn*{C(\Gamma_1)\uplus C(\Gamma_2)}/\!\sim,
        \quad
        \sim\textup{ generated by } p_{1}(r)\sim p_{2}(r)\textup{ for } r\in C(P),
    \end{equation}
    and the morphisms $\Gamma_i\to\Gamma_1\sqcup_P \Gamma_2$ are the restrictions of the
    quotient map. As $p_1$ and $p_2$ preserve the labels, the quotient is a graph with $B$-labels.

    The \textbf{pushout over $\Omega_B$}
     is the pushout $\Gamma_1\sqcup^{B}_P \Gamma_2$
     of $p_1,p_2$ \emph{in the category of
    $B$-graphs}. It is obtained from $\Gamma_1\sqcup_P \Gamma_2$
    by folding: repeatedly identifying two distinct edges
    that have the same label and share their source or their target, until the
    graph is a $B$-graph.
\end{definition}

Each of the two pushouts has the universal property of a pushout in its own category. In the
category of $B$-graphs, this property is the following: for every $B$-graph $\Pi$, and every
two morphisms $\Gamma_1\to\Pi$ and $\Gamma_2\to\Pi$ of $B$-graphs whose
compositions with $p_1$ and with $p_2$ are equal, there is a unique morphism
$\Gamma_1\sqcup^{B}_P\Gamma_2\to\Pi$ (the dashed arrow) such that the diagram
\eqref{eqn_pushout_universal_property} commutes. The diagram \eqref{eqn_dependence_thm_setting}
illustrates the setting of Theorem~\ref{thm_gen_dependence_theorem}.
\noindent
\begin{minipage}{0.36\linewidth}
\begin{equation}
    \label{eqn_dependence_thm_setting}
    \begin{tikzcd}
	P & \Gamma \\
	\Delta & \Omega_B
	\arrow["{p_\Gamma}", from=1-1, to=1-2]
	\arrow["{p_\Delta}"', from=1-1, to=2-1]
	\arrow[from=1-2, to=2-2]
	\arrow[from=2-1, to=2-2]
    \end{tikzcd}
\end{equation}
\end{minipage}\hfill
\begin{minipage}{0.6\linewidth}
\begin{equation}
    \label{eqn_pushout_universal_property}
    \begin{tikzcd}
	P && {\Gamma_2} & \\
	{\Gamma_1} && {\Gamma_1\underset{P}{\sqcup^{B}} \Gamma_2} \\
	&&& \Pi
	\arrow["{p_2}", from=1-1, to=1-3]
	\arrow["{p_1}"', from=1-1, to=2-1]
	\arrow[from=1-3, to=2-3]
	\arrow[from=1-3, to=3-4]
	\arrow[from=2-1, to=2-3]
	\arrow[from=2-1, to=3-4]
	\arrow["\lrcorner"{anchor=center, pos=0.125, rotate=180}, draw=none, from=2-3, to=1-1]
	\arrow[dashed, from=2-3, to=3-4]
    \end{tikzcd}
\end{equation}
\end{minipage}

Every fold removes one edge and at most one vertex, so
\begin{equation}
    \label{eqn_folding_increases_ec}
    \chi\prn*{\Gamma_1\sqcup_P \Gamma_2}\le\chi\prn*{\Gamma_1\sqcup^{B}_P \Gamma_2}.
\end{equation}

For $i=1,2$, the morphism
$\Gamma_i\to\Gamma_1\sqcup^{B}_P\Gamma_2$ is an immersion, as it is a morphism of $B$-graphs.
Hence, if $\Gamma_1$ and $\Gamma_2$ are core graphs, then so is
$\Gamma_1\sqcup^{B}_P\Gamma_2$, as it is the union of the images of $\Gamma_1$ and
$\Gamma_2$.
Following \cite[Section 4.1]{HP22}, the \textbf{pullback} $\Gamma_1\times_\Lambda\Gamma_2$ of two
morphisms $\Gamma_1\to\Lambda$ and $\Gamma_2\to\Lambda$ of core graphs is the core of the graph whose
vertices and edges are the pairs of vertices and the pairs of edges of $\Gamma_1$ and $\Gamma_2$ that
have the same image in $\Lambda$, as in Definition~\ref{def_pullback} for $\Lambda=\Omega_B$. Every two
morphisms of $B$-graphs from a core graph to $\Gamma_1$ and to $\Gamma_2$ whose compositions to
$\Lambda$ are equal factor through the pullback.
By \cite[Theorem 4.9]{HP22},
every morphism $\eta$ of core graphs has a decomposition
$\eta=\eta_2\circ\eta_1$, unique up to isomorphism, with $\eta_1$ algebraic and
$\eta_2$ free: the \textbf{algebraic--free decomposition} of $\eta$. By \cite[Lemma~4.5]{HP22}, the
pullback of a free morphism is free; the dual property, Proposition~\ref{prop_pushout_preserves_alg},
is that the pushout of an algebraic morphism is algebraic. It is a technical step, which we use only
in Lemma~\ref{lemma_pushout_pi_bound}. For connected $P$, $\Gamma_1$ and $\Gamma_2$, the fundamental
group of $\Gamma_1\sqcup^{B}_P\Gamma_2$ is generated by the images of the fundamental groups of
$\Gamma_1$ and $\Gamma_2$, so Proposition~\ref{prop_pushout_preserves_alg} is then
\cite[Proposition 3.12]{miasnikov2007algebraic}, which generalizes
\cite[Theorem 11.6(3)]{kapovich2002stallings}.

\begin{proposition}
\label{prop_pushout_preserves_alg}
    Let $P$, $\Gamma_1$ and $\Gamma_2$ be core graphs, and let $p_1\colon P\to\Gamma_1$ and
    $p_2\colon P\to\Gamma_2$ be morphisms of $B$-graphs. If $p_2$ is algebraic, then the morphism
    $\Gamma_1\to\Gamma_1\sqcup^{B}_P\Gamma_2$ is algebraic.
\end{proposition}

\begin{proof}
    Denote $\Lambda\defeq\Gamma_1\sqcup^{B}_P\Gamma_2$, let $\Gamma_1\to\Gamma_1'\to\Lambda$ be the
    algebraic--free decomposition of $\Gamma_1\to\Lambda$, and let $p_1'$ and $p_2'$ be the projections
    to $\Gamma_1'$ and to $\Gamma_2$ from the pullback $\Gamma_1'\times_{\Lambda}\Gamma_2$:
    \begin{equation}
        \label{eqn_pushout_alg_proof}
    \begin{tikzcd}
	P & {\Gamma_1'\times_{\Lambda}\Gamma_2} & {\Gamma_2} & \\
	{\Gamma_1} & {\Gamma_1'} & \Lambda & \Omega_B
	\arrow[from=1-1, to=1-2]
	\arrow["{p_1}", from=1-1, to=2-1]
	\arrow["{p_2'}", "{\textrm{free}}"', from=1-2, to=1-3]
	\arrow["{p_1'}", from=1-2, to=2-2]
	\arrow[curve={height=18pt}, dashed, from=1-3, to=1-2]
	\arrow[from=1-3, to=2-3]
	\arrow["{\textrm{alg}}", from=2-1, to=2-2]
	\arrow["{\textrm{free}}", from=2-2, to=2-3]
	\arrow[curve={height=-12pt}, dashed, from=2-3, to=2-2]
	\arrow[from=2-3, to=2-4]
    \end{tikzcd}
    \end{equation}
    By \cite[Lemma~4.5]{HP22}, $p_2'$ is free, as $\Gamma_1'\to\Lambda$ is free. As $P$ is a core
    graph, by the universal property of the pullback, there is a morphism
    $P\to\Gamma_1'\times_{\Lambda}\Gamma_2$ whose compositions with $p_1'$ and $p_2'$ are
    $P\to\Gamma_1\to\Gamma_1'$ and $p_2$. As $p_2$ is algebraic and factors through $p_2'$, the
    projection $p_2'$ is an isomorphism; its inverse is the upper dashed arrow in
    \eqref{eqn_pushout_alg_proof}. Hence, by the universal property of the pushout $\Lambda$ over
    $\Omega_B$ for $\Pi=\Gamma_1'$, there is a morphism $\Lambda\to\Gamma_1'$, the lower dashed arrow
    in \eqref{eqn_pushout_alg_proof}, whose compositions with $\Gamma_1\to\Lambda$ and with
    $\Gamma_2\to\Lambda$ are $\Gamma_1\to\Gamma_1'$ and $p_1'\circ\prn*{p_2'}^{-1}$. By the
    uniqueness in this universal property for $\Pi=\Lambda$, the composition
    $\Lambda\to\Gamma_1'\to\Lambda$ is the identity, so $\Lambda\to\Gamma_1'$ is injective, and hence,
    by \cite[Proposition 4.3(1)]{HP22}, free. As the algebraic morphism $\Gamma_1\to\Gamma_1'$
    factors through $\Lambda\to\Gamma_1'$, the morphism $\Lambda\to\Gamma_1'$ is an isomorphism, so
    $\Gamma_1\to\Lambda$ is algebraic.
\end{proof}

For the rest of the appendix, fix core graphs $\Gamma$ and $\Delta$, with $\Gamma$ connected. Fix a
subgraph $P$ of $\Gamma\times_{\Omega_B}\Delta$, with the
projections $p_{\Gamma}\colon P\to\Gamma$ and $p_{\Delta}\colon P\to\Delta$, and an integer $d\ge1$
such that $p_{\Gamma}$ is a $d$-covering (in particular, $P$ is a core graph) and $p_{\Delta}$ is
algebraic.
Let $\Sigma\defeq\Gamma\sqcup_{P}\Delta$ and $\Sigma^{B}\defeq\Gamma\sqcup^{B}_{P}\Delta$
be the pushouts of $p_{\Gamma}$ and $p_{\Delta}$ in the category of graphs and over $\Omega_B$; thus
$\Sigma^{B}$ is obtained from $\Sigma$ by folding:
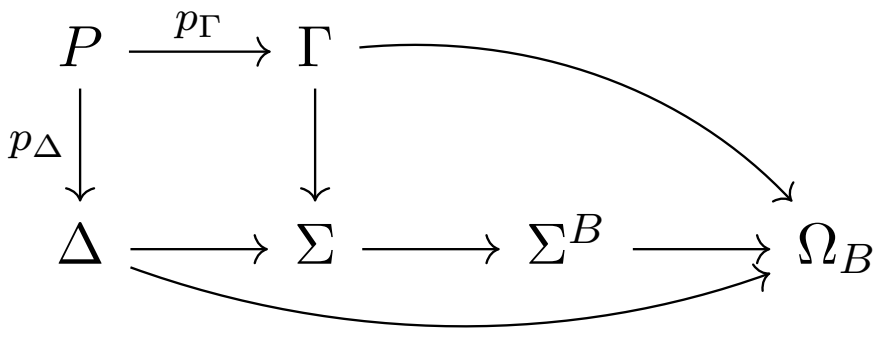
\begin{equation}
    \label{eqn_appB_morphisms}
\begin{tikzcd}[ampersand replacement=\&]
	P \& \Gamma \\
	\Delta \& \Sigma \& {\Sigma^{B}} \& \Omega_B
	\arrow["{p_{\Gamma}}", from=1-1, to=1-2]
	\arrow["{p_{\Delta}}"', from=1-1, to=2-1]
	\arrow[from=1-2, to=2-2]
	\arrow[curve={height=-18pt}, from=1-2, to=2-4]
	\arrow[from=2-1, to=2-2]
	\arrow[curve={height=18pt}, from=2-1, to=2-4]
	\arrow[from=2-2, to=2-3]
	\arrow[from=2-3, to=2-4]
\end{tikzcd}
\end{equation}

We prove Theorem~\ref{thm_gen_dependence_theorem} in two parts: the following lemma, about
$\Sigma^{B}$, and the essence of the proof, about polymatroids, which uses only $\Sigma$.

\begin{lemma}
    \label{lemma_pushout_pi_bound}
    If $p_{\Delta}$ is not an isomorphism, then
    $\chi(\Sigma)\le\chi\prn*{\Sigma^{B}}\le 1-\pi(\Gamma)$.
\end{lemma}

\begin{proof}
    The first inequality is \eqref{eqn_folding_increases_ec}.
    By \cite[Proposition 4.3(1)]{HP22}, $p_{\Delta}$ is not injective, as it is algebraic and not an
    isomorphism. Hence, as a cell of $P\subseteq\Gamma\times_{\Omega_B}\Delta$ is determined by its
    images in $\Gamma$ and in $\Delta$, two distinct cells of $\Gamma$ are glued in $\Sigma$, so
    $\Gamma\to\Sigma^{B}$ is not injective. By Proposition~\ref{prop_pushout_preserves_alg} for
    $p_1=p_{\Gamma}$ and $p_2=p_{\Delta}$, the morphism $\Gamma\to\Sigma^{B}$ is algebraic and not
    an isomorphism, so it is not free. Therefore, by \eqref{eqn_pi_of_immersion},
    $\pi(\Gamma)\le 1-\chi\prn*{\Sigma^{B}}$.
\end{proof}

We now turn to the second part, about polymatroids, which is the main and new part of the proof.
For a cell $c$ of $\Sigma$, we denote by $\Gamma_c$, $\Delta_c$ and $P_c$ the sets of cells of
$\Gamma$, of $\Delta$ and of $P$, respectively, that are mapped to $c$.
For every
$c\in C(\Sigma)$, we define a graph $W^c$, and a polymatroid $\hp^c$ on $\Gamma_c$ that essentially
counts connected components of subgraphs of $W^c$ (see
Definition~\ref{def_polymatroid_dependence_thm}); together, these graphs $W^c$ form, essentially,
the \enquote{horizontal} graph of graphs defined in
\cite[Section 2.3]{louder2022negative}. In Definition~\ref{def_hp_on_vertices}, we define the
polymatroid $\hp(U)=\sum_{v\in V(\Sigma)}\hp^v(U\cap\Gamma_v)$ on $V(\Gamma)$. Then we
prove in Propositions~\ref{prop_hp_is_Gamma_polymatroid}, \ref{prop_euler_char_of_hp}
and~\ref{prop_hp_of_single_vertex} below that $\hp$ is a $\Gamma$-polymatroid, with
$\chi(\hp)=\chi(\Delta)-\chi(\Sigma)$ and singleton values $\hp(\{u\})=d-1$, and apply
Theorem~\ref{thm_Gamma_polymatroid_theorem}.

\begin{definition}
    \label{def_polymatroid_dependence_thm}
    For $c\in C(\Sigma)$, let $W^c$ be the bipartite graph with vertex set
    $\Gamma_c\uplus\Delta_c$, and with an edge $\prn*{p_{\Gamma}(r), p_{\Delta}(r)}$ for every
    $r\in P_c$.
    For $U\subseteq\Gamma_c$, let $W^c_U$ be the subgraph of $W^c$ induced on
    $U\uplus\Delta_c$, and define
    \[ \hp^c(U)\defeq |\Delta_c| - |\{\textup{connected components of }W^c_U\}|. \]
\end{definition}

\begin{lemma}
    \label{lemma_W_b_connected}
    For every $c\in C(\Sigma)$, the graph $W^c$ is connected. In particular,
    $\hp^c(\Gamma_c)=|\Delta_c|-1$.
\end{lemma}

\begin{proof}
    Let $W$ be the bipartite graph with vertex set $C(\Gamma)\uplus C(\Delta)$ and with an edge
    $\prn*{p_{\Gamma}(r),p_{\Delta}(r)}$ for every $r\in C(P)$.
    By \eqref{eqn_pushout_as_quotient}, the relation $\sim$ that defines the cells of $\Sigma$ is
    generated by the edges of $W$, so two cells of $\Gamma$ or of $\Delta$ are mapped to the same
    cell of $\Sigma$ if and only if they are in the same connected component of $W$. Hence the
    vertex sets of the connected components of $W$ are the sets $\Gamma_c\uplus\Delta_c$ for
    $c\in C(\Sigma)$.
    An edge $\prn*{p_{\Gamma}(r),p_{\Delta}(r)}$ of $W$ has its endpoints in
    $\Gamma_c\uplus\Delta_c$ if and only if $r\in P_c$, so the connected component of $W$ with
    vertex set $\Gamma_c\uplus\Delta_c$ is $W^c$.
    Hence $W^c_{\Gamma_c}=W^c$ is connected, so $\hp^c(\Gamma_c)=|\Delta_c|-1$.
\end{proof}

\newcommand{\partition}[2]{\text{Part}_{#1, #2}}
\newcommand{\srcp}[1]{\src \prn*{ #1 }}

For $c\in C(\Sigma)$, $u\in\Gamma_c$ and $U\subseteq\Gamma_c$, we denote by
$N(u)\subseteq\Delta_c$ the set of neighbors of $u$ in $W^c$, denote
$N(U)\defeq\bigcup_{u'\in U}N(u')$, and denote by $\partition{u}{U}$ the
partition of $N(u)$ induced by the connected components of $W^c_U$. As $p_{\Gamma}$ is
surjective, $N(u)\ne\emptyset$. The connected components of
$W^c_U$ that do not intersect $U$ are the vertices of $\Delta_c\setminus N(U)$, which are isolated in
$W^c_U$, so
\begin{equation}
    \label{eqn_hp_via_neighbors}
    \hp^c(U)=\abs*{N(U)}-\abs*{\braces*{\textup{connected components of }W^c_U\textup{ that intersect }U}}.
\end{equation}
If $u\notin U$, then
$W^c_{U\cup\{u\}}$ is obtained from $W^c_U$ by adding the vertex $u$ with its edges to $N(u)$, so
in $W^c_{U\cup\{u\}}$, the vertex $u$ and the connected components of $W^c_U$ that intersect $N(u)$
form a single connected component. These components of $W^c_U$ correspond to the blocks of
$\partition{u}{U}$, so
\begin{equation}
    \label{eqn_marginal_gain_of_hp}
    \hp^c\prn*{U\cup\braces*{u}}-\hp^c(U)=\abs*{\partition{u}{U}}-1.
\end{equation}

\begin{observation}
    \label{obs_diminishing_returns}
    Let $V$ be a finite set, and let $f\colon 2^{V}\to\R$ satisfy $f(\emptyset)=0$ and
    \[
        f\prn*{U\cup\{u\}}-f(U)\ge 0
        \qquad\textup{and}\qquad
        f\prn*{U\cup\{u\}}-f(U)\ge f\prn*{U'\cup\{u\}}-f(U')
    \]
    for all $U\subseteq U'\subseteq V$ and $u\in V\setminus U'$. Then $f$ is a polymatroid.
\end{observation}

\begin{proof}
    By the first inequality, $f$ is increasing. For $A,A'\subseteq V$, let $a_1,\ldots,a_k$ be the
    elements of $A'\setminus A$, and apply the second inequality to $u=a_i$,
    $U=(A\cap A')\cup\{a_1,\ldots,a_{i-1}\}$ and $U'=A\cup\{a_1,\ldots,a_{i-1}\}$, for $1\le i\le k$;
    the sum of these $k$ inequalities is $f(A')-f(A\cap A')\ge f(A\cup A')-f(A)$, as
    $(A\cap A')\cup\{a_1,\ldots,a_k\}=A'$ and $A\cup\{a_1,\ldots,a_k\}=A\cup A'$.
\end{proof}

\begin{proposition}
    \label{prop_hp_b_is_polymatroid}
    For every $c \in C(\Sigma)$, the function $\hp^c$ is a polymatroid.
\end{proposition}
\begin{proof}
    The graph $W^c_{\emptyset}$ consists of the $|\Delta_c|$ isolated vertices of $\Delta_c$,
    so $\hp^c(\emptyset)=0$.
    Let $U\subseteq U'\subseteq\Gamma_c$ and $u\in\Gamma_c\setminus U'$. As $N(u)\neq\emptyset$, by
    \eqref{eqn_marginal_gain_of_hp}, $\hp^c(U\cup\{u\})-\hp^c(U)=\abs*{\partition{u}{U}}-1\ge0$. As $W^c_{U}\subseteq W^c_{U'}$, the partition
    $\partition{u}{U}$ refines $\partition{u}{U'}$, so
    $\abs*{\partition{u}{U}}\ge\abs*{\partition{u}{U'}}$, and, by \eqref{eqn_marginal_gain_of_hp},
    $\hp^c(U\cup\{u\})-\hp^c(U)\ge\hp^c(U'\cup\{u\})-\hp^c(U')$. Hence, by
    Observation~\ref{obs_diminishing_returns}, $\hp^c$ is a polymatroid.
\end{proof}

\begin{proposition}
    \label{prop_hp_b_invariant}
    Let $c$ be an edge of $\Sigma$. Then $\hp^c(U)=\hp^{\srcp{c}}(\srcp{U})$ and
    $\hp^c(U)=\hp^{\tar(c)}(\tar(U))$ for every $U\subseteq\Gamma_c$.
\end{proposition}
\begin{proof}
    We treat $\src$; the proof for $\tar$ is the same. Let $U\subseteq\Gamma_c$. The connected
    components of $W^c_U$ that intersect $U$ are the connected components of the subgraph of $W^c$
    induced on $U\cup N(U)$. Hence, by the equality \eqref{eqn_hp_via_neighbors} for $\hp^c(U)$ and
    for $\hp^{\srcp{c}}(\srcp{U})$, it suffices to show that $\src$ maps the subgraph of $W^c$ induced
    on $U\cup N(U)$ isomorphically onto the
    subgraph of $W^{\srcp{c}}$ induced on $\srcp{U}\cup N(\srcp{U})$. As $\Gamma$, $\Delta$ and $P$
    are $B$-graphs, and the edges in $\Gamma_c$, in $\Delta_c$ and in $P_c$ all have the label of
    $c$, the map $\src$ is injective on each of these three sets. It maps the edge
    $\prn*{p_{\Gamma}(r'),p_{\Delta}(r')}$ of $W^c$, for $r'\in P_c$, to the edge
    $\prn*{\srcp{p_{\Gamma}(r')},\srcp{p_{\Delta}(r')}}=\prn*{p_{\Gamma}(\srcp{r'}),p_{\Delta}(\srcp{r'})}$
    of $W^{\srcp{c}}$. Conversely, let $r\in P_{\srcp{c}}$ with $p_{\Gamma}(r)=\srcp{e}$ for some
    $e\in U$. As $p_{\Gamma}$ is a covering, there is an edge $r'$ of $P$ with $p_{\Gamma}(r')=e$ and
    $\srcp{r'}=r$; then $r'\in P_c$, and $\src$ maps the edge $\prn*{e,p_{\Delta}(r')}$ of $W^c$ to
    the edge $\prn*{p_{\Gamma}(r),p_{\Delta}(r)}$. Hence $\src$ maps the edges of $W^c$ incident to
    $U$ bijectively onto the edges of $W^{\srcp{c}}$ incident to $\srcp{U}$, and $N(U)$ onto
    $N(\srcp{U})$.
\end{proof}

\begin{definition}
    \label{def_hp_on_vertices}
    For $U\subseteq V(\Gamma)$, let $\hp(U)\defeq\sum_{v\in V(\Sigma)}\hp^v(U\cap\Gamma_v)$.
\end{definition}

By Proposition~\ref{prop_hp_b_is_polymatroid}, for every $v\in V(\Sigma)$, the function
$U\mapsto\hp^v(U\cap\Gamma_v)$ is a polymatroid on $V(\Gamma)$, as the map $U\mapsto U\cap\Gamma_v$
preserves inclusions, unions and intersections; hence so is the sum $\hp$. For
$b\in B$, denote by $E_b(\Sigma)$ the set of $b$-labeled edges of $\Sigma$.

\begin{proposition}
    \label{prop_hp_is_Gamma_polymatroid}
    The polymatroid $\hp$ is a $\Gamma$-polymatroid. Moreover, for every $b\in B$ and every
    $E'\subseteq E_b(\Gamma)$,
    \[ \hp(\src(E'))=\sum_{c\in E_b(\Sigma)}\hp^c(E'\cap\Gamma_c)=\hp(\tar(E')). \]
\end{proposition}
\begin{proof}
    We prove the first equality; the second is proved in the same way, with $\tar$ in place of
    $\src$. Let $v\in V(\Sigma)$, and let $c_1,\ldots,c_k$ be the edges of $\Sigma$ with source $v$
    and label $b$. The sets $U_i\defeq\src(E'\cap\Gamma_{c_i})$, for $1\le i\le k$, form a partition
    of $\src(E')\cap\Gamma_v$. We claim that the sets $N(U_i)$ of their neighbors in $W^v$ are
    pairwise disjoint. Indeed, let $\delta\in N(U_i)$, and let $r$ be a vertex of $P$ with
    $p_{\Delta}(r)=\delta$ and $p_{\Gamma}(r)=\src(e)$ for some $e\in E'\cap\Gamma_{c_i}$. As
    $p_{\Gamma}$ is a covering, $r$ is the source of an edge $r'$ of $P$ with $p_{\Gamma}(r')=e$, so
    $r'\in P_{c_i}$, and $\delta$ is the source of the edge $p_{\Delta}(r')\in\Delta_{c_i}$, whose
    label is $b$. As $\Delta$ is a $B$-graph, $\delta$ is the source of only one edge with the label
    $b$, so $\delta\notin N(U_j)$ for $j\ne i$. Hence the connected components of
    $W^v_{\src(E')\cap\Gamma_v}$ that intersect $\src(E')$ are the connected components of the graphs
    $W^v_{U_i}$ that intersect $U_i$, for $1\le i\le k$, and by the equality \eqref{eqn_hp_via_neighbors}
    and Proposition~\ref{prop_hp_b_invariant},
    \[ \hp^v(\src(E')\cap\Gamma_v)=\sum_{i=1}^k\hp^v(U_i)=\sum_{i=1}^k\hp^{c_i}(E'\cap\Gamma_{c_i}). \]
    Hence, by Definition~\ref{def_hp_on_vertices}, as every edge of $\Sigma$ has one source,
    \[
        \hp(\src(E'))=\sum_{v\in V(\Sigma)}\hp^v(\src(E')\cap\Gamma_v)
        =\sum_{c\in E_b(\Sigma)}\hp^c(E'\cap\Gamma_c).
        \qedhere
    \]
\end{proof}

The following proposition is essentially \cite[Lemmas 4.3 and 4.4]{louder2022negative}, which
Louder and Wilton also derived from the connectedness of the graphs $W^c$.

\begin{proposition}
    \label{prop_euler_char_of_hp}
    The Euler characteristic of $\hp$ is $\chi(\hp) = \chi(\Delta) - \chi(\Sigma)$.
\end{proposition}
\begin{proof}
    By Definition~\ref{def_hp_on_vertices}, we have $\hp(V(\Gamma))=\sum_{c\in V(\Sigma)}\hp^c(\Gamma_c)$,
    and, for every $b\in B$, by Proposition~\ref{prop_hp_is_Gamma_polymatroid} for $E'=E_b(\Gamma)$, we
    have $\hp(E_b(\Gamma))=\sum_{c\in E_b(\Sigma)}\hp^c(\Gamma_c)$. Therefore, by
    Definition~\ref{def_Gamma_polymatroid}, as $E(\Sigma)$ is the disjoint union of the sets
    $E_b(\Sigma)$, and by Lemma~\ref{lemma_W_b_connected},
    \[
        \chi(\hp)=\sum_{c\in V(\Sigma)}\hp^c(\Gamma_c)-\sum_{c\in E(\Sigma)}\hp^c(\Gamma_c)
        =\sum_{c\in V(\Sigma)}\prn*{|\Delta_c|-1}-\sum_{c\in E(\Sigma)}\prn*{|\Delta_c|-1}.
    \]
    Hence, as $V(\Delta)=\biguplus_{c\in V(\Sigma)}\Delta_c$ and
    $E(\Delta)=\biguplus_{c\in E(\Sigma)}\Delta_c$,
    \[ \chi(\hp) = \prn*{|V(\Delta)| - |V(\Sigma)|} - \prn*{|E(\Delta)| - |E(\Sigma)|}
        = \chi(\Delta) - \chi(\Sigma). \qedhere \]
\end{proof}

\begin{proposition}
    \label{prop_hp_of_single_vertex}
    Let $u$ be a vertex of $\Gamma$. Then $\hp(\{u\}) = d-1$.
\end{proposition}

\begin{proof}
    Let $v$ be the image of $u$ in $\Sigma$, so that $\hp(\{u\})=\hp^v(\{u\})$.
    Every cell $r$ of $P$ with $p_{\Gamma}(r)=u$ is mapped to $v$, so
    $N(u) = p_{\Delta}\prn*{p_{\Gamma}^{-1}(u)}$.
    The graph $W^v_{\emptyset}$ consists of the $|\Delta_v|$ isolated vertices of $\Delta_v$, so
    $\hp^v(\emptyset)=0$ and the blocks of $\partition{u}{\emptyset}$ are singletons. Hence, by
    \eqref{eqn_marginal_gain_of_hp} for $U=\emptyset$, we have $\hp^v(\{u\})=|N(u)|-1$.
    Finally, a cell $r$ of $P\subseteq \Gamma\times_{\Omega_B}\Delta$ is determined by the pair
    $\prn*{p_{\Gamma}(r),p_{\Delta}(r)}$, so $p_{\Delta}$ is injective on
    $p_{\Gamma}^{-1}(u)$, and as $p_{\Gamma}$ is a $d$-covering,
    \[ |N(u)| = \abs*{p_{\Gamma}^{-1}(u)} = d. \qedhere \]
\end{proof}

\begin{proposition}
    \label{prop_pushout_euler_char_bound}
    We have $-\chi(\Delta)\ge -\chi(\Sigma) + (d-1)\cdot\prn[\big]{\pibar(\Gamma)-1}$.
\end{proposition}

\begin{proof}
    By Propositions~\ref{prop_hp_is_Gamma_polymatroid} and~\ref{prop_hp_of_single_vertex}, $\hp$ is a
    $\Gamma$-polymatroid with $\hp(\{u\})=d-1$ for every vertex $u$ of $\Gamma$. Hence, by
    Theorem~\ref{thm_Gamma_polymatroid_theorem} and by
    Proposition~\ref{prop_euler_char_of_hp},
    \[ \chi(\Delta)-\chi(\Sigma)=\chi(\hp)\le\prn[\big]{1-\pibar(\Gamma)}(d-1). \qedhere \]
\end{proof}

\begin{proof}[Proof of Theorem~\ref{thm_gen_dependence_theorem}]
    By Definition~\ref{def_stable_primitivity_rank}, the inequality
    \eqref{generalized_dependence_thm_inequality} follows from \eqref{eqn_gen_dependence_graphs} for
    $\Gamma=\Gamma_B(H)$, as $\pi(\Gamma_B(H))=\pi(H)$ and $\pibar(\Gamma_B(H))=\pibar(H)$.
    By Proposition~\ref{prop_pushout_euler_char_bound} and Lemma~\ref{lemma_pushout_pi_bound},
    \begin{align*}
        -\chi(\Delta)&\ge-\chi(\Sigma)+(d-1)\cdot\prn[\big]{\pibar(\Gamma)-1}
        \ge\pi(\Gamma)-1+(d-1)\cdot\prn[\big]{\pibar(\Gamma)-1}\\
        &=d\cdot\prn[\big]{\pibar(\Gamma)-1}+\pi(\Gamma)-\pibar(\Gamma).
        \qedhere
    \end{align*}
\end{proof}

If $p_{\Delta}$ is an isomorphism, then the inequality \eqref{eqn_gen_dependence_graphs} may
fail. For example, assume that $B=\{x,y\}$ and that $P=\Gamma=\Delta=\Gamma_B(\inner{[x,y]})$, where
$P$ is the diagonal of $\Gamma\times_{\Omega_B}\Delta$. Then $d=1$ and $-\chi(\Delta)=0$, while the
right-hand side of \eqref{eqn_gen_dependence_graphs} is $\pi(\Gamma)-1\ge1$, as $[x,y]$ is a
non-power.

\begin{remark}
    \label{remark_cycle_case}
    Assume that $\Gamma$ is a cycle, that is, $\Gamma=\Gamma_B(\inner{w})$ for some $1\ne w\in\FF$,
    with $\pi(w)\ge2$, and that $p_{\Delta}$ is not an isomorphism over any connected component of
    $\Delta$. Then, as Louder and Wilton proved,
    \begin{equation}
        \label{eqn_LW_Sigma}
        -\chi(\Delta)\ge-\chi(\Sigma)+d-1.
    \end{equation}
    Indeed, by \cite[Theorem 2.21]{louder2022negative}, in our
    notation,\footnote{In \cite[Sections 2.4 and 4.3]{louder2022negative}, our $\Gamma$, $\Delta$,
    $p_{\Gamma}$, $p_{\Delta}$, $\Sigma$, $\Sigma^{B}$, $d$ and $W^c$ are $S$, $\Gamma$,
    $\sigma$, $\lambda$, $\Gamma_W$, $\Gamma_W^I$, $\deg(\sigma)$ and $W_x$; by
    \cite[Lemma 2.5 and Definitions 2.16 and 2.17]{louder2022negative}, our conditions on $P$ and on
    $p_{\Delta}$ imply the hypotheses of \cite[Theorem 2.21]{louder2022negative} that their map $h$ is
    branched and that $\lambda$ is weakly dependent.} the inequality \eqref{eqn_LW_Sigma} holds
    under three conditions: $P\subseteq\Gamma\times_{\Omega_B}\Delta$; the morphism
    $\Gamma\to\Omega_B$ does not factor through a
    covering of degree at least $2$ (that is, $\pi(\Gamma)>1$); and $p_{\Delta}$ covers every
    edge of $\Delta$ at least twice (which holds by \cite[Remark 7.9]{HP22}, as $p_{\Delta}$ is
    algebraic and not an isomorphism over any connected component of $\Delta$). The inequality
    \eqref{eqn_LW_Sigma} is the inequality of Proposition~\ref{prop_pushout_euler_char_bound} with
    $2$ in place of $\pibar(\Gamma)=1$, so, by Lemma~\ref{lemma_pushout_pi_bound}, as in the proof of
    Theorem~\ref{thm_gen_dependence_theorem}, it implies $-\chi(\Delta)\ge d+\pi(w)-2$. Hence, by
    Definition~\ref{def_stable_primitivity_rank}, $s\pi_d(\inner{w})\ge1+(\pi(w)-2)/d$, which is
    \eqref{eq_LW_dependence}. If our
    $\Gamma$-polymatroid $\hp$ were tight (Definition~\ref{def_tight_polymatroid}), then, for
    $d\ge2$, by Theorem~\ref{thm_tight_words} for $\frac1{d-1}\hp$ and by
    Proposition~\ref{prop_hp_of_single_vertex}, we would have $\chi(\hp)\le-(d-1)$, which, by
    Proposition~\ref{prop_euler_char_of_hp}, is \eqref{eqn_LW_Sigma}.
\end{remark}

\par\ifdim\dimexpr\pagegoal-\pagetotal\relax<12\baselineskip\newpage\fi
\phantomsection
\label{appendix_polymatroid_table}
\section*{The \texorpdfstring{$\Gamma$}{Γ}-polymatroids constructed in this paper}

In every row, $\hp$ is a $\Gamma$-polymatroid (Definition~\ref{def_Gamma_polymatroid}), and $v$
ranges over $V(\Gamma)$.

\begingroup
\small
\begin{longtable}{@{}>{\raggedright\arraybackslash}p{0.17\textwidth}%
                    >{\raggedright\arraybackslash}p{0.28\textwidth}%
                    >{\raggedright\arraybackslash}p{0.18\textwidth}%
                    >{\raggedright\arraybackslash}p{0.27\textwidth}@{}}
\toprule
Where & $\hp(U)$ & $\hp(\{v\})$ & $\chi(\hp)$ \\
\midrule
\endfirsthead

\toprule
Where & $\hp(U)$ & $\hp(\{v\})$ & $\chi(\hp)$ \\
\midrule
\endhead

\bottomrule
\endlastfoot

Theorem~\ref{thm_spi_gap_unified} &
$\abs*{p_{\Delta}(p_{\Gamma}^{-1}(U))}$, for a core graph $\Delta$ and
$P\subseteq\Gamma\times_{\Omega_B}\Delta$ with $p_{\Gamma}$ a $d$-covering &
$d$ &
at least $\chi(\Delta)$, with equality when $p_{\Delta}$ is surjective \\
\addlinespace

Lemma~\ref{lemma_module_polymatroid} &
$\dim_K\mathcal{L}(U)$, for $\mathcal{L}$ from Definition~\ref{def_L_of_a_vertex} and
a quotient $\phi\colon W\twoheadrightarrow Q$ of an \Hmod{} &
$d$ &
at least $\chi(Q)$ \\
\addlinespace

Lemma~\ref{lemma_core_upper_bound} &
$\mathcal{H}_\mu\prn[\big]{\bigvee_{v\in U}\alpha_v\mid\mathcal{A}}$, for a generating
partition $\alpha$ fixed by $H\le\FF$ &
$\mathcal{H}_\mu(\alpha\mid\mathcal{A})$ &
at least $f_{\FF}(X,\mu/\mathcal{A})$ \\
\addlinespace

Proposition~\ref{thm_equations_in_group_actions} &
$\log\brackets*{G:\bigcap_{v\in U}G_v}$, for a transitive $G\acts X$ and
$f\colon V(\Gamma)\to X$ &
$\log\abs*{X}$ &
$\log\prn[\big]{\abs*{\mathcal{O}(f)}\cdot\PR_{\alpha}(\Gamma,f)}$ \\
\addlinespace

Proposition~\ref{prop_entropy_polymatroid} &
$\hp_{m,k}(U)=\mathcal{H}\prn[\big]{\rho_m(I){\restriction}_U\mid\alpha_m{\restriction}_H,\rho_m([k])}$,
for uniformly random $\alpha_m\in\Hom(\FF,S_m)$ and $I\in[m+1]$ &
$\log(m+1)$ &
at least $\hp_{m,k}(V(\Gamma))+\mathcal{E}_m(k+1-\abs{B})-\mathcal{E}_{m+1}(k+2-\abs{B})$, if
$\abs{B}-1\le k<m$ \newline
(Lemma~\ref{lemma_insertion} and Proposition~\ref{prop_insertion}) \\
\addlinespace

Definition~\ref{def_hp_on_vertices} &
the sum, over the vertices $c$ of $\Sigma$, of $\abs*{\Delta_c}$ minus the number of connected
components of $W^c_{U\cap\Gamma_c}$ &
$d-1$ \newline
(Proposition~\ref{prop_hp_of_single_vertex}) &
$\chi(\Delta)-\chi(\Sigma)$ \newline
(Proposition~\ref{prop_euler_char_of_hp}) \\

\end{longtable}
\endgroup

\par\ifdim\dimexpr\pagegoal-\pagetotal\relax<12\baselineskip\newpage\fi
\phantomsection
\label{appendix_glossary}
\section*{Glossary of notation}
\begingroup
\small
\begin{longtable}{@{}>{\raggedright\arraybackslash}p{0.18\textwidth}%
                    >{\raggedright\arraybackslash}p{0.78\textwidth}@{}}
\toprule
Symbol & Meaning \\
\midrule
\endfirsthead

\toprule
Symbol & Meaning \\
\midrule
\endhead

\midrule
\multicolumn{2}{r}{\small\itshape Continued on next page} \\
\endfoot

\bottomrule
\endlastfoot

$\PR$, $\E$ & probability, expectation. \\

$\FF$, $B$, $H$, $w$ & a fixed free group, a fixed basis of $\FF$, a finitely generated subgroup of
$\FF$, a word in $\FF$. \\
$\F$, $K$ & a finite field, a field. \\
$n$, $q$ & the rank/degree parameter of a family of finite groups (e.g.\ $S_n$ or $\GL_n$), the size
of a finite field. \\

$G$, $X$, $\mathcal{O}$ & a finite group, a finite $G$-set, a $G$-orbit. \\
$Z^{S}$ & Usually, the Cartesian power (as in $\F_q^n$ or $A^{I}$),
unless $S$ is a group acting on $Z$; then it is
the set of common fixed points of $S$ in $Z$ (Def.~\ref{def_EHtoFSnActsND}). \\

$\Gamma,\Delta,\Sigma$ & graphs. \\
$V$, $E$ & the sets of vertices and of edges of a graph. \\
$U$ & a subset of vertices or edges in a graph, or of a $G$-set. \\
$\eta$ & a morphism between graphs. \\
$\src,\tar$ & the source and target maps of a graph (after Def.~\ref{def_stallings_core_graph}). \\

$\alpha$, $\beta$ & homomorphisms $\FF\to G$ and $H\to G$. \\
$\EHtoFVarActsVar{G}{X}$ & $\E\abs*{X^{\alpha(H)}}$ for a uniformly random $\alpha\in\Hom(\FF,G)$ (Def.~\ref{def_EHtoFSnActsND}). \\

$\Omega_B$ & the bouquet: one vertex, one $b$-labeled loop for each $b\in B$
(Def.~\ref{def_stallings_core_graph}). \\
$\Gamma_B(H)$ & the Stallings core graph of $H\le\FF$ (after Def.~\ref{def_stallings_core_graph}). \\
$\hp$, $\hp(E')$ & a polymatroid (Def.~\ref{def_polymatroid}), usually a $\Gamma$-polymatroid;
$\hp(E')\defeq\hp(\src(E'))=\hp(\tar(E'))$ for $b\in B$ and $E'\subseteq E_b(\Gamma)$
(Def.~\ref{def_Gamma_polymatroid}). \\
$\chi$ & Euler characteristic, of a graph (before Def.~\ref{def_stallings_core_graph}) or of a
$\Gamma$-polymatroid (Def.~\ref{def_Gamma_polymatroid}). \\

$\pi$, $\pibar$ & primitivity rank \eqref{eq_primitivity_rank}, compressed rank
\eqref{eq_compressed_rank}. \\
$s\pi$, $s\pi_K$ & stable primitivity rank and its $K$-analog
(Defs.~\ref{def_stable_primitivity_rank} and~\ref{def_stable_K_primitivity_rank}). \\

\end{longtable}
\endgroup

\printbibliography

\end{document}